\documentclass[11pt]{article}
\usepackage[a4paper,hmargin=27mm,vmargin=26mm]{geometry}
\usepackage{amsmath,amssymb,amsthm,graphicx,needspace}
\numberwithin{equation}{section}
\usepackage[font=small,labelfont=bf,labelsep=period]{caption}
\usepackage[hidelinks]{hyperref}
\hypersetup{
 pdftitle={Limit-Cycle Statistics on GFF/GMC-Driven Random Surfaces},
 pdfauthor={Chunhao Cai},
 pdfsubject={Limit-cycle statistics and dynamical systems on GFF/GMC-driven random surfaces},
 pdfkeywords={Gaussian free field, Gaussian multiplicative chaos, random surfaces, limit cycles, local time, phase transitions}
}
\newtheorem{theorem}{Theorem}
\newtheorem{lemma}{Lemma}[section]
\newtheorem{proposition}[lemma]{Proposition}
\newtheorem{corollary}[lemma]{Corollary}
\theoremstyle{remark}

\DeclareMathOperator{\Var}{Var}
\newcommand{\T}{\mathbb T}
\newcommand{\Pp}{\mathbb P}
\newcommand{\E}{\mathbb E}
\newcommand{\countm}{\mathcal N_\delta}
\begin{document}
\begin{center}
{\Large Limit-Cycle Statistics on GFF/GMC-Driven Random Surfaces\par}
\medskip
{\large Chunhao Cai\par}
\smallskip
{\small School of Mathematics (Zhuhai), Sun Yat-Sen University, Guangzhou, China\par
\href{mailto:caichh9@mail.sysu.edu.cn}{\texttt{caichh9@mail.sysu.edu.cn}}\par}
\end{center}
\begin{abstract}
For an overdamped particle on annular graphs with Gaussian or Liouville slopes,
we obtain local-time limits for cycle-counting measures in the Gaussian and
weak-amplitude subcritical Liouville regimes. For $\sqrt2\le\gamma<2$, fixed-radius
one-turn limits are deterministic, while weak-amplitude attracting and repelling
cycle counts diverge. At natural amplitude and nonzero bias, the occupied-cell
exponent is $1-\frac12(\gamma/2-1/\gamma)^2$ for $\sqrt2\le\gamma<2$.
\end{abstract}

\noindent{\small\textbf{Keywords.} Gaussian free field; Gaussian multiplicative chaos;
random surfaces; limit cycles; local time; phase transitions.\par
\smallskip
\textbf{Mathematics Subject Classification (2020).} Primary 60G60;
Secondary 60G57, 34C05, 34C25.\par}

\section{Introduction}

\begin{figure}[htb]
\centering
\includegraphics[width=.97\linewidth]{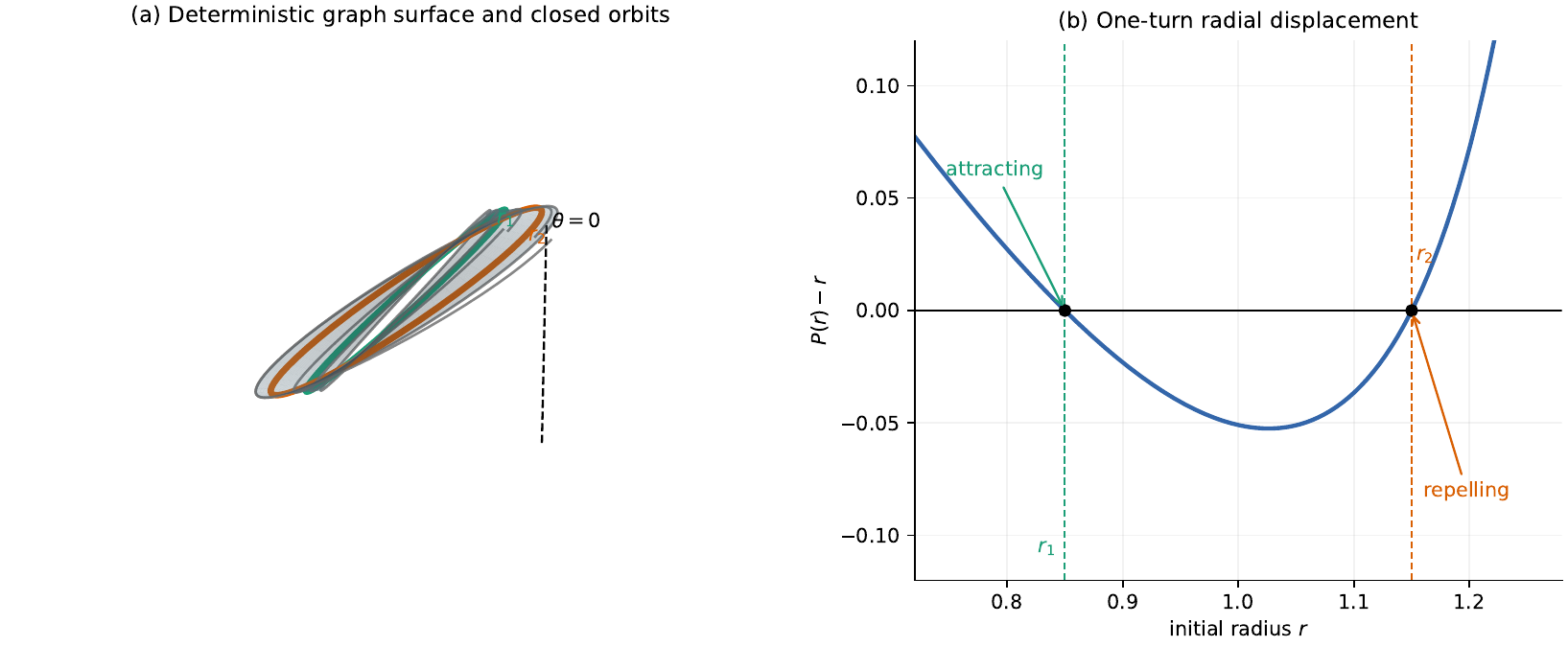}
\caption{A deterministic graph-surface example and the corresponding
one-turn radial displacement. The two closed orbits are $r=r_1$ and
$r=r_2$. A downward crossing gives an attracting cycle, while an upward
crossing gives a repelling cycle.}
\label{fig:return}
\end{figure}

We study an overdamped particle driven around a surface above a planar
annulus. Write $(r,\theta)$ for the polar coordinates of its projection
onto the plane. The surface slope converts the angular drive into radial
motion. Starting from the section $\theta=0$, record the radial
displacement after one revolution, as illustrated in Figure~\ref{fig:return}.

To study the distribution of these cycles, we construct the radial slope
from the two-dimensional Gaussian free field (GFF)~\cite{Sheff},
either linearly or through Gaussian multiplicative chaos (GMC), as in
Liouville quantum gravity~\cite{DS,Ber,BP}.
Lundberg~\cite[Problem~6.2]{Lund} asked for the mean number of periodic
solutions of a scalar equation on a cylinder with band-limited Gaussian
velocity, and Krishnapur, Lundberg and Nguyen~\cite{KLN} counted cycles
bifurcating from a randomly perturbed planar center. In our model the
random field enters through the surface metric and is sampled along the
trajectory it generates.
This driven dissipative system allows us to study how the critical behavior
of the underlying random geometry is reflected in the one-turn motion and
in the statistics of periodic orbits.

Fix $0<r_-<r_+<1$ and consider the annulus $r_-<r<r_+$. Write
$\T=\mathbb R/(2\pi\mathbb Z)$ for the angular variable. Put $t=-\log r$.
Let $h$ be the whole-plane GFF, normalized to have zero average on the
unit circle and logarithmic covariance coefficient one, expressed in the
coordinates $e^{-t+i\theta}$. Work on a probability space
$(\Omega,\mathcal F,\Pp)$ and write $\E$ for expectation. Fix smooth,
even, compactly supported probability densities $\rho,\psi$ on $\mathbb R$.
For $\delta>0$, let $h_\delta$ be the convolution of $h$ in $t$ and
$\theta$ with $\delta^{-1}\rho(\cdot/\delta)$ and the periodization of
$\delta^{-1}\psi(\cdot/\delta)$, respectively.

Fix a smooth nonconstant periodic reference height $f$, a smooth periodic
bias profile $\beta$, a bias $\lambda\in\mathbb R$, and an anchor
$r_*\in(r_-,r_+)$. Let $\eta=\eta(\delta)>0$ be deterministic. Given a
smooth radial load $U$, define
\begin{equation}\label{eq:height}
 X(r,\theta)=f(\theta)+\eta\int_{r_*}^{r}
              [U(-\log s,\theta)-\lambda\beta(\theta)]\,ds .
\end{equation}
The surface is the graph
$(r,\theta)\mapsto(r\cos\theta,r\sin\theta,X(r,\theta))$.
With unit isotropic drag in the induced metric, the velocity is the metric
dual of the applied force $d\theta$. The angular component is positive,
so we use the angle as time. If $R(v;r)$ is the radius at angle $v$ of the
particle released at $(r,0)$, then
\begin{equation}\label{eq:flow}
 \frac{dR}{dv}=-\frac{X_rX_\theta}{1+X_r^2}(R(v;r),v),
 \qquad R(0;r)=r.
\end{equation}
Whenever the turn is completed, define the return map
$P_\delta(r)=R(2\pi;r)$. By order preservation, every periodic point of
$P_\delta$ is a fixed point. Its isolated fixed points correspond to
limit cycles.

Fix $I=[c,d]\Subset(r_-,r_+)$ with $c<d$, and put
$K=[-\log d,-\log c]$. Let $\countm$ be the random measure placing one
unit mass at the logarithmic radius of each isolated fixed point of
$P_\delta$ in the interior of $I$. Stop trajectories upon exiting the annulus and
extend them constantly thereafter. Set $\countm=0$ if some trajectory starting in $I$ exits
before completing a turn; this event has probability tending to zero in
the regimes below. For each sufficiently small deterministic $\delta>0$,
Lemma~\ref{lem:weak-simple} gives $\countm(K)<\infty$ almost surely.
All cutoff limits are as $\delta\downarrow0$, and
convergence of random measures on $K$ is weak convergence in probability.

We first take the linear Gaussian load $U=h_\delta$. Its first-order
contribution to the return displacement is the angular projection of the
field against the derivative of the reference height. Put $w=-f'$ and $C=\int_{\T}w(\theta)\beta(\theta)\,d\theta$.
Assume $C\ne0$ and define
\[
 S_w(t)=\frac1C\int_{\T}w(\theta)h(t,\theta)\,d\theta.
\]
For a process $Z$, denote its occupation local-time measure at level
$\lambda$, when it exists, by $\ell_Z^\lambda$, with normalization
\[
 \ell_Z^\lambda(dt)=\lim_{b\downarrow0}\frac1{2b}
       \mathbf1_{\{|Z(t)-\lambda|<b\}}\,dt
\]
in the weak topology in probability. The first result identifies the
limiting radial distribution of cycles.

\begin{theorem}\label{thm:linear}
If $\eta=O(\delta)$, then
\[
 \sqrt\delta\,\countm
 \xrightarrow{\Pp}
 \frac{2\|w\|_{L^2(\T)}\|\rho\|_{L^2(\mathbb R)}}{|C|}
       \,\ell_{S_w}^\lambda .
\]
\end{theorem}

We next replace the Gaussian load by its renormalized exponential, whose
peaks may affect the motion even during a single turn.

For the remaining results fix
\[
 f(\theta)=a\cos\theta,\qquad
 \beta(\theta)=\sin\theta,\qquad a>0,
\]
and take, for $0<\gamma<2$,
\begin{equation}\label{eq:liouville-load}
 U=U_{\gamma,\delta}
 =\frac1\gamma\left(\exp\left\{\gamma h_\delta
       -\frac{\gamma^2}{2}\Var(h_\delta)\right\}-1\right).
\end{equation}
For $0<\alpha<\sqrt2$, let $\nu_{\alpha,t}$ be the circle GMC of
$h(t,\cdot)$ with parameter $\alpha$ and reference measure $d\theta$.
Fix a deterministic starting radius $r_0\in I$ and put $t_0=-\log r_0$.
For $0\le v\le2\pi$, define
\[
 A_{r_0}(v)=
 -\int_0^v\sin x\,(\gamma^{-1}+\lambda\sin x)\,dx
 +\begin{cases}
 \displaystyle\gamma^{-1}\int_0^v\sin x\,\nu_{\gamma,t_0}(dx),
                       &0<\gamma<\sqrt2,\\[3pt]
 0,                    &\sqrt2\le\gamma<2.
 \end{cases}
\]
The next theorem identifies the complete one-turn radial motion.

\begin{theorem}\label{thm:turn}
For $0<\gamma<2$ and $\eta=O(\delta)$,
\[
 \sup_{0\le v\le2\pi}
 \left|\frac{R(v;r_0)-r_0}{a\eta}-A_{r_0}(v)\right|
       \xrightarrow{\Pp}0.
\]
The convergence holds jointly for finitely many deterministic starting
radii.
\end{theorem}

For $0<\gamma<\sqrt2$, write
\[
 J(t)=\frac1{\pi\gamma}\int_{\T}\sin\theta\,
                         \nu_{\gamma,t}(d\theta).
\]
In particular,
\[
 \frac{R(2\pi;r_0)-r_0}{\pi a\eta}
 \xrightarrow{\Pp}
 \begin{cases}
 J(t_0)-\lambda,&0<\gamma<\sqrt2,\\
 -\lambda,&\sqrt2\le\gamma<2.
 \end{cases}
 \]
Pointwise convergence does not determine the zeros of the return
displacement over an interval. We first count cycles at weak amplitude,
$0<\eta\le\delta^2$.

For $0<\gamma<\sqrt2$, set
\[
 q=\min\left(2,\frac{\sqrt2}{\gamma}\right),
 \qquad
 a_\gamma=\frac1q+\frac{\gamma^2(q-1)}2,
\]
and
\[
 b_\gamma=
 \begin{cases}
 0,&0<\gamma<1/\sqrt2,\\
 1/4,&\gamma=1/\sqrt2,\\
 3\gamma/(2\sqrt2),&1/\sqrt2<\gamma<\sqrt2.
 \end{cases}
 \qquad
 S_\delta=\delta^{-a_\gamma}
       (\log(1/\delta))^{-b_\gamma},\quad 0<\delta<e^{-1}.
\]
The weight below involves subcritical circle chaos for
$\gamma<1/\sqrt2$ and critical circle chaos for $1/\sqrt2\le\gamma<\sqrt2$.
We normalize $\nu_{\sqrt2,t}$ as the weak limit in probability of the
critical Wick measures of the angular Fourier cutoff at frequency $n$,
including the zero mode, multiplied by $\sqrt{\log n}$.

Define
\[
 V_\gamma(t)=e^{\gamma^2(q-1)t/2}
 \left(\int_{\T}\left|\frac{\sin\theta}{\pi}\right|^q
                 \nu_{\gamma q,t}(d\theta)\right)^{1/q}.
\]
Let
\[
 t_*=-\log r_*,\qquad
 J_\delta(t)=\frac1\pi\int_{\T}\sin\theta\,
                         U_{\gamma,\delta}(t,\theta)\,d\theta.
\]
Define
\begin{equation}\label{eq:weight}
 k_\gamma=
 \frac{\displaystyle\lim_{\delta\downarrow0}
        S_\delta^{-1}\E|\partial_tJ_\delta(t_*)|}
      {\E V_\gamma(t_*)},\qquad W_\gamma(t)=k_\gamma V_\gamma(t).
\end{equation}
The limit and denominator are finite and strictly positive, and the ratio
is independent of $t_*$; see Appendix~\ref{app:weak-estimates}.

Let $N_\delta^{\rm att}$ and $N_\delta^{\rm rep}$ count the cycles
represented by $\countm$ with return multipliers smaller and larger
than one, respectively.

\begin{theorem}\label{thm:weak}
If $0<\eta\le\delta^2$, then
\begin{align*}
 S_\delta^{-1}\countm&\xrightarrow{\Pp}
             W_\gamma\,\ell_J^\lambda,
                         &&0<\gamma<\sqrt2,\\
 \min\{N_\delta^{\rm att},N_\delta^{\rm rep}\}
             &\xrightarrow{\Pp}\infty,
                         &&\sqrt2\le\gamma<2.
\end{align*}
\end{theorem}

The sharp growth rate of the total cycle count for $\sqrt2\le\gamma<2$
remains open.

At natural amplitude $\eta=\kappa\delta$, with $\kappa>0$ fixed, we
study the spatial extent of the cycle set rather than its total count.
Fix $\lambda\ne0$. Partition $K$ into half-open cells of length $\delta$,
with a possibly shorter last cell including the right endpoint. Let
$B_\delta$ count the cells charged by $\countm$.

\begin{figure}[htb]
\centering
\includegraphics[width=.96\linewidth]{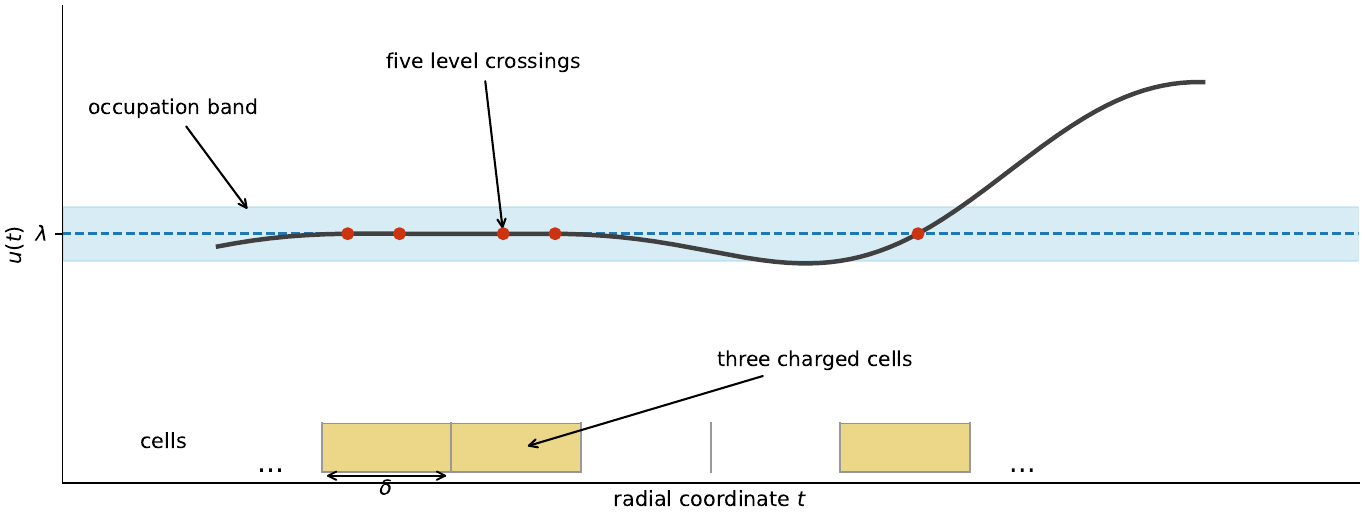}
\caption{A schematic profile near a level and the corresponding charged
cells. Five level crossings may contribute to the total cycle count while
charging only three radial cells.}
\label{fig:cells}
\end{figure}

\begin{theorem}\label{thm:cells}
For $0<\gamma<\sqrt2$, there exists $e_\gamma>0$ such that
\[
 \Pp\{B_\delta\le\delta^{-1+e_\gamma}\}\longrightarrow1.
\]
For $\sqrt2\le\gamma<2$,
\[
 \frac{\log(1+B_\delta)}{\log(1/\delta)}
 \xrightarrow{\Pp}
 1-\frac12\left(\frac\gamma2-\frac1\gamma\right)^2.
\]
\end{theorem}

The threshold $\gamma=\sqrt2$ is the critical charge of the
one-dimensional circle GMC sampled during one turn. At and above this
threshold, the fixed-radius limit loses its random contribution, while
exceptional starting radii still encounter the planar peaks responsible
for cycles. Their abundance determines the occupied-cell exponent for
$\gamma\ge\sqrt2$, which equals one precisely at the critical charge.

\medskip
Section~\ref{sec:preliminaries} recalls the Gaussian and chaos
constructions and the area formula. Section~\ref{sec:smooth-return}
records the return-map identities and the regular-level lemma.
Sections~\ref{sec:linear-counts}--\ref{sec:cells} prove
Theorems~\ref{thm:linear}--\ref{thm:cells}, respectively. The auxiliary
estimates are collected in the appendices.

\section{Preliminaries}\label{sec:preliminaries}

\subsection{Gaussian coordinates}

For the unit-circle-pinned whole-plane GFF~\cite{Sheff,DS}, the covariance kernel is
\[
 G(z,w)=\log\frac{(1\vee|z|)(1\vee|w|)}{|z-w|}.
\]
In logarithmic polar coordinates, for $s,t>0$, the covariance kernel
(understood away from the diagonal) is
\begin{equation}\label{eq:pre-covariance}
 \E[h(t,\theta)h(s,\phi)]
   =\min(t,s)+\sum_{n\ge1}\frac{e^{-n|t-s|}}n
                           \cos n(\theta-\phi).
\end{equation}
Equivalently, as random distributions,
\begin{equation}\label{eq:pre-modes}
 h(t,\theta)=B_t+\sum_{n\ge1}
       [A_n(t)\cos(n\theta)+D_n(t)\sin(n\theta)],
\end{equation}
where $B$ is standard Brownian motion, the $A_n,D_n$ are mutually
independent stationary Ornstein--Uhlenbeck processes independent of $B$,
and
\[
 \E[A_n(t)A_n(s)]=\E[D_n(t)D_n(s)]=n^{-1}e^{-n|t-s|}.
\]
We write $\rho_\delta(x)=\delta^{-1}\rho(x/\delta)$,
$\psi_\delta$ for the periodization of
$\delta^{-1}\psi(\cdot/\delta)$, and
$\widehat g(u)=\int_{\mathbb R}e^{-iux}g(x)\,dx$.
Thus $h_\delta=\rho_\delta*_t\psi_\delta*_\theta h$.

For real smooth functions of compact support, use the Dirichlet pairing
\[
 \langle u,v\rangle_\nabla
   =\frac1{2\pi}\int_{\mathbb C}\nabla u(z)\cdot\nabla v(z)\,dA(z),
 \qquad \|u\|_\nabla^2=\langle u,u\rangle_\nabla.
\]
Let $e\in C_c^\infty(\mathbb C\setminus\{|z|=1\})$ be real and nonzero;
the pairing with $h$ is defined by Gaussian extension. With our covariance
normalization, the Dirichlet-space projection
\cite[Section~2.4]{Sheff} is
\begin{equation}\label{eq:pre-gaussian-coordinate}
 h=\xi e+V,\qquad
 \xi=\frac{\langle h,e\rangle_\nabla}{\|e\|_\nabla^2}
       \sim N(0,\|e\|_\nabla^{-2}),\qquad \xi\text{ is independent of }V.
\end{equation}

\subsection{Circle and planar chaos}

Fix a compact interval $K_1\Subset(-\log r_+,-\log r_-)$ containing $K$ and $t_*$
in its interior. Let $\delta_0\in(0,e^{-1})$ be small enough that
the smoothing kernels on $K_1\times\T$ remain inside
$(0,\infty)\times\T$ for $0<\delta<\delta_0$. For $\alpha>0$, put
\begin{align*}
 \nu_{\alpha,t,\delta}(d\theta)
 &=e^{\alpha h_\delta(t,\theta)-\frac12\alpha^2\Var h_\delta(t,\theta)}
       \;d\theta,\qquad t\in K_1,\\
 \mu_{\alpha,\delta}(dt\,d\theta)
 &=e^{\alpha h_\delta(t,\theta)-\frac12\alpha^2\Var h_\delta(t,\theta)}
       e^{-2t}\,dt\,d\theta.
\end{align*}
Write $\mu_\alpha$ for the planar GMC of $h$ with reference measure
$e^{-2t}\,dt\,d\theta$ on $K_1\times\T$.
The planar limit follows from \cite[Theorem~1.1]{Ber}
in logarithmic coordinate charts.
For a fixed $t$, the approximation $h_\delta(t,\cdot)$ also smooths
in the radial variable; the circle limit follows from the general
Gaussian approximation theorem \cite[Theorem~25]{Shamov}.
The required covariance and moment bounds are verified in
Lemma~\ref{lem:pre-regularization}.

\begin{proposition}\label{prop:pre-subcritical}
For each $t\in K_1$, $g\in C(\T)$ and
$F\in C(K_1\times\T)$,
\begin{align*}
 \lim_{\delta\downarrow0}\E\left|
    \int_{\T}g\,d\nu_{\alpha,t,\delta}
    -\int_{\T}g\,d\nu_{\alpha,t}\right|&=0,
          &&0<\alpha<\sqrt2,\\
 \lim_{\delta\downarrow0}\E\left|
    \int_{K_1\times\T}F\,d\mu_{\alpha,\delta}
    -\int_{K_1\times\T}F\,d\mu_\alpha\right|&=0,
          &&0<\alpha<2.
\end{align*}
Moreover,
\[
 \E\nu_{\alpha,t}(d\theta)=d\theta,\qquad
 \E\mu_\alpha(dt\,d\theta)=e^{-2t}\,dt\,d\theta.
\]
The limits do not depend on $\rho,\psi$.
\end{proposition}

The limits are nonatomic \cite[Theorem~2.6]{RVreview}.
The circle-mass moment bounds and positivity on nonempty open arcs
are given in Lemma~\ref{lem:pre-regularization}.

For $n\ge2$, define the angular Fourier truncation
\[
 h^{(n)}(t,\theta)=B_t+\sum_{k=1}^n
       [A_k(t)\cos(k\theta)+D_k(t)\sin(k\theta)],\qquad
 \Var h^{(n)}(t,\theta)=t+\sum_{k=1}^n k^{-1}.
\]
The Fourier case of \cite[Theorem~1.3 and Section~6]{JScrit},
with its independent zero mode restored, gives the critical limit,
identified with the critical chaos of \cite[Theorem~4]{DRSV}.

\begin{proposition}\label{prop:pre-critical}
For every $t>0$, $g\in C(\T)$ and $0<p<1$,
\[
 \lim_{n\to\infty}\E\left|
    \sqrt{\log n}\int_\T g(\theta)
       e^{\sqrt2h^{(n)}(t,\theta)-\Var h^{(n)}(t,\theta)}\,d\theta
       -\int_\T g(\theta)\,\nu_{\sqrt2,t}(d\theta)
          \right|^p=0.
\]
Moreover,
\[
 0<\nu_{\sqrt2,t}(\T)<\infty,\qquad
 \sup_{\theta\in\T}\nu_{\sqrt2,t}(\{\theta\})=0
 \qquad\Pp\text{-almost surely}.
\]
\end{proposition}

\subsection{The area formula}

The area formula converts weighted sums over level crossings into
integrals over the initial radius~\cite[Proposition~6.1 and Remark~3]{AW}.
\begin{proposition}\label{prop:pre-area}
For $g\in C^1$ on a neighbourhood of $I$ and measurable
$\zeta:I\times\mathbb R\to[0,\infty]$, the area formula gives
\begin{equation}\label{eq:pre-area}
 \int_{\mathbb R}\sum_{\substack{r\in\operatorname{int}I\\g(r)=y}}
       \zeta(r,y)\,dy
 =\int_I\zeta(r,g(r))|g'(r)|\,dr.
\end{equation}
\end{proposition}

\begin{corollary}\label{cor:pre-conditional-area}
If $g$ and $\zeta$ are $\sigma(V)$-measurable random functions
satisfying the conditions of Proposition~\ref{prop:pre-area}
almost surely, and $\xi$ is independent of $V$ with density
$p_\xi$, then
\begin{equation}\label{eq:pre-conditional-area}
 \E\left[\sum_{\substack{r\in\operatorname{int}I\\g(r)=\xi}}
        \zeta(r,\xi)\,\middle|\,V\right]
 =\int_I\zeta(r,g(r))p_\xi(g(r))|g'(r)|\,dr
 \qquad\Pp\text{-almost surely}.
\end{equation}
\end{corollary}
\section{Return-map identities and regular levels}\label{sec:smooth-return}

Fix a compact interval $I_1\Subset(r_-,r_+)$ whose interior contains
$I$ and $r_*$, with $-\log I_1\subset\operatorname{int}K_1$.
For either smooth load $U_\delta$ in the Introduction,
put
\[
 H_\lambda(r,\theta)=U_\delta(-\log r,\theta)-\lambda\beta(\theta),
 \qquad
 Y_\lambda(r,\theta)=\int_{r_*}^r H_\lambda(s,\theta)\,ds.
\]
With $X=f+\eta Y_\lambda$, the radial velocity
in~\eqref{eq:flow} is
\begin{equation}\label{eq:smooth-velocity}
 b_{\eta,\lambda}(r,\theta)
 =\frac{\eta w(\theta)H_\lambda(r,\theta)
        -\eta^2H_\lambda(r,\theta)\partial_\theta Y_\lambda(r,\theta)}
       {1+\eta^2H_\lambda(r,\theta)^2}.
\end{equation}
For a smooth one-parameter family of such velocities $b^z$,
write $R^z(v;r)$ for its flow. As long as the trajectory stays inside
the annulus, differentiation gives
\begin{align}
 \partial_rR^z(v;r)
 &=\exp\left\{\int_0^v
       \partial_rb^z(R^z(u;r),u)\,du\right\}>0,
       \label{eq:smooth-flow-jacobian}\\
 \partial_zR^z(v;r)
 &=\partial_rR^z(v;r)\int_0^v
       \frac{\partial_zb^z(R^z(u;r),u)}
            {\partial_rR^z(u;r)}\,du.
       \label{eq:smooth-bias-response}
\end{align}

The level regularity used in the counting arguments follows from
one Gaussian coordinate. Set
\[
 J_{w,\delta}(t)=\frac1C\int_\T
          w(\theta)U_\delta(t,\theta)\,d\theta.
\]
For the exponential load, take $f(\theta)=a\cos\theta$ and
$\beta(\theta)=\sin\theta$, so that $J_{w,\delta}=J_\delta$.

\begin{lemma}\label{lem:smooth-random-level}
For every fixed $\lambda\in\mathbb R$ and all sufficiently small
deterministic $\delta>0$, almost surely,
\[
 J_{w,\delta}(t)\ne\lambda\quad(t\in\partial K),\qquad
 \partial_tJ_{w,\delta}(t)\ne0
       \quad(t\in K,\ J_{w,\delta}(t)=\lambda).
\]
\end{lemma}

\begin{proof}
Choose a smooth Cameron--Martin function $e$, supported away from
the unit circle and equal to $w(\theta)$ for the linear load, or to
$\sin\theta$ for the exponential load, on a collar containing $I_1$
and the smoothing supports. Use~\eqref{eq:pre-gaussian-coordinate}
and let $V_\delta$ denote the smoothed field. Conditional on $V$, denote by $j_\delta(r,z)$
the value of $J_{w,\delta}(-\log r)$ with $\xi$ replaced by $z$.

For the linear load,
\[
 j_\delta(r,z)=j_\delta(r,0)+d_\delta z,\qquad
 d_\delta=\frac1C\int_\T w(\psi_\delta*w)\,d\theta
 \longrightarrow\frac{\|w\|_{L^2(\T)}^2}{C}\ne0.
\]
For the exponential load, put
$q_\delta=\widehat\psi(\delta)
 =\int_\mathbb R\psi(x)\cos(\delta x)\,dx\to1$.
For all sufficiently small $\delta$, $q_\delta>0$ and
\begin{align*}
 j_\delta(r,z)
 &=\frac1{\pi\gamma}\int_\T\sin\theta\,
   e^{\gamma V_\delta(-\log r,\theta)+\gamma q_\delta z\sin\theta
      -\frac{\gamma^2}{2}\Var h_\delta(-\log r,\theta)}\,d\theta,\\
 \partial_zj_\delta(r,z)
 &=\frac{q_\delta}{\pi}\int_\T\sin^2\theta\,
   e^{\gamma V_\delta(-\log r,\theta)+\gamma q_\delta z\sin\theta
      -\frac{\gamma^2}{2}\Var h_\delta(-\log r,\theta)}\,d\theta>0.
\end{align*}
The arcs where $\sin\theta\ge1/2$ and
$\sin\theta\le-1/2$ give, uniformly for $r\in I_1$,
\[
 \lim_{z\to+\infty}\inf_{r\in I_1}j_\delta(r,z)=+\infty,
 \qquad
 \lim_{z\to-\infty}\sup_{r\in I_1}j_\delta(r,z)=-\infty.
\]
Thus in either case there is a unique smooth function $g_\delta$
on $I_1$ such that
\[
 j_\delta(r,g_\delta(r))=\lambda,\qquad
 J_{w,\delta}(-\log r)=\lambda
       \ \Longleftrightarrow\ \xi=g_\delta(r).
\]
Implicit differentiation gives, at $\xi=g_\delta(r)$,
\[
 \partial_tJ_{w,\delta}(-\log r)
  =r\,\partial_zj_\delta(r,g_\delta(r))\,g_\delta'(r),
 \qquad \partial_zj_\delta(r,g_\delta(r))\ne0.
\]
By Sard's theorem,
\[
 \operatorname{Leb}\!\left(
 g_\delta(\{r\in I:g_\delta'(r)=0\})
       \cup g_\delta(\partial I)\right)=0.
\]
Conditionally on $V$, $\xi$ has a Gaussian density and hence avoids
this set almost surely.
\end{proof}

\section{Gaussian cycle counts}\label{sec:linear-counts}

We prove Theorem~\ref{thm:linear} by comparing the return map with
Gaussian crossings along prescribed paths. The field estimates are proved
in Appendix~\ref{app:linear-gaussian}, and the crossing and profile estimates
in Appendix~\ref{app:linear-profile}.

\subsection{The angular projection and Gaussian coordinates}

Write
\[
 a_n=\frac1C\int_\T w(\theta)\cos(n\theta)\,d\theta,\qquad
 b_n=\frac1C\int_\T w(\theta)\sin(n\theta)\,d\theta .
\]
Since $\int_\T w=0$, the decomposition~\eqref{eq:pre-modes} gives
\[
 S_w(t)=\sum_{n\ge1}\bigl[a_nA_n(t)+b_nD_n(t)\bigr],\qquad
 \sigma_w^2=2\sum_{n\ge1}(a_n^2+b_n^2)
           =\frac{2\pi\|w\|_{L^2(\T)}^2}{C^2}.
\]
The coefficients decrease faster than any power of $n$. The OU equations give
\[
 \E\sup_{t\in K_1}(|A_n(t)|+|D_n(t)|)\le c_1(1+\sqrt n),\qquad
 \sum_{n\ge1}n(|a_n|+|b_n|)(1+\sqrt n)<\infty.
\]
Consequently, on each compact time interval,
\[
 dS_w(t)=b_w(t)\,dt+\sigma_w\,dW_t,\qquad
 b_w(t)=-\sum_{n\ge1}n\bigl[a_nA_n(t)+b_nD_n(t)\bigr],
\]
where $W$ is Brownian motion in the mode filtration and the drift
series converges uniformly almost surely. The occupation-density
formula~\cite[Chapter~VI, Corollary~1.6 and Theorem~1.7]{RY} identifies
$\ell_{S_w}^\lambda$ with semimartingale local time divided by
$\sigma_w^2$; it has no time atoms. Put
\[
 a_w=\sqrt{\frac2\pi}\,\sigma_w\|\rho\|_{L^2(\mathbb R)}
     =\frac{2\|w\|_{L^2(\T)}\|\rho\|_{L^2(\mathbb R)}}{|C|}.
\]

Use the Gaussian coordinate from Lemma~\ref{lem:smooth-random-level},
with $e=w$ on a collar containing $I_1$ and all smoothing supports.
Thus $h=\xi e+V$, with $\xi$ independent of $V$. Put
\[
 w_\delta=\psi_\delta*w,\qquad
 d_\delta=\frac1C\int_\T w w_\delta\,d\theta
       \longrightarrow d_*:=\frac{\|w\|_{L^2(\T)}^2}{C}\ne0,
 \qquad t_r=-\log r .
\]
For $z\in\mathbb R$, let $P_\delta^z$ and $R^z$ be the return
map and trajectory with field $V+ze$. Define
\begin{align*}
 H_z(r,\theta)&=V_\delta(t_r,\theta)+z w_\delta(\theta)
                         -\lambda\beta(\theta),\\
 T_z(r,\theta)&=\int_{r_*}^r\partial_\theta H_z(s,\theta)\,ds,\qquad
 A_z(r,v)=\int_0^v w(\theta)H_z(r,\theta)\,d\theta .
\end{align*}
Thus $P_\delta^\xi=P_\delta$. For each fixed $M<\infty$, the
estimates below are uniform for $|z|\le M$ on a fixed collar of $I_1$.

\subsection{Field estimates and the return map}

Put $L_\delta=1+\log(1/\delta)$ for $0<\delta<e^{-1}$ and
$\|Y\|_p=(\E|Y|^p)^{1/p}$ for $p>0$.
Unless indicated otherwise, supremum norms include the radial, angular
and $z$ variables; implicit constants are independent of $\delta,\eta$.
Define the unsmoothed partial integral
\[
 A_z^0(r,v)=\int_0^v w(\theta)
       [V(t_r,\theta)+z w(\theta)-\lambda\beta(\theta)]\,d\theta
\]
in mean square, using its continuous version below. Fix
$1/2<\alpha<1$.

\begin{lemma}\label{lem:linear-fields}
The load and its first derivatives satisfy
\begin{equation}\label{eq:linear-field-sup}
 \begin{aligned}
 \|H_z\|_\infty&=O_{\Pp}(L_\delta),\\
 \|\partial_rH_z\|_\infty+\|\partial_\theta H_z\|_\infty
       &=O_{\Pp}(\delta^{-1}\sqrt{L_\delta}).
 \end{aligned}
\end{equation}
For the radial and angular primitives, we have
\[
 \begin{aligned}
 \|T_z\|_\infty+\|\partial_r A_z\|_\infty
       &=O_{\Pp}(\delta^{-1/2}\sqrt{L_\delta}),\\
 \|\partial_{rr}A_z\|_\infty
       &=O_{\Pp}(\delta^{-3/2}\sqrt{L_\delta}).
 \end{aligned}
\]
The angular primitive satisfies
\begin{equation}\label{eq:linear-primitive-limit}
 \begin{aligned}
 \|A_z-A_z^0\|_\infty&\xrightarrow{\Pp}0,\\
 \sup_{r,|z|\le M}\|A_z(r,\cdot)\|_{C^\alpha([0,2\pi])}
       &=O_{\Pp}(1).
 \end{aligned}
\end{equation}
\end{lemma}

Fix $\kappa_0<\infty$ and $0<\eta\le\kappa_0\delta$.
For a trajectory completing a turn, put
\[
 m_\delta^z(r,v)=\frac{-\log R^z(v;r)-t_r}{\delta}.
\]
All estimates below are uniform for $r\in I$, $|z|\le M$
and $0\le v\le2\pi$.

\begin{lemma}\label{lem:linear-return}
With probability tending to one, all these trajectories complete a turn.
The displacements satisfy
\begin{equation}\label{eq:linear-partial-return}
 \frac{R^z(v;r)-r}{\eta}-A_z(r,v)
       =O_{\Pp}(\eta\delta^{-1/2}L_\delta^3).
\end{equation}
For the flow derivatives,
\begin{equation}\label{eq:linear-return-derivatives}
 \begin{aligned}
 \log\partial_rR^z(v;r)
       &=O_{\Pp}(\eta\delta^{-1/2}L_\delta^3),\\
 \frac{\partial_zP_\delta^z(r)}{\eta C d_\delta}-1
       &=O_{\Pp}(\eta\delta^{-1/2}L_\delta^3).
 \end{aligned}
\end{equation}
The excursions obey
\[
 \sup_{r,|z|\le M}\|m_\delta^z(r,\cdot)\|_{C^\alpha([0,2\pi])}
       =O_{\Pp}(1).
\]
\end{lemma}

\begin{proof}
The velocity~\eqref{eq:smooth-velocity}, with $H_\lambda$ replaced by
$H_z$, is
\[
 b_z=\eta\partial_v A_z+\eta^2E_z,\qquad
 E_z=\frac{-H_zT_z-\eta wH_z^3}{1+\eta^2H_z^2}.
\]
Lemma~\ref{lem:linear-fields} and
$\partial_rT_z=\partial_\theta H_z$ imply
\begin{align*}
 \|b_z\|_\infty&=O_{\Pp}(\eta L_\delta),&
 \|\partial_rb_z\|_\infty&=O_{\Pp}(\eta\delta^{-1}L_\delta^2),\\
 \|E_z\|_\infty+\|\partial_zE_z\|_\infty
       &=O_{\Pp}(\delta^{-1/2}L_\delta^2),&
 \|\partial_rE_z\|_\infty
       &=O_{\Pp}(\delta^{-3/2}L_\delta^2).
\end{align*}
Up to the first exit from the collar,
$\sup|R^z-r|\le2\pi\|b_z\|_\infty=O_{\Pp}(\eta L_\delta)=o_{\Pp}(1)$.
The fixed collar width excludes exit with probability tending to one. Integrating
$A_z$ along the trajectory gives
\[
\begin{aligned}
 \frac{R^z(v;r)-r}{\eta}
 &=A_z(R^z(v;r),v)
   -\int_0^v\partial_rA_z(R^z(u;r),u)b_z(R^z(u;r),u)\,du\\
 &\quad+\eta\int_0^vE_z(R^z(u;r),u)\,du.
\end{aligned}
\]
The same integration by parts for $\partial_rA_z$ gives
\[
\begin{aligned}
 \log\partial_rR^z(v;r)
 &=\eta\partial_rA_z(R^z(v;r),v)
   -\eta\int_0^v\partial_{rr}A_z(R^z(u;r),u)b_z(R^z(u;r),u)\,du\\
 &\quad+\eta^2\int_0^v\partial_rE_z(R^z(u;r),u)\,du.
\end{aligned}
\]
Hence
\[
 \sup\left|\frac{R^z-r}{\eta}-A_z(r,v)\right|
 +\sup|\log\partial_rR^z|
 =O_{\Pp}(\eta\delta^{-1/2}L_\delta^3)
 =O_{\Pp}(\sqrt\delta L_\delta^3).
\]
Since $\partial_zH_z=w_\delta$,
\[
 \partial_zP_\delta^z(r)
 =\partial_rR^z(2\pi;r)
  \int_0^{2\pi}
    \frac{\eta w(u)w_\delta(u)+\eta^2\partial_zE_z(R^z(u;r),u)}
         {\partial_rR^z(u;r)}\,du .
\]
Since $Cd_\delta\to\|w\|_{L^2(\T)}^2>0$, this proves
the second estimate in~\eqref{eq:linear-return-derivatives}.

Expanding $-\log R^z$ gives
\[
 \left\|m_\delta^z(r,\cdot)
       +\frac{\eta}{\delta r}A_z(r,\cdot)\right\|_\infty
       =O_{\Pp}(\sqrt\delta L_\delta^4).
\]
Both terms have Lipschitz norm $O_{\Pp}(L_\delta^2)$. For their
difference $u$, interpolation gives
\[
 [u]_{C^\alpha}\le
  2\|u\|_\infty^{1-\alpha}\|u'\|_\infty^\alpha=o_{\Pp}(1).
\]
Combine this with~\eqref{eq:linear-primitive-limit}.
\end{proof}

\subsection{Crossings along prescribed paths}

For a deterministic continuous profile $m:[0,2\pi]\to\mathbb R$, set
\[
 X_\delta^m(t)=\frac1C\int_\T w(\theta)
               h_\delta(t+\delta m(\theta),\theta)\,d\theta .
\]
\begin{lemma}\label{lem:linear-gaussian}
The positions satisfy
\[
 \sup_{t\in K}\|X_\delta^m(t)-S_w(t)\|_2
       =O_m(\sqrt\delta).
\]
The first two derivatives satisfy
\begin{equation}\label{eq:linear-profile-derivatives}
 \Var(\partial_t^kX_\delta^m(t))\le c_m\delta^{1-2k},
       \qquad k=1,2,
\end{equation}
and the normalized first derivative has limiting variance
\begin{equation}\label{eq:linear-profile-variance}
 \delta\Var(\partial_tX_\delta^m(t))
       \longrightarrow\sigma_w^2\|\rho\|_2^2.
\end{equation}
For distinct $t_1,\ldots,t_k\in K$, let $Z_1,\ldots,Z_k$ be
independent standard Gaussian variables, independent of
$(S_w(t_i))_{i=1}^k$. Then
\[
 \left((X_\delta^m(t_i))_{i=1}^k,
       (\sqrt\delta\,\partial_tX_\delta^m(t_i))_{i=1}^k\right)
 \xrightarrow{\mathrm d}
 \left((S_w(t_i))_{i=1}^k,
       (\sigma_w\|\rho\|_2 Z_i)_{i=1}^k\right).
\]
\end{lemma}

Let $n_\delta^m(B)$ count the interior solutions of
$X_\delta^m(t)=\lambda$ in an interval $B\subset K$.

\begin{lemma}\label{lem:linear-profile}
For every compact interval $B\subset K$,
\[
 \sqrt\delta\,n_\delta^m(B)
       \longrightarrow a_w\ell_{S_w}^\lambda(B)
       \qquad\text{in }L^2.
\]
\end{lemma}

To allow profiles depending on $V$, fix $b>0$ and put
\[
 \mathcal M_b=\{m\in C^\alpha([0,2\pi]):\|m\|_{C^\alpha}\le b\},
\]
with the supremum distance. Reduce $\delta_0$, depending on $b$, so that
all shifted arguments and smoothing supports stay in the larger collar.
The change in value is measured by
\[
 G_{\delta,0}(t,m)
 =\frac1{C\sqrt\delta}\int_\T w(\theta)
     [V_\delta(t+\delta m(\theta),\theta)-V_\delta(t,\theta)]\,d\theta,
\]
and the normalized derivatives by
\[
 G_{\delta,k}(t,m)
 =\frac{\delta^{k-1/2}}C\int_\T w(\theta)
       \partial_t^kV_\delta(t+\delta m(\theta),\theta)\,d\theta,
       \qquad k=1,2.
\]

\begin{lemma}\label{lem:linear-uniform}
For $0<p<\infty$ and $k=0,1,2$,
\begin{equation}\label{eq:linear-profile-moments}
 \sup_{t\in K,\,0<\delta<\delta_0}
 \E\sup_{m\in\mathcal M_b}|G_{\delta,k}(t,m)|^p<\infty.
\end{equation}
There is a deterministic
$\omega_b(\varepsilon)\downarrow0$ such that
\begin{equation}\label{eq:linear-profile-modulus}
 \sup_{t\in K,\,0<\delta<\delta_0}
 \E\sup_{\substack{m,\widetilde m\in\mathcal M_b\\
              \|m-\widetilde m\|_\infty\le\varepsilon}}
 |G_{\delta,k}(t,m)-G_{\delta,k}(t,\widetilde m)|
 \le\omega_b(\varepsilon),\qquad k=0,1,2.
\end{equation}
\end{lemma}

For $m\in\mathcal M_b$ and $r\in I$, put
$s_m(\theta)=r e^{-\delta m(\theta)}$.

\begin{lemma}\label{lem:linear-quadratic}
The height corrections satisfy
\begin{align}
 \sup_{r\in I}\E\sup_{\substack{m\in\mathcal M_b\\|z|\le M}}
 \left|\sqrt\delta\int_\T
           H_z(s_m,\theta)T_z(s_m,\theta)\,d\theta\right|
       &\longrightarrow0,\label{eq:linear-quadratic-value}\\
 \sup_{r\in I}\E\sup_{\substack{m\in\mathcal M_b\\|z|\le M}}
 \left|\delta^{3/2}\int_\T
        \partial_rH_z(s_m,\theta)T_z(s_m,\theta)\,d\theta\right|
       &\longrightarrow0.\label{eq:linear-quadratic-derivative}
\end{align}
\end{lemma}

For $g\in C^1(I)$, let $n_g(x)$ count the interior roots of
$g(r)=x$. Fix $u\in C^2(I)$, $v\in C^1(I)$ and a partition
$r_0<\cdots<r_N$ of $I$ with maximal mesh $\Delta$.
Let $p_\xi$ be the density of $\xi$.

\begin{lemma}\label{lem:linear-count-comparison}
The crossing counts satisfy
\[
 \int_\mathbb R|n_u(x)-n_v(x)|p_\xi(x)\,dx
 \le 2\|p_\xi\|_\infty
 \left(\Delta\|u''\|_{L^1(I)}+\|u'-v'\|_{L^1(I)}
              +\sum_{j=0}^N|u(r_j)-v(r_j)|\right).
\]
\end{lemma}

\begin{proof}
Let $s_u(x)$ count changes of sign between consecutive grid values of
$u-x$, and define $s_v$ similarly. Outside critical and endpoint levels,
$s_u\le n_u$ and $s_v\le n_v$. The area formula~\eqref{eq:pre-area} gives
\begin{align*}
 \int_\mathbb R(n_u-s_u)\,dx
 &=\int_I|u'|\,dr-\sum_{j=1}^N|u(r_j)-u(r_{j-1})|
       \le \Delta\|u''\|_{L^1(I)},\\
 \int_\mathbb R|s_u-s_v|\,dx
 &\le2\sum_{j=0}^N|u(r_j)-v(r_j)|.
\end{align*}
For $v$,
\[
 \begin{aligned}
 \int_I|v'|\,dr-\sum_j|v(r_j)-v(r_{j-1})|
 &\le \int_I|u'|\,dr-\sum_j|u(r_j)-u(r_{j-1})|\\
 &\quad+\|u'-v'\|_{L^1(I)}
          +\sum_j|(u-v)(r_j)-(u-v)(r_{j-1})|\\
 &\le\Delta\|u''\|_{L^1(I)}+2\|u'-v'\|_{L^1(I)}.
 \end{aligned}
\]
The three estimates and the bound on $p_\xi$ give the claim.
\end{proof}

\subsection{Proof of Theorem~\ref{thm:linear}}

Take an arbitrary sequence $\delta\downarrow0$. Passing to a subsequence,
we may suppose that $\eta/\delta\to\kappa\in[0,\kappa_0]$.
For a prescribed profile $m$, define the residual threshold
\[
 \tau_\delta^m(r)=\frac1{d_\delta}
 \left(\lambda-\frac1C\int_\T w(\theta)
             V_\delta(t_r+\delta m(\theta),\theta)\,d\theta\right).
\]
Since $e=w$ throughout the smoothing collar,
\[
 X_\delta^m(t_r)-\lambda
       =d_\delta(\xi-\tau_\delta^m(r)).
\]
Thus Lemma~\ref{lem:linear-profile} counts crossings of
$\tau_\delta^m$ at the independent level $\xi$.

For the true return, set
\[
 \tau(r)=\frac1{d_*}
       \left(\lambda-\frac1C\int_\T w(\theta)V(t_r,\theta)\,d\theta\right).
\]
By~\eqref{eq:linear-primitive-limit},
$\|\tau_\delta^0-\tau\|_\infty\xrightarrow{\Pp}0$.
Choose $M$ so that
$\Pp\{|\xi|\ge M\}+\Pp\{\|\tau\|_\infty\ge M-2\}$
is arbitrarily small.
By Lemma~\ref{lem:linear-return},
\[
 \frac{P_\delta^z(r)-r}{\eta C d_\delta}
       =z-\tau_\delta^0(r)+o_{\Pp}(1),\qquad
 \frac{\partial_zP_\delta^z(r)}{\eta C d_\delta}=1+o_{\Pp}(1)
\]
uniformly for $r\in I$, $|z|\le M$. Since $C d_\delta>0$ for small $\delta$, the equation
$P_\delta^z(r)=r$ defines a unique smooth threshold
$z=\tau_\delta(r)$ on events $E_\delta\in\sigma(V)$ of
arbitrarily high probability. Set $\tau_\delta=0$ off $E_\delta$.
Then
\[
 \mathbf1_{E_\delta}\|\tau_\delta-\tau\|_\infty
       \xrightarrow{\Pp}0,
 \qquad
 \tau_\delta'(r)=
 \frac{1-\partial_rP_\delta^z(r)}{\partial_zP_\delta^z(r)}
          \bigg|_{z=\tau_\delta(r)}\quad\text{on }E_\delta.
\]
Conditionally on $V$, Sard's theorem excludes critical and endpoint
values of $\tau_\delta$ for $\xi$. On $E_\delta\cap\{|\xi|<M\}$,
\[
 \countm(K)=n_{\tau_\delta}(\xi).
\]

On the same events, write
\[
 m_\delta(r,v)=m_\delta^{\tau_\delta(r)}(r,v),\qquad
 m_*(r,v)=-\frac\kappa r A_{\tau(r)}^0(r,v).
\]
Set $m_\delta=0$ off $E_\delta$. Equations~\eqref{eq:linear-primitive-limit} and
\eqref{eq:linear-partial-return} imply
\begin{equation}\label{eq:linear-closing-profile}
 \mathbf1_{E_\delta}\|m_\delta-m_*\|_\infty\xrightarrow{\Pp}0,\qquad
 \sup_{r\in I}\|m_\delta(r,\cdot)\|_{C^\alpha}=O_{\Pp}(1).
\end{equation}
The limit is continuous in $r$ with values in $C([0,2\pi])$.
After increasing $b$ and fixing a sufficiently large $D$, restrict
$E_\delta$ to the event on which both profile families belong to
$\mathcal M_b$ and
\[
 \sup_{r\in I,\,|z|\le M}
 \left(\bigl|\log\partial_rP_\delta^z(r)\bigr|
       +\left|\frac{\partial_zP_\delta^z(r)}{\eta Cd_\delta}-1\right|\right)
 \le D\eta\delta^{-1/2}L_\delta^3.
\]
Lemma~\ref{lem:linear-return} and~\eqref{eq:linear-closing-profile}
make the additional failure probability arbitrarily small. We keep
the notation $E_\delta$.

At closure, the threshold error is
\[
 C d_\delta\bigl[\tau_\delta(r)
             -\tau_\delta^{m_\delta(r)}(r)\bigr]
       =-\eta\int_\T E_{\tau_\delta(r)}(R^{\tau_\delta(r)},\theta)\,d\theta.
\]
The quadratic term is controlled by
\eqref{eq:linear-quadratic-value}. Since
$E_z+H_zT_z=\eta H_z^3(\eta T_z-w)/(1+\eta^2H_z^2)$,
\eqref{eq:linear-local-moments} gives
\[
 \delta^{-1/2}\E\sup_{m,z}
 \left|\eta\int_\T(E_z+H_zT_z)(s_m,\theta)\,d\theta\right|
 \le c_{b,M}\bigl(\delta^{3/2}L_\delta^{3/2}
                         +\delta^2L_\delta^{3/2}\bigr)=o(1).
\]
For the derivative error, the exact velocity gives
\begin{equation}\label{eq:linear-exact-velocity-derivative}
 \partial_rb_z
 =\eta(w-\eta T_z)\partial_rH_z
       \frac{1-\eta^2H_z^2}{(1+\eta^2H_z^2)^2}
    -\frac{\eta^2H_z\partial_\theta H_z}{1+\eta^2H_z^2}.
\end{equation}
For a fixed profile $m$, differentiation gives
\[
 \begin{aligned}
 \partial_r\tau_\delta^m(r)
 &=\frac1{rCd_\delta}\int_\T w(\theta)
       \partial_tV_\delta(t_r+\delta m(\theta),\theta)\,d\theta,\\
 \partial_{rr}\tau_\delta^m(r)
 &=-\frac1{r^2Cd_\delta}\int_\T w(\theta)
       (\partial_t+\partial_{tt})V_\delta
       (t_r+\delta m(\theta),\theta)\,d\theta.
 \end{aligned}
\]
Set $z=\tau_\delta(r)$ and $R(v)=R^z(v;r)$. In
$\partial_r\tau_\delta^{m_\delta(r)}$, keep the profile fixed.
In the following integrals, evaluate $H_z,T_z$ and their derivatives
at $(R(v),v)$. Equations~\eqref{eq:linear-exact-velocity-derivative}
and~\eqref{eq:smooth-flow-jacobian} give the exact identity
\[
\begin{aligned}
 &-\frac{\log\partial_rP_\delta^z(r)}{\eta Cd_\delta}
      -\partial_r\tau_\delta^{m_\delta(r)}(r)\\
 &=\frac1{Cd_\delta}\int_\T
   w(v)\left(\frac1{R(v)}-\frac1r\right)
                  \partial_tV_\delta(-\log R(v),v)\,dv\\
 &\quad+\frac1{Cd_\delta}\int_\T
     w\,\partial_rH_z\left(
           1-\frac{1-\eta^2H_z^2}{(1+\eta^2H_z^2)^2}\right)\,dv\\
 &\quad+\frac{\eta}{Cd_\delta}\int_\T
       T_z\partial_rH_z\,
           \frac{1-\eta^2H_z^2}{(1+\eta^2H_z^2)^2}\,dv
   +\frac{\eta}{Cd_\delta}\int_\T
      \frac{H_z\partial_\theta H_z}{1+\eta^2H_z^2}\,dv.
\end{aligned}
\]
On the profile ball, $|R(v)-r|\le c_b\delta$. Separating the
third integral into its coefficient-one part and its remainder,
\eqref{eq:linear-quadratic-derivative} and
\eqref{eq:linear-local-moments} give
\[
\begin{aligned}
 &\sup_{r\in I}\E\left[\mathbf1_{E_\delta}\sqrt\delta
  \left|\frac{\log\partial_rP_\delta^{\tau_\delta(r)}(r)}{\eta Cd_\delta}
                +\partial_r\tau_\delta^{m_\delta(r)}(r)\right|
              \right]\\
 &\quad\le c\frac{\eta}{\delta}
   \sup_{r\in I}\E\sup_{\substack{m\in\mathcal M_b\\|z|\le M}}
       \left|\delta^{3/2}\int_\T
                 \partial_rH_z(s_m,v)T_z(s_m,v)\,dv\right|\\
 &\qquad+c_{b,M}\left(\sqrt\delta
           +\eta\delta^{-1/2}\sqrt{L_\delta}
           +\eta^2\delta^{-1/2}L_\delta
           +\eta^3\delta^{-1}L_\delta\right)
       \longrightarrow0.
\end{aligned}
\]
On $E_\delta$,
\[
\begin{aligned}
 &\sqrt\delta\left|
  \frac{1-\partial_rP_\delta^z(r)}{\partial_zP_\delta^z(r)}
  +\frac{\log\partial_rP_\delta^z(r)}{\eta Cd_\delta}
  \right|\\
 &\quad\le\frac{c\sqrt\delta}{\eta}
  \left[|\log\partial_rP_\delta^z(r)|^2
  +|\log\partial_rP_\delta^z(r)|
   \left|\frac{\partial_zP_\delta^z(r)}{\eta Cd_\delta}-1\right|\right]
 \le c_D\eta\delta^{-1/2}L_\delta^6=o(1).
\end{aligned}
\]
Together with the preceding estimate and
\eqref{eq:linear-quadratic-value}, this yields
\begin{equation}\label{eq:linear-threshold-error}
 \sup_{r\in I}\E\left[\mathbf1_{E_\delta}
 \left(\delta^{-1/2}
          |\tau_\delta(r)-\tau_\delta^{m_\delta(r)}(r)|
       +\sqrt\delta
          |\tau_\delta'(r)
                 -\partial_r\tau_\delta^{m_\delta(r)}(r)|\right)\right]
       \longrightarrow0.
\end{equation}
To freeze the profile on radial intervals, fix $\varepsilon>0$.
By continuity of $m_*$, choose a deterministic finite partition
$I=\bigcup_j I_j$ such that, outside an event of arbitrarily small
probability, its oscillation on each $I_j$ is at most $\varepsilon$
in supremum norm. Choose a deterministic finite $\varepsilon$-net
$\{m^1,\ldots,m^N\}$ of $\mathcal M_b$. On each $I_j$, let $m_j$
be a nearest net point to
$m_*$ at its left endpoint, with ties broken in a fixed order.
These choices depend only on $V$. By~\eqref{eq:linear-closing-profile},
there are events $E_\delta'\in\sigma(V)$, $E_\delta'\subset E_\delta$,
with arbitrarily small $\Pp(E_\delta\setminus E_\delta')$, on which
\[
 \sup_{r\in I_j}\|m_\delta(r)-m_j\|_\infty\le3\varepsilon.
\]
The modulus estimate~\eqref{eq:linear-profile-modulus} and
\eqref{eq:linear-threshold-error} give
\begin{align}
 \sup_{r\in I_j}\E\left[\mathbf1_{E_\delta'}
          \delta^{-1/2}|\tau_\delta(r)-\tau_\delta^{m_j}(r)|\right]
       &\le o(1)+c\omega_b(3\varepsilon),\label{eq:linear-frozen-value}\\
 \sup_{r\in I_j}\E\left[\mathbf1_{E_\delta'}
          \sqrt\delta|\tau_\delta'(r)
                       -\partial_r\tau_\delta^{m_j}(r)|\right]
       &\le o(1)+c\omega_b(3\varepsilon).
       \label{eq:linear-frozen-derivative}
\end{align}
The formula for $\partial_{rr}\tau_\delta^m$ above and
\eqref{eq:linear-profile-moments}, $k=1,2$, give
\[
 \sup_{r\in I}\E\sup_{m\in\mathcal M_b}
           \delta^{3/2}|\partial_{rr}\tau_\delta^m(r)|\le c_b.
\]

Fix $0<\varepsilon_0<1$. Conditionally on $V$, apply
Lemma~\ref{lem:linear-count-comparison} on each $I_j$, taking
$u=\tau_\delta^{m_j}$ and $v=\tau_\delta$, with mesh at
most $\varepsilon_0\delta$ and at most
$2+|I_j|/(\varepsilon_0\delta)$ nodes. Equations
\eqref{eq:linear-frozen-value}--\eqref{eq:linear-frozen-derivative}
then yield
\begin{multline}\label{eq:linear-final-comparison}
 \limsup_{\delta\downarrow0}
 \E\left[\mathbf1_{E_\delta'}\mathbf1_{\{|\xi|<M\}}\sqrt\delta
  \left|\countm(K)-\sum_j n_\delta^{m_j}(-\log I_j)\right|\right]\\
 \le c_b\varepsilon_0+c(1+\varepsilon_0^{-1})\omega_b(3\varepsilon).
\end{multline}
The conditional Gaussian level almost surely avoids the finitely
many block endpoints. The restriction
$|\xi|<M$ can be dropped from the positive comparison terms when
integrating against its bounded density.

Since each $m_j$ belongs to the fixed finite net, Lemma~\ref{lem:linear-profile}
gives
\[
\begin{aligned}
 &\left|\sqrt\delta\sum_j n_\delta^{m_j}(-\log I_j)
             -a_w\ell_{S_w}^\lambda(K)\right|\\
 &\quad\le \sum_j\max_{1\le k\le N}
 \left|\sqrt\delta\,n_\delta^{m^k}(-\log I_j)
             -a_w\ell_{S_w}^\lambda(-\log I_j)\right|
 \xrightarrow{\Pp}0.
\end{aligned}
\]
Let $\delta\downarrow0$, $\varepsilon\downarrow0$ and
$\varepsilon_0\downarrow0$ in this order in
\eqref{eq:linear-final-comparison}. Markov's inequality and removal
of the localizations yield the total-count limit. Its independence
of $\kappa$ removes the subsequence selection.

Apply the same argument on each interval of a finite deterministic
partition of $K$. Its endpoints have zero local-time mass. For
$g\in C(K)$ and a step approximation $g_0$,
\[
 \left|\sqrt\delta\int_K(g-g_0)\,d\countm\right|
 \le\|g-g_0\|_\infty\sqrt\delta\,\countm(K),
\]
while the analogous bound holds for $a_w\ell_{S_w}^\lambda$.
The total masses are tight by the count limit. Letting the approximation
error tend to zero proves weak convergence in probability.

\section{Liouville motion over one turn}\label{sec:liouville-turn}

Throughout this section, $f(\theta)=a\cos\theta$, $\beta(\theta)=\sin\theta$,
and $0<\eta\le\kappa_0\delta$ for a fixed $\kappa_0>0$.
Fix $0<\gamma<2$ and $r_0\in I$, and put $t_0=-\log r_0$.
Write
\[
 Z_\delta(t,\theta)
 =\exp\{\gamma h_\delta(t,\theta)
                      -\tfrac12\gamma^2\Var h_\delta(t,\theta)\}.
\]
Retain $H_\lambda,Y_\lambda$ from Section~\ref{sec:smooth-return}.
For the Liouville load,
\[
 H_\lambda(r,\theta)=\frac{Z_\delta(-\log r,\theta)-1}{\gamma}
                         -\lambda\sin\theta.
\]

\subsection{Loads near a fixed circle}

For $M>0$, define the log-radial interval and its density envelope by
\[
 T_{\delta,M}=[t_0-M\delta,t_0+M\delta],\qquad
 F_{\delta,M}(\theta)=\sup_{t\in T_{\delta,M}}Z_\delta(t,\theta).
\]
For fixed $M$, $T_{\delta,M}\subset K_1$ for small $\delta$.
When $0<\gamma<\sqrt2$, choose
$1<p<\min(2,2/\gamma^2)$ and put
$\zeta_\gamma(p)=p-\gamma^2p(p-1)/2>1$.
The angular intervals $A$ below satisfy $\delta\le |A|\le1$.

\begin{lemma}\label{lem:turn-strip}
For $0<\gamma<2$, the radial variation satisfies
\begin{equation}\label{eq:turn-strip-variation}
 \E\left[\delta\int_\T\sup_{t\in T_{\delta,M}}
                 |\partial_t Z_\delta(t,\theta)|\,d\theta\right]
       \le c_M.
\end{equation}
For $0<\gamma<\sqrt2$, we have
\begin{equation}\label{eq:turn-strip-moment}
 \E\!\left[\left(\int_A F_{\delta,M}(\theta)\,d\theta\right)^p\right]
       \le c_{M,p}|A|^{\zeta_\gamma(p)},
\end{equation}
and
\begin{equation}\label{eq:turn-strip-density}
 \delta\|F_{\delta,M}\|_\infty\xrightarrow{\Pp}0.
\end{equation}
For $\sqrt2\le\gamma<2$,
\begin{equation}\label{eq:turn-strip-vanishing}
 \int_\T F_{\delta,M}(\theta)\,d\theta\xrightarrow{\Pp}0.
\end{equation}
\end{lemma}

The proof is given in Appendix~\ref{app:turn-estimates}.

For $0<\gamma<\sqrt2$, bounded measurable
$m:[0,2\pi]\to\mathbb R$, and
$0\le v\le2\pi$, set
\[
 I_\delta(m,v)=\int_0^v\sin\theta\,
       Z_\delta(t_0+\delta m(\theta),\theta)\,d\theta,
 \qquad
 I_0(v)=\int_0^v\sin\theta\,\nu_{\gamma,t_0}(d\theta).
\]
Let $\mathcal C$ be a deterministic compact subset of $C([0,2\pi])$
with the supremum norm.

\begin{lemma}\label{lem:turn-profiles}
The cumulative loads satisfy
\[
 \sup_{m\in\mathcal C}\sup_{0\le v\le2\pi}
        |I_\delta(m,v)-I_0(v)|\xrightarrow{\Pp}0.
\]
\end{lemma}

\begin{proof}
For a constant profile $m\equiv m_0$, apply
\eqref{eq:pre-shifted-circle-limit} with $s_\delta=t_0+\delta m_0$.
Since the limit has no atoms, the sine-weighted cumulative integrals
converge uniformly. Splitting at the jump points gives the same limit
for every deterministic step profile.

Choose $M>\sup_{m\in\mathcal C}\|m\|_\infty$. For profiles
$m,\widetilde m$ bounded by $M$,
\[
 \sup_v|I_\delta(m,v)-I_\delta(\widetilde m,v)|
 \le\|m-\widetilde m\|_\infty\,
       \delta\int_\T\sup_{t\in T_{\delta,M}}
                          |\partial_t Z_\delta(t,\theta)|\,d\theta.
\]
For $\varepsilon>0$, cover $\mathcal C$ by finitely many
$\varepsilon$-balls centred at step profiles bounded by $M$. For $b>0$,
\eqref{eq:turn-strip-variation} gives
\[
 \limsup_{\delta\downarrow0}
 \Pp\left\{\sup_{m\in\mathcal C,v}|I_\delta(m,v)-I_0(v)|>b\right\}
       \le c_M\varepsilon/b.
\]
Let $\varepsilon\downarrow0$.
\end{proof}

For the height term in~\eqref{eq:smooth-velocity}, define
\[
 G_{\delta,M}(\theta)
       =\sup_{t\in T_{\delta,M}}
                      |\partial_\theta Y_\lambda(e^{-t},\theta)|.
\]

\begin{lemma}\label{lem:turn-metric}
For $0<\gamma<\sqrt2$,
\begin{equation}\label{eq:turn-metric-low}
 \delta\int_\T(1+F_{\delta,M})G_{\delta,M}\,d\theta
          \xrightarrow{\Pp}0.
\end{equation}
For $\sqrt2\le\gamma<2$,
\begin{equation}\label{eq:turn-metric-high}
 \delta\int_\T F_{\delta,M}G_{\delta,M}\,d\theta
          \xrightarrow{\Pp}0.
\end{equation}
For every $0<\gamma<2$, the height primitive satisfies
\begin{equation}\label{eq:turn-height-sup}
 \delta\sup_{\theta\in\T}|Y_\lambda(r_0,\theta)|
          \xrightarrow{\Pp}0.
\end{equation}
\end{lemma}

The proof is given in Appendix~\ref{app:turn-estimates}.

\subsection{Proof of Theorem~\ref{thm:turn}}

Write $R(v)=R(v;r_0)$ and set
\begin{equation}\label{eq:turn-mobility}
 \Phi_\eta(x)=\frac{x}{1+\eta^2x^2},\qquad
 h_0(\theta)=-\gamma^{-1}-\lambda\sin\theta.
\end{equation}
The mobility satisfies
\[
 |\Phi_\eta'(x)|\le1,\qquad
 |\Phi_\eta(x)|\le|x|,\qquad
 |\Phi_\eta(x)-x|\le\eta^2|x|^3.
\]
Thus~\eqref{eq:smooth-velocity} reads
\begin{equation}\label{eq:turn-velocity}
 \frac{R'(v)}\eta
 =\bigl(a\sin v-\eta\partial_\theta Y_\lambda(R(v),v)\bigr)
                         \Phi_\eta(H_\lambda(R(v),v)).
\end{equation}
Define the exit angle
\[
 \tau_{\delta,M}=2\pi\wedge\inf\{v\in[0,2\pi]:
                    |{-\log R(v)}-t_0|\ge M\delta\}.
\]

Suppose first that $0<\gamma<\sqrt2$.
By Lemma~\ref{lem:turn-strip},
\[
 \eta\sup_{t\in T_{\delta,M},\theta}
           |H_\lambda(e^{-t},\theta)|=o_{\Pp}(1),\qquad
 \int_\T(1+F_{\delta,M})\,d\theta=O_{\Pp}(1).
\]
The mobility inequalities and Lemma~\ref{lem:turn-metric} give
\begin{equation}\label{eq:turn-stopped-low}
 \begin{split}
 &\sup_{v\le\tau_{\delta,M}}
 \left|\frac{R(v)-r_0}{a\eta}
       -\int_0^v\sin\theta\,H_\lambda(R(\theta),\theta)\,d\theta\right|\\
 &\quad\le c\eta^2(1+\|F_{\delta,M}\|_\infty)^2
                         \int_\T(1+F_{\delta,M})\,d\theta
        +c\eta\int_\T(1+F_{\delta,M})G_{\delta,M}\,d\theta
       =o_{\Pp}(1).
 \end{split}
\end{equation}

Define the stopped excursion
\[
 m_\delta(v)=\frac{-\log R(v\wedge\tau_{\delta,M})-t_0}{\delta}.
\]
We have $\|m_\delta\|_\infty\le M$. By
\eqref{eq:turn-velocity} and~\eqref{eq:turn-metric-low},
for $0\le u\le v\le2\pi$,
\begin{align*}
 |m_\delta(v)-m_\delta(u)|
 &\le c\kappa_0\int_u^v(1+F_{\delta,M}(\theta))\,d\theta\\
 &\quad+c\kappa_0\eta\int_\T
                  (1+F_{\delta,M})G_{\delta,M}\,d\theta.
\end{align*}
For $b>0$ and $\delta\le l\le1$, cover each angular arc of length
at most $l$ by three grid cells. Equation~\eqref{eq:turn-strip-moment} gives
\[
 \Pp\left\{\sup_{|A|\le l}\int_A F_{\delta,M}\,d\theta>b\right\}
       \le c_{M,p}b^{-p}l^{\zeta_\gamma(p)-1}.
\]
Together with~\eqref{eq:turn-metric-low}, this gives
\[
 \lim_{l\downarrow0}\limsup_{\delta\downarrow0}
 \Pp\left\{\sup_{|v-u|\le l}
             |m_\delta(v)-m_\delta(u)|>b\right\}=0.
\]
Thus $(m_\delta)$ is tight in $C([0,2\pi])$. For any deterministic
compact set $\mathcal C$ in that space,
\begin{align*}
 &\Pp\left\{\sup_v|I_\delta(m_\delta,v)-I_0(v)|>b\right\}\\
 &\quad\le\Pp\{m_\delta\notin\mathcal C\}
       +\Pp\left\{\sup_{m\in\mathcal C,v}
                     |I_\delta(m,v)-I_0(v)|>b\right\}.
\end{align*}
Choose $\mathcal C$ by tightness and apply Lemma~\ref{lem:turn-profiles}.
Equation~\eqref{eq:turn-stopped-low} then yields
\begin{equation}\label{eq:turn-stopped-limit}
 \sup_{v\le\tau_{\delta,M}}
 \left|\frac{R(v)-r_0}{a\eta}-A_{r_0}(v)\right|
       \xrightarrow{\Pp}0.
\end{equation}

Now suppose $\sqrt2\le\gamma<2$. Since
$H_\lambda(e^{-t},\theta)=h_0(\theta)+Z_\delta(t,\theta)/\gamma$,
the Lipschitz bound and~\eqref{eq:turn-strip-vanishing} give
\[
 \sup_{v\le\tau_{\delta,M}}\left|
 \int_0^v\sin\theta\,
   [\Phi_\eta(H_\lambda(R(\theta),\theta))
                      -\Phi_\eta(h_0(\theta))]\,d\theta\right|
 \le\frac1\gamma\int_\T F_{\delta,M}\,d\theta=o_{\Pp}(1).
\]
In the height term, the same replacement costs at most
\[
 \frac\eta{a\gamma}\int_\T F_{\delta,M}G_{\delta,M}\,d\theta
       =o_{\Pp}(1).
\]
For the remaining term, freeze the radius in
$\partial_\theta Y_\lambda$. Equation~\eqref{eq:turn-density-derivatives} gives
$\E|\partial_\theta H_\lambda(e^{-t},\theta)|\le c\delta^{-1}$.
Consequently,
\begin{equation}\label{eq:turn-height-freezing}
 \eta\E\int_\T\sup_{t\in T_{\delta,M}}
 \left|\partial_\theta Y_\lambda(e^{-t},\theta)
             -\partial_\theta Y_\lambda(r_0,\theta)\right|\,d\theta
       \le c_M\eta=o(1).
\end{equation}
At the frozen radius, integration by parts gives
\[
 \eta\sup_v\left|\int_0^v\Phi_\eta(h_0(\theta))
                  \partial_\theta Y_\lambda(r_0,\theta)\,d\theta\right|
       \le c\eta\sup_\theta|Y_\lambda(r_0,\theta)|=o_{\Pp}(1),
\]
by~\eqref{eq:turn-height-sup}. Since $\Phi_\eta(h_0)\to h_0$ uniformly,
\eqref{eq:turn-stopped-limit} follows in this range as well.

Finally, exit before $2\pi$ requires
$|R(\tau_{\delta,M})-r_0|\ge r_0M\delta/2$ for small $\delta$.
Equation~\eqref{eq:turn-stopped-limit} therefore implies
\[
 \limsup_{\delta\downarrow0}\Pp\{\tau_{\delta,M}<2\pi\}
       \le\Pp\left\{\|A_{r_0}\|_\infty
                         \ge\frac{r_0M}{4a\kappa_0}\right\}.
\]
The limit follows from~\eqref{eq:turn-stopped-limit} as $M\to\infty$,
and joint convergence from a union bound. By the exit estimates at $c,d$
and order preservation, all turns from $I$ are completed with probability
tending to one.

\section{Liouville cycle counts at weak amplitude}\label{sec:weak-counts}

We prove Theorem~\ref{thm:weak} at amplitude $0<\eta\le\delta^2$ by
comparing the normalized Liouville return displacement with
$J_\delta-\lambda$. The proof uses circular level crossings for
$0<\gamma<\sqrt2$ and the signed radial projection of planar chaos
for $\sqrt2\le\gamma<2$.

\subsection{The level coordinate}

Let $0<\gamma<\sqrt2$ and put $q_\delta=\widehat\psi(\delta)$.
Separate the first sine process in \eqref{eq:pre-modes}:
\[
 k(t,\theta)=h(t,\theta)-D_1(t)\sin\theta,\qquad
 D_{1,\delta}=q_\delta\rho_\delta*D_1,\qquad
 v_\delta=\Var D_{1,\delta}(t).
\]
The field $k$ is independent of $D_1$. For sufficiently small $\delta$,
\[
 0<v_\delta\le1,\qquad v_\delta\longrightarrow1.
\]
Write $\nu^\perp_{\alpha,t,\delta}$ for the regularized circle Wick
measures of $k$, for $\alpha>0$. For $\alpha\in\{\gamma,q\gamma\}$,
let $\nu^\perp_{\alpha,t}$ be the corresponding circle chaos, with
the critical normalization of Proposition~\ref{prop:pre-critical}
when $\alpha=\sqrt2$.
By stationarity of the nonzero modes, a common deterministic Fourier
subsequence converges almost surely at each fixed $t$. Its pointwise
limits give jointly measurable versions, defined
$dt\otimes\Pp$-almost everywhere. Define
\begin{align}
 F_\delta(t,z)&=\frac1{\pi\gamma}\int_\T\sin\theta\,
       e^{\gamma z\sin\theta-\gamma^2v_\delta\sin^2\theta/2}
                       \nu^\perp_{\gamma,t,\delta}(d\theta),
                       \label{eq:weak-level-regularized}\\
 F(t,z)&=\frac1{\pi\gamma}\int_\T\sin\theta\,
       e^{\gamma z\sin\theta-\gamma^2\sin^2\theta/2}
                       \nu^\perp_{\gamma,t}(d\theta).
                       \label{eq:weak-level-limit}
\end{align}
Thus $J_\delta(t)=F_\delta(t,D_{1,\delta}(t))$ and
$J(t)=F(t,D_1(t))$.

Choose closed positive-length arcs $E_+,E_-$ on which
$\sin\theta\ge1/2$ and $\sin\theta\le-1/2$, respectively, and set
\[
 m_t=\frac{e^{-\gamma^2/2}}{4\pi}
       \min\{\nu^\perp_{\gamma,t}(E_+),
                         \nu^\perp_{\gamma,t}(E_-)\}.
\]
Define $m_{t,\delta}$ by the same expression with
$\nu^\perp_{\gamma,t}$ replaced by $\nu^\perp_{\gamma,t,\delta}$.
Differentiating \eqref{eq:weak-level-limit} and using the inverse arc
moments of Lemma~\ref{lem:pre-regularization} by bounded covariance
comparison give
\begin{equation}\label{eq:weak-inverse-floor}
 \inf_{z\in\mathbb R}\partial_zF(t,z)\ge m_t>0,
 \qquad \sup_{t\in K_1}\E m_t^{-b}<\infty\quad(b>0).
\end{equation}
The first bound uses $E_+$ for $z\ge0$ and $E_-$ for $z<0$.
The same bounds hold for $F_\delta,m_{t,\delta}$ uniformly in
$\delta$. Hence both maps are increasing onto $\mathbb R$. Define
\[
 A_\delta(t)=F_\delta(t,\cdot)^{-1}(\lambda),\qquad
 A(t)=F(t,\cdot)^{-1}(\lambda),\qquad
 j(t)=\partial_zF(t,A(t)),
\]
and put
\[
 \varphi(z)=(2\pi)^{-1/2}e^{-z^2/2},\qquad
 \kappa_b(x)=\frac1{2b}\mathbf1_{\{|x|<b\}}\quad(b>0).
\]
Let $g:\Omega\times K\times\mathbb R\to[0,\infty]$ be
$\sigma(k)\otimes\mathcal B(K\times\mathbb R)$-measurable.

\begin{lemma}\label{lem:weak-local-time}
For distinct $s,t\in K$, the pair $(J(s),J(t))$ has a continuous
density $p_{s,t}$ with
\[
 \sup_{x,y\in\mathbb R}p_{s,t}(x,y)\le c|s-t|^{-1/2}.
\]
There is a finite nonatomic random measure $\ell_J^\lambda$ such that,
for every subinterval $B\subset K$,
\[
 \int_B\kappa_b(J(t)-\lambda)\,dt
     \xrightarrow[b\downarrow0]{L^2(\Pp)}\ell_J^\lambda(B).
\]
Its conditional occupation formula is
\begin{equation}\label{eq:weak-conditional-occupation}
 \E\left[\int_K g(t,D_1(t))\,\ell_J^\lambda(dt)\,
                 \middle|\,\sigma(k)\right]
 =\int_K g(t,A(t))\frac{\varphi(A(t))}{j(t)}\,dt.
\end{equation}
\end{lemma}

\begin{proof}
Let $p^{\rm OU}_{s,t}$ be the centered Gaussian density with unit variances
and correlation $e^{-|t-s|}$. Conditioning on $k$ and changing
variables in each coordinate gives
\[
 p_{s,t}(x,y)=\E\left[
 \frac{p^{\rm OU}_{s,t}(F(s,\cdot)^{-1}(x),F(t,\cdot)^{-1}(y))}
 {\partial_zF(s,F(s,\cdot)^{-1}(x))
  \partial_zF(t,F(t,\cdot)^{-1}(y))}\right].
\]
Since $\|p^{\rm OU}_{s,t}\|_\infty
=(2\pi\sqrt{1-e^{-2|t-s|}})^{-1}$, the asserted bound and
continuity follow from \eqref{eq:weak-inverse-floor} and dominated
convergence.

For bounded measurable functions $u_1,u_2:K\to\mathbb R$
and $b,c>0$, we have
\begin{align*}
 &\E\left[\int_K u_1(s)\kappa_b(J(s)-\lambda)\,ds
             \int_K u_2(t)\kappa_c(J(t)-\lambda)\,dt\right]\\
 &\quad=\int_{K^2}u_1(s)u_2(t)\int_{\mathbb R^2}
       \kappa_b(x-\lambda)\kappa_c(y-\lambda)
                    p_{s,t}(x,y)\,dx\,dy\,ds\,dt\\
 &\quad\xrightarrow[b,c\downarrow0]{}
       \int_{K^2}u_1(s)u_2(t)p_{s,t}(\lambda,\lambda)\,ds\,dt.
\end{align*}
The approximations are therefore Cauchy in $L^2$, and
\[
 \E[\ell_J^\lambda([s,t])^2]\le c|t-s|^{3/2}.
\]
Kolmogorov's theorem applied to the cumulative masses yields a
continuous increasing version, hence the claimed measure.

The conditional argument is valid for almost every $k$, since
\[
 \int_{K^2}m_s^{-1}m_t^{-1}|s-t|^{-1/2}\,ds\,dt<\infty
                         \qquad\text{almost surely}.
\]
For $u\in C(K)$ and $v\in C_b(\mathbb R)$, the substitution
$x=F(t,z)$ gives
\[
 \E\left[\int_K u(t)v(D_1(t))\kappa_b(J(t)-\lambda)\,dt
                         \,\middle|\,\sigma(k)\right]
 \xrightarrow[b\downarrow0]{}
 \int_K u(t)v(A(t))\frac{\varphi(A(t))}{j(t)}\,dt.
\]
Conditional $L^2$ convergence and continuity of $u(t)v(D_1(t))$
identify the left limit with the local-time integral. A monotone-class
argument gives~\eqref{eq:weak-conditional-occupation}.
\end{proof}

To identify the crossing weight, define
\begin{equation}\label{eq:weak-residual-weight}
 W_\gamma^\perp(t,z)=k_\gamma e^{\gamma^2(q-1)t/2}
 \left(\int_\T\left|\frac{\sin\theta}{\pi}\right|^q
     e^{q\gamma z\sin\theta-(q\gamma)^2\sin^2\theta/2}
                         \nu^\perp_{q\gamma,t}(d\theta)\right)^{1/q}.
\end{equation}
Restoring the first sine mode gives
\[
 \nu_{\alpha,t}(d\theta)
 =e^{\alpha D_1(t)\sin\theta-\alpha^2\sin^2\theta/2}
                              \nu^\perp_{\alpha,t}(d\theta),
 \qquad \alpha\in\{\gamma,q\gamma\}.
\]
The conditional occupation formula excludes the residual exceptional
sets from the local-time measure and gives, almost surely,
\begin{equation}\label{eq:weak-weight-on-level}
 D_1(t)=A(t),\qquad
 W_\gamma(t)=W_\gamma^\perp(t,A(t))
                 \quad\text{for }\ell_J^\lambda\text{-almost every }t.
\end{equation}

\subsection{The radial derivative and circle crossings}

Fix $M>0$, $1<p<q$, and distinct deterministic times
$t_1,\ldots,t_m\in K_1$.
In Lemma~\ref{lem:weak-derivative}, $\xrightarrow{\rm st}$ denotes
stable convergence relative to $\sigma(k)$ in $C([-M,M])^m$.

\Needspace{10\baselineskip}
\begin{lemma}\label{lem:weak-derivative}
There exist continuous random functions $\Xi_{t_1},\ldots,\Xi_{t_m}$
on an extension of the probability space such that
\[
 \bigl(S_\delta^{-1}\partial_tF_\delta(t_i,\cdot)\bigr)_{i=1}^m
       \xrightarrow{\rm st}(\Xi_{t_i})_{i=1}^m.
\]
Conditionally on $\sigma(k)$, the limits are independent, with
centered Gaussian marginals for \mbox{$\gamma\le1/\sqrt2$} and symmetric
$q$-stable marginals otherwise. Moreover,
\[
 \E[|\Xi_{t_i}(z)|\mid\sigma(k)]=W_\gamma^\perp(t_i,z),
                  \qquad |z|\le M,\quad 1\le i\le m.
\]
The normalized derivatives satisfy
\begin{equation}\label{eq:weak-derivative-moment}
 \sup_{\substack{0<\delta<\delta_0\\t\in K_1}}
 \E\left[\left(S_\delta^{-1}
   \sup_{|z|\le M}(|\partial_tF_\delta(t,z)|
                    +|\partial_{tz}F_\delta(t,z)|)\right)^p\right]<\infty.
\end{equation}
\end{lemma}
The proof is given in Appendix~\ref{app:weak-estimates}.

Let $n_\delta(B)$ count the roots of $J_\delta(t)=\lambda$ in the
interior of an interval $B\subset K$. They are simple almost surely
by Lemma~\ref{lem:smooth-random-level}.

\begin{lemma}\label{lem:weak-crossings}
For every interval $B\subset K$,
\[
 S_\delta^{-1}n_\delta(B)
       \xrightarrow{L^1(\Pp)}\int_B W_\gamma\,d\ell_J^\lambda.
\]
\end{lemma}
The proof is given in Appendix~\ref{app:weak-crossings}.

\subsection{Comparison with the true return}\label{sec:weak-return}

Recall $P_\delta(r)=R(2\pi;r)$, where $R$ solves~\eqref{eq:flow}.
The next lemma applies to both loads in the Introduction. Fix
$\eta>0$, $\lambda\in\mathbb R$ and a sufficiently small deterministic
$\delta>0$, with $0<\gamma<2$ for the Liouville load.
We consider turns completed inside the annulus.
\begin{lemma}\label{lem:weak-simple}
Almost surely,
\[
 P_\delta(r)=r\quad\Longrightarrow\quad P_\delta'(r)\ne1,
 \qquad \countm(K)<\infty.
\]
A deterministic starting radius has probability zero of being such
a return zero.
\end{lemma}
The proof is given in Appendix~\ref{app:weak-simple}.

For $0<\eta\le\delta^2$, put
\[
 D_\delta(t)=\frac{P_\delta(e^{-t})-e^{-t}}{\pi a\eta},
 \qquad t\in K,
\]
with value zero when the turn is not completed. For $0<\gamma<\sqrt2$,
we compare this return and its derivatives with $J_\delta-\lambda$.

Choose a smooth nonnegative Cameron--Martin function $e$ which,
on a radial neighborhood of $I_1\cup\{e^{-t}:t\in K_1\}$, is a nonzero
function of $\theta$ supported in a compact subarc of $\{\sin\theta>0\}$.
In the decomposition~\eqref{eq:pre-gaussian-coordinate}, let $Z_\delta^z$ and
$P_\delta^z$ denote the density and return obtained by replacing
$\xi$ with $z$, with the original Wick normalization unchanged. Set
\[
 \begin{aligned}
 F_\delta^e(t,z)
   &=\frac1{\pi\gamma}\int_\T
                     \sin\theta\,Z_\delta^z(t,\theta)\,d\theta-\lambda,\\
 D_\delta(t,z)
   &=\frac{P_\delta^z(e^{-t})-e^{-t}}{\pi a\eta}.
 \end{aligned}
\]
Thus $F_\delta^e(t,\xi)=J_\delta(t)-\lambda$ and
$D_\delta(t,\xi)=D_\delta(t)$ wherever the return exists.
Fix a nondegenerate subinterval $B\subset K$, $M>1$, and
\[
 \max\{\gamma^2/2,1-a_\gamma\}<d_0<a_\gamma.
\]
Write $x_+=\max(x,0)$ and take $\varepsilon>0$ sufficiently small.
In the next lemma, $t\in K$ and $|z|\le M+1$ unless indicated otherwise.

\begin{lemma}\label{lem:weak-transfer}
The loss of circular crossings satisfies
\[
 S_\delta^{-1}\bigl(n_\delta(B)-\countm(B)\bigr)_+
                   \xrightarrow{\Pp}0.
\]
There are $c_1>0$ and events $E_{\delta,M}\in\sigma(V)$ with
$\Pp(E_{\delta,M})\to1$, on which all scalar returns exist and
\begin{align*}
 \inf_{t,z}\partial_zF_\delta^e(t,z)&\ge c_M\delta^\varepsilon,\\
 \sup_{t,z}\left|\frac{\partial_zD_\delta}{\partial_zF_\delta^e}-1\right|
             &\le c_M\delta^{c_1}.
\end{align*}
Moreover,
\[
 \sup_{t\in K}\E\left[\mathbf1_{E_{\delta,M}}
       \sup_{|z|\le M+1}
       \bigl(|D_\delta-F_\delta^e|
          +\delta|\partial_tD_\delta-\partial_tF_\delta^e|\bigr)(t,z)\right]
       \le c_{M,\varepsilon}\eta\delta^{-a_\gamma-d_0-\varepsilon}.
\]
\end{lemma}
The proof is given in Appendix~\ref{app:weak-transfer}.

\subsection{The signed radial measure}

For $\sqrt2\le\gamma<2$, define measures on $K$ by
\[
 \sigma_\gamma^\pm(B)
 =\frac1{\pi\gamma}\int_{B\times\T}
             (\pm\sin\theta)_+e^{2t}\,\mu_\gamma(dt,d\theta),
 \qquad \sigma_\gamma=\sigma_\gamma^+-\sigma_\gamma^- .
\]
Write $\sigma_\gamma(g)=\int_K g\,d\sigma_\gamma$ for $g\in C(K)$.

\begin{lemma}\label{lem:weak-high-projection}
Almost surely,
\[
 \sigma_\gamma^+\perp\sigma_\gamma^- ,\qquad
 \sigma_\gamma^\pm\perp dt,\qquad
 \operatorname{supp}\sigma_\gamma^\pm=K.
\]
\end{lemma}
The proof is given in Appendix~\ref{app:weak-high}.

Let $0<\eta\le\delta^2$.
\begin{lemma}\label{lem:weak-high-return}
All turns from $I$ are completed with probability tending to one. Moreover,
\[
 \sup_{r\in I,\,0\le v\le2\pi}
                \frac{|R(v;r)-r|}{\delta}\xrightarrow{\Pp}0,
 \qquad
 \int_K|D_\delta(t)-J_\delta(t)+\lambda|\,dt
                       \xrightarrow{\Pp}0.
\]
\end{lemma}
The proof is given in Appendix~\ref{app:weak-high}.

\subsection{Proof of Theorem~\ref{thm:weak}}

Suppose first that $0<\gamma<\sqrt2$. Fix a nondegenerate
subinterval $B\subset K$ and put
\[
 x_\delta=S_\delta^{-1}\countm(B),\qquad
 y_\delta=S_\delta^{-1}n_\delta(B),\qquad
 L_B=\int_B W_\gamma\,d\ell_J^\lambda.
\]
By Lemmas~\ref{lem:weak-crossings} and~\ref{lem:weak-transfer},
\begin{align*}
 y_\delta&\xrightarrow{L^1(\Pp)}L_B,\\
 (L_B-x_\delta)_+
 &\le |L_B-y_\delta|+(y_\delta-x_\delta)_+
                  \xrightarrow{\Pp}0.
\end{align*}
Since $(L_B-x_\delta)_+\le L_B$ and $\E L_B<\infty$, the
convergence also holds in $L^1(\Pp)$.

To control additional return zeros, fix $M>1$ and choose
\[
 \chi\in C_c^\infty((-M,M)),\qquad 0\le\chi\le1,\qquad
 \chi=1\ \text{on }[-M+1,M-1].
\]
Use the scalar family of Section~\ref{sec:weak-return}, and let
$p_\xi$ be the density of $\xi$. On $E_{\delta,M}$, define
\[
 \begin{aligned}
 \tau_\delta(t)
 &=\inf\Bigl(
   \{z\in[-M-1,M+1]:D_\delta(t,z)\ge0\}\cup\{M+1\}\Bigr),\\
 \tau_\delta^0(t)
 &=\inf\Bigl(
   \{z\in[-M-1,M+1]:F_\delta^e(t,z)\ge0\}\cup\{M+1\}\Bigr),
 \end{aligned}
\]
and set both thresholds to zero off $E_{\delta,M}$.
Lemma~\ref{lem:weak-transfer} gives
\[
 \mathbf1_{E_{\delta,M}}|\tau_\delta(t)-\tau_\delta^0(t)|
 \le c_M\delta^{-\varepsilon}\mathbf1_{E_{\delta,M}}
       \sup_{|z|\le M+1}|D_\delta(t,z)-F_\delta^e(t,z)|.
\]
Hence
\begin{equation}\label{eq:weak-transfer-threshold}
 \sup_{t\in K}\E[\mathbf1_{E_{\delta,M}}
                     |\tau_\delta(t)-\tau_\delta^0(t)|]
       \le c_{M,\varepsilon}\eta
                        \delta^{-a_\gamma-d_0-c\varepsilon}.
\end{equation}
Applying~\eqref{eq:pre-conditional-area} on the open intervals where the
corresponding threshold lies in $(-M-1,M+1)$ gives, on $E_{\delta,M}$,
\begin{align*}
 S_\delta\E[\chi(\xi)x_\delta\mid V]
 &=\int_B\chi(\tau_\delta)p_\xi(\tau_\delta)
     \left|\frac{\partial_tD_\delta}{\partial_zD_\delta}
                    (t,\tau_\delta)\right|\,dt,\\
 S_\delta\E[\chi(\xi)y_\delta\mid V]
 &=\int_B\chi(\tau_\delta^0)p_\xi(\tau_\delta^0)
     \left|\frac{\partial_tF_\delta^e}{\partial_zF_\delta^e}
                    (t,\tau_\delta^0)\right|\,dt.
\end{align*}
The weights vanish at clipped endpoints.

Lemma~\ref{lem:weak-transfer} and the derivative moments in
Lemma~\ref{lem:weak-local-jets} yield
\begin{align*}
 &S_\delta^{-1}\E\left[\mathbf1_{E_{\delta,M}}\int_B
    \chi(\tau_\delta)p_\xi(\tau_\delta)
    \left|\frac{\partial_tD_\delta}{\partial_zD_\delta}
          -\frac{\partial_tF_\delta^e}{\partial_zF_\delta^e}
    \right|(t,\tau_\delta)\,dt\right]\\
 &\qquad\le c_M(\log(1/\delta))^{b_\gamma}
       \bigl(\delta^{1-d_0-c\varepsilon}
                         +\delta^{c_1-c\varepsilon}\bigr)=o(1).
\end{align*}
For the change of scalar argument, use
$|\partial_{zz}F_\delta^e|\le c_M\partial_zF_\delta^e$. Hence a
Lipschitz constant in $z$ for
$\chi(z)p_\xi(z)|\partial_tF_\delta^e|/\partial_zF_\delta^e$
is bounded by
\[
 c_M\delta^{-\varepsilon}
       \sup_{|z|\le M+1}
       (|\partial_tF_\delta^e|+|\partial_{tz}F_\delta^e|).
\]
For some $p>1$, Lemma~\ref{lem:weak-local-jets} bounds its
$L^p$ norm on $E_{\delta,M}$, divided by $S_\delta$, by
$c_{M,\varepsilon}\delta^{-c\varepsilon}$.
The clipped inverse difference is bounded by $2(M+1)$, so
\eqref{eq:weak-transfer-threshold} gives its localized
$L^{p/(p-1)}$ norm at most
\[
 c_{M,\varepsilon}
      \delta^{(2-a_\gamma-d_0-c\varepsilon)(1-1/p)}.
\]
The normalized error from this change of argument is therefore at most
\[
 c_{M,\varepsilon}
 \delta^{(2-a_\gamma-d_0-c\varepsilon)(1-1/p)-c\varepsilon}=o(1),
\]
by H\"older's inequality and $a_\gamma+d_0<2$. Thus
\[
 \E[\mathbf1_{E_{\delta,M}}\chi(\xi)(x_\delta-y_\delta)]
                                      \longrightarrow0.
\]

Consequently,
\begin{align*}
 \E[\mathbf1_{E_{\delta,M}}\chi(\xi)|x_\delta-L_B|]
 &\le\left|\E[\mathbf1_{E_{\delta,M}}\chi(\xi)(x_\delta-y_\delta)]\right|\\
 &\quad+\E|y_\delta-L_B|+2\E(L_B-x_\delta)_+
 \longrightarrow0.
\end{align*}
For every $b>0$,
\[
 \limsup_{\delta\downarrow0}\Pp\{|x_\delta-L_B|>b\}
       \le\Pp\{|\xi|>M-1\}\xrightarrow[M\to\infty]{}0.
\]
The limit is finite and nonatomic by Lemmas~\ref{lem:weak-local-time}
and~\ref{lem:weak-crossings}. The step approximation from
Section~\ref{sec:linear-counts} gives weak convergence in probability.

Let $\sqrt2\le\gamma<2$. Since
$\E\mu_\gamma(\partial K\times\T)=0$,
Proposition~\ref{prop:pre-subcritical} gives, for $g\in C(K)$,
\[
 \int_K g(t)J_\delta(t)\,dt
  =\frac1{\pi\gamma}\int_{K\times\T}
       g(t)\sin\theta\,e^{2t}\mu_{\gamma,\delta}(dt,d\theta)
       \xrightarrow{L^1(\Pp)}\sigma_\gamma(g).
\]
Together with Lemma~\ref{lem:weak-high-return}, this proves
\begin{equation}\label{eq:weak-signed-return-limit}
 \int_K g(t)D_\delta(t)\,dt
    \xrightarrow{\Pp}\sigma_\gamma(g)-\lambda\int_Kg(t)\,dt.
\end{equation}

By Lemma~\ref{lem:weak-high-projection}, the Jordan decomposition is
\[
 (\sigma_\gamma-\lambda\,dt)^+
    =\sigma_\gamma^++(-\lambda)_+\,dt,\qquad
 (\sigma_\gamma-\lambda\,dt)^-
    =\sigma_\gamma^-+\lambda_+\,dt.
\]
Both parts charge every open subinterval. Fix $m\ge1$ and choose
$2m+1$ disjoint open intervals
$B_0<\cdots<B_{2m}$ inside $K$. In each $B_i$ choose a countable
uniformly dense family $(g_{i,j})_{j\ge1}$ in
$\{g\in C_c(B_i):0\le g\le1\}$. Regularity gives
\[
 \min_i\sup_{j\ge1}(-1)^i\left(\sigma_\gamma(g_{i,j})
                 -\lambda\int_Kg_{i,j}(t)\,dt\right)>0
                         \qquad\text{almost surely}.
\]
For every $\varepsilon>0$, choose integers $l_i\ge1$ and $b>0$ such that
\[
 \Pp\left\{\min_{0\le i\le2m}\max_{1\le j\le l_i}
       (-1)^i\left(\sigma_\gamma(g_{i,j})
                    -\lambda\int_K g_{i,j}(t)\,dt\right)>2b\right\}
                                               \ge1-\varepsilon.
\]
Applying~\eqref{eq:weak-signed-return-limit} to these finitely many
tests gives
\[
 \liminf_{\delta\downarrow0}\Pp\left\{
  \min_i\max_{1\le j\le l_i}(-1)^i
             \int_K g_{i,j}(t)D_\delta(t)\,dt>b\right\}
                                     \ge1-\varepsilon.
\]
On this event there are $t_i\in B_i$ with $(-1)^iD_\delta(t_i)>0$.
By Lemmas~\ref{lem:weak-high-return} and~\ref{lem:weak-simple},
all turns exist with probability tending to one and their zeros are
simple almost surely. Since $P_\delta'>0$ and
\[
 D_\delta'(t)
   =-\frac{e^{-t}}{\pi a\eta}
                         (P_\delta'(e^{-t})-1),
\]
the alternating signs produce at least $m$ attracting and $m$ repelling cycles.
Letting $\varepsilon\downarrow0$ gives
\[
 \Pp\{\min(N_\delta^{\rm att},N_\delta^{\rm rep})\ge m\}
                        \longrightarrow1.
\]

\section{Occupied cells at natural amplitude}\label{sec:cells}

We prove Theorem~\ref{thm:cells} for the number $B_\delta$ of
occupied radial cells at amplitude $\eta=\kappa\delta$, with
$\kappa>0$ and $\lambda\ne0$.
Retain $Z_\delta,H_\lambda,Y_\lambda$ from Section~\ref{sec:liouville-turn}.
Extend $D_\delta$ from Section~\ref{sec:weak-return} to $-\log I_1$,
with the same zero convention for uncompleted turns.

\subsection{A return estimate on a starting cell}

Assume $0<\gamma<\sqrt2$. Retain $q$ and $a_\gamma$ from the
Introduction and put
$\vartheta=q/2$. Fix $c_*>0$. For a log-radial interval $T\subset K_1$ of
length at most $c_*\delta$, define
\[
 \begin{aligned}
 M_T&=\sup_{t\in T,\theta\in\T}Z_\delta(t,\theta),\\
 L_T&=\max_{\zeta\in\{1,\sin\}}
       \sup_{\substack{t\in T\\0\le v\le2\pi}}
       \left|\int_0^v\zeta(\theta)
                       \partial_tZ_\delta(t,\theta)\,d\theta\right|,\\
 V_T&=\int_\T\left(1+\sup_{t\in T}Z_\delta(t,\theta)\right)
       \sup_{t\in T}|\partial_\theta Y_\lambda(e^{-t},\theta)|\,d\theta .
 \end{aligned}
\]
All field estimates are taken on a fixed neighborhood of $K_1$,
which contains the radial segments to the anchor.

\begin{lemma}\label{lem:cells-local-geometry}
For every $\varepsilon>0$,
\begin{equation}\label{eq:cells-local-jets}
 \|M_T\|_q+\|L_T\|_q
                  \le c_\varepsilon\delta^{-a_\gamma-\varepsilon}.
\end{equation}
There is $\varepsilon_*>0$ such that
\begin{equation}\label{eq:cells-local-height}
                   \E[(\delta V_T)^\vartheta]
                         \le c\delta^{\varepsilon_*}.
\end{equation}
Both bounds are uniform in $T$.
\end{lemma}

The proof is given in Appendix~\ref{app:cells-estimates}.

\begin{lemma}\label{lem:cells-uniform-return}
There exist $s>0$ and events $E_{\delta,t_0}$ such that, uniformly
for $t_0\in K$,
\[
 \Pp(E_{\delta,t_0}^c)\le c\delta^s,
 \qquad
 \sup_{|t-t_0|\le\delta}
          |D_\delta(t)-J_\delta(t_0)+\lambda|\le c\delta^s
                   \quad\hbox{on }E_{\delta,t_0}.
\]
All trajectories in this supremum complete a turn on $E_{\delta,t_0}$.
\end{lemma}

\begin{proof}
Choose $s>0$ so that
\begin{equation}\label{eq:cells-exponent-choice}
        10s<1-a_\gamma,\qquad
        (3+\vartheta)s<\varepsilon_*.
\end{equation}
Cover $|t-t_0|\le\delta^{1-2s}$ by $O(\delta^{-2s})$ intervals
$T$ of length at most $c_*\delta$. Put
\[
 M_0=\int_\T\sup_{|t-t_0|\le\delta}Z_\delta(t,\theta)\,d\theta,
 \qquad M_* =\max_T M_T,\qquad
 L_* =\max_T L_T,\qquad V_* =\sum_T V_T.
\]
Define
\[
 E_{\delta,t_0}
 =\{M_0\le\delta^{-s},\
       M_*+L_*\le\delta^{-a_\gamma-4s},\
       \delta V_*\le\delta^s\}.
\]
Lemma~\ref{lem:turn-strip} gives $\E M_0\le c$.
Equations~\eqref{eq:cells-local-jets}--\eqref{eq:cells-local-height},
with $\varepsilon=s/2$, and Markov's inequality yield
\begin{align*}
 \Pp(E_{\delta,t_0}^c)
 &\le \delta^s\E M_0
  +c\delta^{q(a_\gamma+4s)}
       \sum_T(\|M_T\|_q^q+\|L_T\|_q^q)
  +\delta^{-\vartheta s}\sum_T\E[(\delta V_T)^\vartheta]\\
 &\le c\bigl(\delta^s+\delta^{(7q/2-2)s}
              +\delta^{\varepsilon_*-(2+\vartheta)s}\bigr)
 \le c\delta^s.
\end{align*}

Fix a starting radius $r=e^{-t}$ with $|t-t_0|\le\delta$ and stop
its trajectory at the first exit from the enlarged interval.
Write $\operatorname{TV}_v(R)=\int_0^v|R'(x;r)|\,dx$ before this exit.
For $\zeta=1,\sin$, define
\[
 A_\zeta(u,v)=\int_0^v\zeta(\theta)
                              Z_\delta(-\log u,\theta)\,d\theta.
\]
The chain rule gives
\begin{align*}
 &\int_0^v\zeta(\theta)Z_\delta(-\log R(\theta;r),\theta)\,d\theta
                         -A_\zeta(r,v)\\
 &\quad=A_\zeta(R(v;r),v)-A_\zeta(r,v)
       -\int_0^v\partial_uA_\zeta(R(\theta;r),\theta)
                                                    R'(\theta;r)\,d\theta.
\end{align*}
Since physical and log-radial derivatives differ by a bounded factor,
the absolute value is at most $cL_*\operatorname{TV}_v(R)$. In particular,
\[
 \int_0^v Z_\delta(-\log R(\theta;r),\theta)\,d\theta
                             \le M_0+cL_*\operatorname{TV}_v(R).
\]
Using $|H_\lambda|\le c(1+Z_\delta)$ in the exact
velocity~\eqref{eq:smooth-velocity}, we obtain
\[
 \operatorname{TV}_v(R)\le
 c\eta(1+M_0+L_*\operatorname{TV}_v(R))+c\eta^2V_*.
\]
On $E_{\delta,t_0}$, $\eta L_*\le c\delta^{1-a_\gamma-4s}=o(1)$.
Absorbing this term gives
\begin{equation}\label{eq:cells-stopped-variation}
                  \operatorname{TV}_v(R)\le c\delta^{1-s}.
\end{equation}
An exit requires variation at least $c^{-1}\delta^{1-2s}$.
Thus no exit occurs, simultaneously for every starting point in
$|t-t_0|\le\delta$.

The mobility bound following~\eqref{eq:turn-mobility}
and the chain rule give
\begin{align*}
 |D_\delta(t)-J_\delta(t)+\lambda|
 &\le c\bigl[L_*\operatorname{TV}_{2\pi}(R)+\eta V_*\\
 &\hspace{24mm}
       +\eta^2(1+M_*)^2(1+M_0+L_*\operatorname{TV}_{2\pi}(R))\bigr]\\
 &\le c\left(\delta^{1-a_\gamma-5s}
                  +\delta^s+\delta^{2-2a_\gamma-9s}\right)
 \le c\delta^s.
\end{align*}
Finally,
\[
 \sup_{|t-t_0|\le\delta}|J_\delta(t)-J_\delta(t_0)|
       \le c\delta L_*\le c\delta^{1-a_\gamma-4s}
       \le c\delta^s.
\]
\end{proof}

\subsection{Exceptional starting radii}

For $\sqrt2\le\gamma<2$, put
\[
 \alpha_\gamma=\frac\gamma2+\frac1\gamma,
 \qquad d_\gamma=2-\frac{\alpha_\gamma^2}{2}.
\]
For the estimates in this subsection, assume $\sqrt2<\gamma<2$.
Retain $T_{\delta,M}$ and the load envelopes
$F_{\delta,M},G_{\delta,M}$ from Section~\ref{sec:liouville-turn}, centered at
$t_0$, and put
$\vartheta=(\gamma^2+2)/(2\gamma^2)$, $b=\vartheta/2$.
The bounds below are uniform in the starting log-radius $t_0\in-\log I_1$.

\begin{lemma}\label{lem:cells-high-moments}
For each fixed $M>0$,
\begin{align}
 \E\!\left[\left(\int_\T F_{\delta,M}\,d\theta\right)^\vartheta\right]
       &\le c_M\delta^{1-d_\gamma},
       \label{eq:cells-front-moment}\\
 \E\!\left[\left(\delta\int_\T
            F_{\delta,M}G_{\delta,M}\,d\theta\right)^b\right]
       &\le c_M\delta^{1-d_\gamma}.
       \label{eq:cells-pair-moment}
\end{align}
\end{lemma}

The proof is given in Appendix~\ref{app:cells-estimates}.
For $e_0>0$, define the exceptional set
\[
 E_\delta(e_0)=\{t\in-\log I_1:|D_\delta(t)+\lambda|>e_0\}.
\]

\begin{lemma}\label{lem:cells-anomalous-length}
For each $e_0>0$,
\[
 |E_\delta(e_0)|=O_{\Pp}(\delta^{1-d_\gamma}).
\]
\end{lemma}

\begin{proof}
The line-mass bound~\eqref{eq:weak-high-line-mass} is independent of
$\eta$. With $u_\gamma=2\gamma-\gamma^2/2<2$, it gives, for
$0<\varepsilon<2-u_\gamma$,
\[
 \delta\sup_{\substack{t\in-\log I_1\\\theta\in\T}}
                  |Y_\lambda(e^{-t},\theta)|
 \le c\delta+c\delta\sup_{\theta\in\T}
                   \int_{K_1}Z_\delta(t,\theta)\,dt
 =O_{\Pp}(\delta^{2-u_\gamma-\varepsilon})=o_{\Pp}(1).
\]
Let $\Omega_\delta$ be the event that $-\log R(v;r)\in K_1$ for
$r\in I_1$, $0\le v\le2\pi$, and the left-hand side is at most $c_0>0$.
Theorem~\ref{thm:turn}, applied with $I_1$ in place of $I$ at the two endpoints,
order preservation and the preceding bound give
$\Pp(\Omega_\delta)\to1$ for every fixed $c_0>0$.

Fix $t_0\in-\log I_1$ and put $r=e^{-t_0}$. Use $h_0,\Phi_\eta$
from~\eqref{eq:turn-mobility} and the exit angle $\tau_{\delta,M}$
from the proof of Theorem~\ref{thm:turn}, with starting radius $r$. Set
\[
 \Delta_\delta(r)=\sup_{v\le\tau_{\delta,M}}
   \left|\frac{R(v;r)-r}{\eta}
          -a\int_0^v\sin x\,h_0(x)\,dx\right|.
\]
The unit Lipschitz bound for $\Phi_\eta$ and integration by parts
in the term with coefficient $\Phi_\eta(h_0)$ give
\begin{align*}
 \Delta_\delta(r)
 &\le c\int_\T F_{\delta,M}\,d\theta
       +c\delta\int_\T F_{\delta,M}G_{\delta,M}\,d\theta\\
 &\quad+c\eta\int_\T\sup_{s\in T_{\delta,M}}
  |\partial_\theta Y_\lambda(e^{-s},\theta)
                  -\partial_\theta Y_\lambda(r,\theta)|\,d\theta\\
 &\quad+c\delta\sup_\theta|Y_\lambda(r,\theta)|+c\delta^2.
\end{align*}
By~\eqref{eq:turn-height-freezing}, the third term has expectation
at most $c_M\delta$, uniformly for $r\in I_1$.
Choose $M$ so that
\[
 \frac{Me^{-\max K_1}}{2\kappa}
 > a\sup_{0\le v\le2\pi}
       \left|\int_0^v\sin x\,h_0(x)\,dx\right|+2\pi a e_0,
\]
and then $c_0$ so that the frozen height term is at most $\pi a e_0/4$.
Lemma~\ref{lem:cells-high-moments} and Markov's inequality give,
uniformly over starting radii,
\[
 \Pp(\Omega_\delta\cap\{\Delta_\delta(r)>\pi a e_0\})
 \le c_{M,e_0}(\delta^{1-d_\gamma}+\delta)
 \le c_{M,e_0}\delta^{1-d_\gamma}.
\]
An exit implies $\Delta_\delta(r)>\pi a e_0$. Otherwise,
$\pi a|D_\delta(t_0)+\lambda|\le \Delta_\delta(r)$.
Consequently
\[
 \sup_{t_0\in-\log I_1}\Pp(\Omega_\delta\cap\{t_0\in E_\delta(e_0)\})
                    \le c_{e_0}\delta^{1-d_\gamma}.
\]
Fubini's theorem and Markov's inequality give, for $A>0$,
\begin{align*}
 \E[\mathbf1_{\Omega_\delta}|E_\delta(e_0)|]
 &\le c_{e_0}|K_1|\delta^{1-d_\gamma},\\
 \Pp\{|E_\delta(e_0)|>A\delta^{1-d_\gamma}\}
 &\le\Pp(\Omega_\delta^c)+\frac{c_{e_0}|K_1|}{A}.
\end{align*}
Let $\delta\downarrow0$ and then $A\to\infty$.
\end{proof}

\subsection{Field peaks and return signs}\label{sec:cells-peaks}

We now take $\sqrt2\le\gamma<2$. The rare centres used below have
$h_\delta$ close to $\alpha_\gamma\log(1/\delta)$, where
$\gamma\alpha_\gamma-\gamma^2/2=1$. Thus $\eta Z_\delta$ is of
order one there. For $\gamma>\sqrt2$ put
$W_\delta=\alpha_\gamma h_\delta$. At $\gamma=\sqrt2$, choose
\[
 \begin{gathered}
 0<\alpha_1<\sqrt2<\alpha_2<2,\qquad
 \tau=\frac{\alpha_2-\sqrt2}{\alpha_2-\alpha_1},\\
 W_\delta=\alpha_2h_\delta+(\alpha_1-\alpha_2)h_{\delta^\tau}.
 \end{gathered}
\]
The critical tilt keeps the centre height and lowers the
intermediate-scale mean; see Appendix~\ref{app:cells-rooted-tails}.
For $y=(t,\theta)$, define
\[
 m^W_\delta(y)=\operatorname{Cov}(h_\delta(y),W_\delta(y)),\qquad
 \xi_\delta(y)=h_\delta(y)-m^W_\delta(y),\qquad
 Z_\delta^W(y)=e^{W_\delta(y)-\Var W_\delta(y)/2}.
\]
Choose a closed rectangle $Q\Subset K^\circ\times(0,2\pi)$ of positive
area lying in $\{t<t_*\}$ or $\{t>t_*\}$. For $y=(t_0,\theta_0)\in Q$,
require $\lambda\sin\theta_0>0$ and put $r_0=e^{-t_0}$.
For measurable $S\subset Q$, put
\[
 L=\log(1/\delta),\qquad
 \Lambda_\delta(S)=\sqrt L\int_S Z_\delta^W(y)\,dy,
 \qquad dy=dt\,d\theta.
\]
For constants $U>V>0$ and $b_*>0$, let $G_\delta(y)$ be the event that
the trajectories from $r_0$ and $r_0+V\delta$ complete the turn in
$(r_0-U\delta,r_0+U\delta)$ and satisfy
\begin{equation}\label{eq:cells-two-return-signs}
 \lambda[P_\delta(r_0)-r_0]\ge b_*\delta,
 \qquad
 \lambda[P_\delta(r_0+V\delta)-r_0-V\delta]\le-b_*\delta.
\end{equation}
Smooth dependence of the flow on the regularized field and the starting
radius makes $(y,\omega)\mapsto\mathbf1_{G_\delta(y)}(\omega)$
jointly measurable.

For $C>0$, let
\[
 \mathcal S_\delta(C)=\{y\in Q:|\xi_\delta(y)|\le C,\ G_\delta(y)\}.
\]

\begin{lemma}\label{lem:cells-pulse-return}
There exist $U>V>0$ and $b_*>0$ such that, for every
$\varepsilon>0$, some $C,c>0$ satisfy
\begin{equation}\label{eq:cells-successful-mass}
 \liminf_{\delta\downarrow0}
       \Pp\{\Lambda_\delta(\mathcal S_\delta(C))\ge c\}\ge1-\varepsilon.
\end{equation}
\end{lemma}

The proof is given in Appendix~\ref{app:cells-pulse}.

\subsection{Proof of Theorem~\ref{thm:cells}}

\paragraph{The range $0<\gamma<\sqrt2$.}
For $b>0$, the regularized inverse bound
\eqref{eq:weak-inverse-floor} and the independent sine coordinate give
\[
 \sup_{t\in K}\Pp\{|J_\delta(t)-\lambda|\le b\}
 \le\frac{2b}{\sqrt{2\pi v_\delta}}
       \sup_{t\in K}\E\left[
                    \left(\inf_z\partial_zF_\delta(t,z)\right)^{-1}
                           \right]
 \le cb.
\]
For each mesh cell $T$, choose its midpoint $t_0$. On $E_{\delta,t_0}$,
any return zero in that cell forces
$|J_\delta(t_0)-\lambda|\le c\delta^s$. Therefore
\[
 \Pp\{\countm(T)>0\}
       \le c\delta^s,
 \qquad
                    \E B_\delta\le c\delta^{-1+s}.
\]
With $e_\gamma=s/2$, Markov's inequality yields
\[
 \Pp\{B_\delta>\delta^{-1+e_\gamma}\}
       \le c\delta^{s-e_\gamma}\longrightarrow0.
\]

\paragraph{The upper bound for $\sqrt2\le\gamma<2$.}
First take $\gamma>\sqrt2$. Suppose that
$P_\delta(r_0)=r_0$ and $\lambda>0$.
For a completed neighbouring turn, order preservation gives
\[
 P_\delta(r)-r\ge r_0-r,\qquad
 D_\delta(-\log r)+\lambda\ge\frac\lambda2,
 \qquad
 r_0\le r\le r_0+\frac{\pi a\lambda\eta}{2}.
\]
For $\lambda<0$, the left-hand interval of the same length satisfies
$D_\delta(-\log r)+\lambda\le-|\lambda|/2$.
If a neighbouring turn is not completed, the same bound follows from
$D_\delta=0$.
Each occupied $\delta$-cell thus supplies a one-sided interval of log-radius length
at least $c\delta$ contained in $E_\delta(e_0)\subset-\log I_1$, for fixed
$0<e_0<|\lambda|/2$. Selecting one residue class of cells modulo a
sufficiently large fixed integer makes these intervals disjoint and
retains a fixed fraction of the occupied cells. Hence
\[
 B_\delta\le c\delta^{-1}|E_\delta(e_0)|
             =O_{\Pp}(\delta^{-d_\gamma}).
\]
At $\gamma=\sqrt2$, the deterministic bound
$B_\delta\le1+|K|/\delta$ gives the same upper exponent.

\paragraph{The lower bound for $\sqrt2\le\gamma<2$.}
Fix $\varepsilon>0$.
Choose $Q,U,V,b_*,C,c$ as in Lemma~\ref{lem:cells-pulse-return}
and write $\mathcal S_\delta=\mathcal S_\delta(C)$.
Also require all trajectories from $I$ to complete a turn, an event
of probability tending to one by Theorem~\ref{thm:turn} and order
preservation. The signs~\eqref{eq:cells-two-return-signs}, order preservation
and Lemma~\ref{lem:weak-simple} give a simple return zero between
$r_0$ and $r_0+V\delta$. Since $Q\Subset K^\circ\times(0,2\pi)$,
\[
 \operatorname{dist}(t,\operatorname{supp}\countm)
       \le c_QV\delta,\qquad (t,\theta)\in\mathcal S_\delta,
\]
almost surely at each sufficiently small fixed $\delta$.

Fix $B>0$, and also $\zeta>0$ when $\gamma=\sqrt2$.
Let $\mathcal S_{\delta,B}$ be the set of $y=(t,\theta)\in\mathcal S_\delta$
satisfying
\[
  \int_\T\sup_{|s-t|\le2\delta}Z_\delta(s,\phi)\,d\phi\le B
\]
and, when $\gamma=\sqrt2$,
\begin{equation}\label{eq:cells-coarse-mark}
 |h_{\delta^\tau}(y)-\alpha_1\Var h_{\delta^\tau}(y)|\le\zeta L.
\end{equation}
The rooted sleeve bound~\eqref{eq:cells-rooted-sleeve} with half-width $2$, the coarse
estimate~\eqref{eq:cells-coarse-restriction}, and the conditional
identity~\eqref{eq:cells-marked-loss} give
\begin{equation}\label{eq:cells-marked-cap-loss}
 \lim_{B\to\infty}\limsup_{\delta\downarrow0}
 \E\Lambda_\delta(\mathcal S_\delta\setminus \mathcal S_{\delta,B})=0.
\end{equation}
Choose $B$ so that this expectation is at most $c\varepsilon/2$
in the limit. Markov's inequality and
\eqref{eq:cells-successful-mass} yield
\begin{equation}\label{eq:cells-retained-mass}
 \liminf_{\delta\downarrow0}
       \Pp\{\Lambda_\delta(\mathcal S_{\delta,B})\ge c/2\}
                        \ge1-2\varepsilon.
\end{equation}

By~\eqref{eq:cells-balanced-profile}, the bounded mark gives
\begin{equation}\label{eq:cells-centre-density}
 Z_\delta(y)\ge c_{C,Q}\delta^{-1},\qquad y\in \mathcal S_\delta.
\end{equation}
If $(T\times\T)\cap\mathcal S_{\delta,B}\ne\varnothing$ for a mesh
cell $T$, choose $(t,\theta)$ in this intersection. Since $|T|\le\delta$,
\[
 \int_{T\times\T}Z_\delta(s,\phi)\,ds\,d\phi
 \le\delta\int_\T\sup_{|s-t|\le2\delta}
                        Z_\delta(s,\phi)\,d\phi
 \le B\delta.
\]
Consequently,
\begin{equation}\label{eq:cells-centre-area}
 |\mathcal S_{\delta,B}\cap(T\times\T)|\le c_{C,Q}B\delta^2.
\end{equation}

For $\gamma>\sqrt2$,
\[
 Z_\delta^W(y)\le c_{C,Q}\delta^{-\alpha_\gamma^2/2},
                         \qquad y\in \mathcal S_\delta.
\]
For $\gamma=\sqrt2$, equation~\eqref{eq:cells-two-scale-density-cap}
gives the corresponding bound on $\mathcal S_{\delta,B}$. Put
\[
 \underline d=
 \begin{cases}
  2-\alpha_\gamma^2/2,&\sqrt2<\gamma<2,\\[2pt]
  2-\frac12\{\tau\alpha_1^2+(1-\tau)\alpha_2^2\}
                  -|\alpha_1-\alpha_2|\zeta,&\gamma=\sqrt2.
 \end{cases}
\]
Then~\eqref{eq:cells-centre-area} yields
\[
 \Lambda_\delta(\mathcal S_{\delta,B}\cap(T\times\T))
       \le c_{C,Q}B\sqrt L\,\delta^{\underline d}.
\]
Each retained-centre cell lies within at most
$\lceil c_QV\rceil+2$ mesh steps of an occupied cell. There are
therefore at most $(2\lceil c_QV\rceil+5)B_\delta$ such cells, and
\begin{equation}\label{eq:cells-marked-packing}
 \Lambda_\delta(\mathcal S_{\delta,B})
       \le c_{C,V,Q}B\sqrt L\,\delta^{\underline d}B_\delta.
\end{equation}
For every $s>0$, equations~\eqref{eq:cells-retained-mass}
and~\eqref{eq:cells-marked-packing}, followed by
$\varepsilon\downarrow0$, imply
\[
                 \Pp\{B_\delta\ge\delta^{-\underline d+s}\}
                                      \longrightarrow1.
\]
For $\gamma>\sqrt2$, we have
$\underline d=1-\tfrac12(\gamma/2-1/\gamma)^2$.
At $\gamma=\sqrt2$, the constraint
$\tau\alpha_1+(1-\tau)\alpha_2=\sqrt2$ gives
\[
 \underline d=1-\frac12\{\tau(\alpha_1-\sqrt2)^2
                   +(1-\tau)(\alpha_2-\sqrt2)^2\}
                   -|\alpha_1-\alpha_2|\zeta.
\]
For a given $s>0$, choose $\alpha_1,\alpha_2$ close to $\sqrt2$
and then $\zeta$ small enough that $1-\underline d<s/2$.
Applying the preceding bound with $s/2$ gives
\[
            \Pp\{B_\delta\ge\delta^{-1+s}\}\longrightarrow1,
                          \qquad s>0.
\]

\appendix

\section{Gaussian estimates}\label{app:linear-gaussian}

\subsection{Regularized covariance and chaos moments}

Retain $K_1,\delta_0$ and the circle measures from
Section~\ref{sec:preliminaries}. Write $|\theta-\phi|_\T$ for the
circular distance. Let $E\subset\T$ be a nonempty open arc or $E=\T$,
and fix
\[
 0<\alpha<\sqrt2,\qquad 0<p<2/\alpha^2,\qquad m>0.
\]

\begin{lemma}\label{lem:pre-regularization}
The regularized covariance satisfies
\begin{equation}\label{eq:pre-log-bound}
 \sup_{\substack{s,t\in K_1,\ \theta,\phi\in\T\\0<\delta<\delta_0}}
 \left|\E[h_\delta(t,\theta)h_\delta(s,\phi)]
       -\log\frac1{\delta+|t-s|+|\theta-\phi|_\T}\right|<\infty.
\end{equation}
The circle masses satisfy
\begin{equation}\label{eq:pre-chaos-moments}
 \sup_{\substack{t\in K_1\\0<\delta<\delta_0}}
 \E\big[\nu_{\alpha,t,\delta}(E)^p
              +\nu_{\alpha,t,\delta}(E)^{-m}\big]<\infty.
\end{equation}
Moreover,
\[
 \sup_{t\in K_1}\E\big[\nu_{\alpha,t}(E)^p
             +\nu_{\alpha,t}(E)^{-m}\big]<\infty,
 \qquad \Pp\{\nu_{\alpha,t}(E)>0\}=1\quad(t\in K_1).
\]
\end{lemma}

\begin{proof}
On a fixed enlarged collar, equation~\eqref{eq:pre-covariance} gives
\[
 \begin{aligned}
 \E[h(t,\theta)h(s,\phi)]
 &=\frac{t+s}{2}-\log\left|2\sinh\frac{t-s+i(\theta-\phi)}2\right|\\
 &=\log\frac1{|t-s|+|\theta-\phi|_\T}+O(1)
 \end{aligned}
\]
off the diagonal. Put $x=(t-s,\theta-\phi)$ in a local angular chart
and $\varphi=(\rho\otimes\psi)*(\rho\otimes\psi)$.
Choose $R_0>0$ with $\operatorname{supp}\varphi\subset B(0,R_0)$.
Since $\log(1/|\cdot|)$ is locally integrable,
\[
 \begin{aligned}
 \int_{\mathbb R^2}\varphi(y)\log\frac1{|x-\delta y|}\,dy
 &=\log\frac1\delta
       +\int_{\mathbb R^2}\varphi(y)\log\frac1{|x/\delta-y|}\,dy\\
 &=\begin{cases}
     \log(1/\delta)+O(1),&|x|\le2R_0\delta,\\
     \log(1/|x|)+O(1),&|x|>2R_0\delta,
   \end{cases}\\
 &=\log\frac1{\delta+|x|}+O(1).
 \end{aligned}
\]
The bounded remainder and angular periodicization yield
\eqref{eq:pre-log-bound}. With $z=x_1+ix_2$, the quotient
$2\sinh(z/2)/z$ extends analytically at zero with value one,
so the logarithmic remainder is smooth there. For a derivative $D_x^k$ of
order $k\ge1$, integration by parts gives, when $|x|\le2R_0\delta$,
\[
 \delta^k D_x^k\int\varphi(y)\log\frac1{|x-\delta y|}\,dy
 =\int(D^k\varphi)(y)\log\frac1{|x/\delta-y|}\,dy=O_k(1).
\]
Outside this region, direct differentiation gives $O_k(|x|^{-k})$.
Thus every mixed partial derivative $D^k$ of total order $k\ge1$ satisfies
\begin{equation}\label{eq:pre-covariance-derivatives}
 \left|D^k\E[h_\delta(t,\theta)h_\delta(s,\phi)]\right|
 \le\frac{c_k}{(\delta+|t-s|+|\theta-\phi|_\T)^k}.
\end{equation}

Let $\widetilde h$ be a centered Gaussian random distribution
on $\mathbb R$ with covariance $\log^+(1/|x-y|)$~\cite[Example~2.3]{RobV}.
Set
\[
 \widetilde h_\delta(x)
 =\left\langle\widetilde h,
       \delta^{-1}\psi((x-\cdot)/\delta)\right\rangle.
\]
For a short closed arc $E_0$ of positive length in an angular chart,
\[
 \sup_{\substack{t\in K_1,\,0<\delta<\delta_0\\x,y\in E_0}}
 \left|\E[h_\delta(t,x)h_\delta(t,y)]
             -\E[\widetilde h_\delta(x)\widetilde h_\delta(y)]\right|\le c.
\]
Take $Z\sim N(0,c)$ independent of $\widetilde h$, and set
\[
 M_{\alpha,\delta}(E_0)=\int_{E_0}
    e^{\alpha\widetilde h_\delta(x)
        -\alpha^2\Var\widetilde h_\delta(x)/2}\,dx.
\]
For $b<0$ or $1<b<2/\alpha^2$, Kahane's inequality
\cite[Corollary~A.2]{RobV} gives
\[
 \begin{aligned}
 \E\nu_{\alpha,t,\delta}(E_0)^b
 &\le \E\left[e^{\alpha bZ-\alpha^2bc/2}
                 M_{\alpha,\delta}(E_0)^b\right]\\
 &=e^{\alpha^2b(b-1)c/2}\E M_{\alpha,\delta}(E_0)^b.
 \end{aligned}
\]
For $b<0$, use $(x+\varepsilon)^b$ and let $\varepsilon\downarrow0$
by monotone convergence.
By~\cite[Propositions~3.5--3.6]{RobV} and Jensen's inequality,
\[
 \begin{aligned}
 \sup_{0<\delta<\delta_0}\E M_{\alpha,\delta}(E_0)^b
     &<\infty,&&b<0\ \text{or}\ 1<b<2/\alpha^2,\\
 \E\nu_{\alpha,t,\delta}(E_0)^b
     &\le |E_0|^b,&&0<b\le1.
 \end{aligned}
\]
Choose $E_0\Subset E$ and short arcs $E_1,\ldots,E_N$ covering $\T$.
Then
\[
 \begin{aligned}
 \nu_{\alpha,t,\delta}(E)^p
 &\le N^{(p-1)_+}\sum_{j=1}^N\nu_{\alpha,t,\delta}(E_j)^p,\\
 \nu_{\alpha,t,\delta}(E)^{-m}
 &\le\nu_{\alpha,t,\delta}(E_0)^{-m},
 \end{aligned}
\]
which proves~\eqref{eq:pre-chaos-moments}.

For fixed $t\in K_1$, let $s_\delta\in K_1$ be deterministic with
$s_\delta=t+O(\delta)$, and set
\[
 C_{\delta,s_\delta}(\theta,\phi)
    =\E[h_\delta(s_\delta,\theta)h_\delta(s_\delta,\phi)],\qquad
 C_t(\theta,\phi)=t-\log|1-e^{i(\theta-\phi)}|.
\]
Off-diagonal convergence, \eqref{eq:pre-log-bound} and dominated
convergence give
\[
 \|C_{\delta,s_\delta}-C_t\|_{L^2(\T^2)}\longrightarrow0.
\]
For a Cameron--Martin direction $e$, let $e(t,\cdot)$ be its $L^2$ trace.
On a fixed interval $J\Subset(0,\infty)$ containing the smoothing supports,
\begin{align*}
 &\big\|(\rho_\delta*_t\psi_\delta*_\theta e)(s_\delta,\cdot)
                         -e(t,\cdot)\big\|_{L^2(\T)}\\
 &\quad\le c\sqrt{\delta+|s_\delta-t|}\,
          \|\partial_t e\|_{L^2(J\times\T)}
    +\|\psi_\delta*e(t,\cdot)-e(t,\cdot)\|_{L^2(\T)}
 \longrightarrow0.
\end{align*}
By~\eqref{eq:pre-chaos-moments} with $1<p_0<2/\alpha^2$,
Theorem~25 of~\cite{Shamov} yields
\begin{equation}\label{eq:pre-shifted-circle-limit}
 \lim_{\delta\downarrow0}
 \E\left|\int_\T g\,d\nu_{\alpha,s_\delta,\delta}
               -\int_\T g\,d\nu_{\alpha,t}\right|=0,
 \qquad g\in L^1(\T).
\end{equation}
Taking $s_\delta=t$ and $g=\mathbf1_E$, Fatou's lemma gives
\begin{align*}
 \sup_{t\in K_1}\E[\nu_{\alpha,t}(E)^p+\nu_{\alpha,t}(E)^{-m}]
 &\le\sup_{\substack{t\in K_1\\0<\delta<\delta_0}}
       \E[\nu_{\alpha,t,\delta}(E)^p+\nu_{\alpha,t,\delta}(E)^{-m}]\\
 &<\infty.
\end{align*}
\end{proof}

\subsection{Estimates for the Gaussian load}

Use the notation of Section~\ref{sec:linear-counts}, with $1/2<\alpha<1$.
All radial intervals below lie in a fixed larger collar on which the
Cameron--Martin direction equals $w(\theta)$.

\begin{proof}[Proof of Lemma~\ref{lem:linear-fields}]
Let $q_{n,\delta}=\widehat\psi(\delta n)$.
For every integer $N\ge1$,
\[
 |q_{n,\delta}|\le c_N(1+\delta n)^{-N},\qquad
 |q_{n,\delta}-1|\le c\delta^2n^2.
\]
Each sine or cosine mode in \eqref{eq:pre-modes} has spectral density
$2/(n^2+u^2)$ relative to $du/(2\pi)$. If $X_{n,\delta}$ denotes its
convolution with $\rho_\delta$, then
\begin{equation}\label{eq:linear-mode-variances}
 \Var X_{n,\delta}\le n^{-1},\qquad
 \Var(\partial_t^k X_{n,\delta})
 \le2\int_{\mathbb R}|\widehat\rho(\delta u)|^2
           |u|^{2k-2}\,\frac{du}{2\pi}
 \le c_k\delta^{1-2k},\qquad k\ge1.
\end{equation}
The Brownian zero mode has white-noise derivative. Summing with
\[
 \begin{aligned}
 \sum_{n\ge1}n^{2k-1}|q_{n,\delta}|^2
    &\le c_k\delta^{-2k},&&k\ge1,\\
 \delta^{1-2j}\sum_{n\ge1}n^{2k}|q_{n,\delta}|^2
    &\le c_{j,k}\delta^{-2j-2k},&&j\ge1,\ k\ge0,
 \end{aligned}
\]
gives
\begin{equation}\label{eq:linear-field-variances}
 \Var h_\delta\le cL_\delta,\qquad
 \Var(\partial_t^j\partial_\theta^k h_\delta)
       \le c_{j,k}\delta^{-2j-2k},\qquad j+k\ge1.
\end{equation}
Parseval's identity applied to $w\mathbf1_{[0,v]}$ gives
\begin{equation}\label{eq:linear-angular-primitive-variance}
 \sup_{t,v}\Var\!\left(
       \int_0^v w(\theta)\partial_t^k h_\delta(t,\theta)\,d\theta
                  \right)
       \le c_k\delta^{1-2k},\qquad k\ge1.
\end{equation}
For the radial primitive, the spectral density is at most $2/n^2$, so
\[
 \Var\!\left(\int_{t_*\wedge t_r}^{t_*\vee t_r}
                e^{-u}X_{n,\delta}(u)\,du\right)
 \le\frac2{n^2}\int_{t_*\wedge t_r}^{t_*\vee t_r}e^{-2u}\,du
 \le\frac c{n^2}.
\]
Consequently,
\begin{equation}\label{eq:linear-radial-primitive-variance}
 \sup_{r,\theta}\Var\!\left(
       \int_{r_*}^r\partial_\theta h_\delta(-\log s,\theta)\,ds
                          \right)
       \le c\sum_{n\ge1}|q_{n,\delta}|^2\le c\delta^{-1}.
\end{equation}
The change between $r$ and $t$ has bounded smooth coefficients.
Orthogonal projection decreases variances, so \eqref{eq:linear-field-variances}--
\eqref{eq:linear-radial-primitive-variance} hold with $h$ replaced
by $V$.

For any centered quantity $F_\delta$ above, put
$\sigma(F_\delta)^2=\sup\Var F_\delta$. The derivative estimates and
Sobolev's inequality give, for some $N_0$,
\[
 \E\|F_\delta\|_{C^1}^2\le c\delta^{-2N_0}.
\]
On a grid $\Pi_\delta$ of mesh $\delta^{N_0+2}$, Gaussian tails give
\begin{align*}
 \#\Pi_\delta&\le c\delta^{-2N_0-4},\\
 \Pp\!\left\{\max_{\Pi_\delta}|F_\delta|
         >A\sigma(F_\delta)\sqrt{L_\delta}\right\}
 &\le c\delta^{-2N_0-4}e^{-A^2L_\delta/2}.
\end{align*}
For sufficiently large fixed $A$,
\[
 \begin{aligned}
 \|F_\delta\|_\infty
 &\le\max_{\Pi_\delta}|F_\delta|
      +c\delta^{N_0+2}\|F_\delta\|_{C^1}\\
 &=O_{\Pp}(\sigma(F_\delta)\sqrt{L_\delta})+O_{\Pp}(\delta^2).
 \end{aligned}
\]
The deterministic terms and their derivatives are bounded for $|z|\le M$.

For fixed $b,M<\infty$ and $1\le p<\infty$, the local moment bounds,
uniformly in $r,\theta$, are
\begin{align}
 \left\|\sup_{\substack{|s-r|\le b\delta\\|z|\le M}}
           |H_z(s,\theta)|\right\|_p
       &\le c_{b,M,p}\sqrt{L_\delta},\notag\\
 \left\|\sup_{\substack{|s-r|\le b\delta\\|z|\le M}}
       |\partial_r^j\partial_\theta^kH_z(s,\theta)|\right\|_p
       &\le c_{b,M,p,j,k}\delta^{-j-k},
                         \qquad 1\le j+k\le2,\notag\\
 \left\|\sup_{\substack{|s-r|\le b\delta\\|z|\le M}}
           |T_z(s,\theta)|\right\|_p
       &\le c_{b,M,p}\delta^{-1/2}.
       \label{eq:linear-local-moments}
\end{align}
The fundamental theorem and Minkowski's inequality give
\[
 \left\|\sup_{|s-r|\le b\delta}|F(s)|\right\|_p
 \le\|F(r)\|_p+\int_{r-b\delta}^{r+b\delta}\|F'(s)\|_p\,ds.
\]
Apply the pointwise moment bounds and $\partial_rT_z=\partial_\theta H_z$.
Affine dependence on $z$ reduces its supremum to the two endpoints.

Put
\[
 A^\circ_\delta(t,v)=\int_0^v w(\theta)V_\delta(t,\theta)\,d\theta,
 \qquad
 A^\circ_0(t,v)=\int_0^v w(\theta)V(t,\theta)\,d\theta.
\]
For $0<a\le1$, when both arguments lie in the parameter domain,
\begin{align}
 \E|A^\circ_\delta(t,v+a)-A^\circ_\delta(t,v)|^2
    &\le c\int_0^a\int_0^a
       \left(1+\log^+\frac1{|x-y|}\right)\,dx\,dy
     \le ca^2\log(e/a),\notag\\
 \E|A^\circ_\delta(t+a,v)-A^\circ_\delta(t,v)|^2
    &\le ca\|w\mathbf1_{[0,v]}\|_2^2\le ca.
       \label{eq:linear-primitive-increments}
\end{align}
The second bound uses $2(1-e^{-na})/n\le2a$ and Parseval.
Both bounds hold at $\delta=0$ and are preserved by convolution and projection.

Let $\Pi_j$ be nested grids with spacings $2^{-2j}$ in $t$ and $2^{-j}$
in $v$. Let $M_{\delta,j}$ be the largest absolute increment along neighboring edges.
The Gaussian maximum bound gives, for $p\ge1$,
\[
 \#\{\text{grid edges}\}\le c2^{3j},\qquad
 \|M_{\delta,j}\|_p
 \le c_p\sqrt{\log(2+c2^{3j})}\sqrt{1+j}\,2^{-j}
 \le c_p(1+j)2^{-j}.
\]
For $0<\vartheta<1/2$, chaining gives
\[
 \begin{aligned}
 &\sup_{0\le\delta<\delta_0}
 \left\|\sup_t[A^\circ_\delta(t,\cdot)]_{C^\alpha}
        +\sup_v[A^\circ_\delta(\cdot,v)]_{C^\vartheta}\right\|_p\\
 &\qquad\le c_{\alpha,\vartheta,p}
   \sum_{j\ge0}(2^{\alpha j}+2^{2\vartheta j})(1+j)2^{-j}<\infty.
 \end{aligned}
\]
The summable bound defines a continuous version at $\delta=0$.
Fourier truncation at frequency $N$ and Parseval's identity give
\[
 \limsup_{\delta\downarrow0}
 \sup_{t,v}\|A^\circ_\delta(t,v)-A^\circ_0(t,v)\|_2
      \le cN^{-1/2}\xrightarrow[N\to\infty]{}0.
\]
For every fixed grid level $J$,
\begin{align*}
 \E\|A^\circ_\delta-A^\circ_0\|_\infty
 &\le\E\max_{\Pi_J}|A^\circ_\delta-A^\circ_0|
       +c_{\alpha,\vartheta}(2^{-\alpha J}+2^{-2\vartheta J}),\\
 \limsup_{\delta\downarrow0}\E\|A^\circ_\delta-A^\circ_0\|_\infty
 &\le c_{\alpha,\vartheta}(2^{-\alpha J}+2^{-2\vartheta J})
       \xrightarrow[J\to\infty]{}0.
\end{align*}
Since $\|w_\delta-w\|_\infty=O(\delta^2)$,
\[
 \E\|A_z-A_z^0\|_\infty
 \le\E\|A^\circ_\delta-A^\circ_0\|_\infty+c_M\delta^2
 \longrightarrow0.
\]
\end{proof}

\begin{proof}[Proof of Lemma~\ref{lem:linear-gaussian}]
The mode spectral densities, the white-noise representation of the
Brownian mode and Parseval's identity give
\begin{align}
 &\Var\!\left(\frac1C\int_{\T}w(\theta)
    [\partial_t^k h_\delta(t+\delta m(\theta),\theta)
       -\partial_t^k h_\delta(t+\delta m'(\theta),\theta)]\,d\theta
       \right)\notag\\
 &\qquad\le c\int_{\mathbb R}
       |\widehat\rho(\delta u)|^2|u|^{2k-2}
       \int_{\T}|w(\theta)|^2
       |e^{i\delta u m(\theta)}-e^{i\delta u m'(\theta)}|^2
                      \,d\theta\,du\notag\\
 &\qquad\le c_k\delta^{1-2k}
                    \|m-m'\|_\infty^2,
                    \qquad k=0,1,2.
                    \label{eq:linear-profile-distance}
\end{align}
For $k=0$, the Brownian difference kernel has zero mass.
For $k\ge1$, omitting the profile difference gives
\begin{equation}\label{eq:linear-profile-spectral-bound}
 \sup_{t,m}\Var\!\left(\frac1C\int_{\T}w(\theta)
     \partial_t^k h_\delta(t+\delta m(\theta),\theta)\,d\theta\right)
       \le c_k\delta^{1-2k}.
\end{equation}
Both bounds hold for bounded measurable profiles whose shifted
arguments remain in the collar, and for $V$ by orthogonal projection.

At the zero profile,
\begin{align*}
 \E|S_w(t+a)-S_w(t)|^2
 &=2\sum_{n\ge1}(a_n^2+b_n^2)\frac{1-e^{-n|a|}}n
 \le\sigma_w^2|a|,\\
 \sup_t\|\rho_\delta*S_w(t)-S_w(t)\|_2
 &\le c\sqrt\delta,\\
 \sup_t\|X_\delta^0(t)-\rho_\delta*S_w(t)\|_2^2
 &\le\sum_{n\ge1}\frac{a_n^2+b_n^2}{n}|q_{n,\delta}-1|^2\\
 &\le c\delta^4\sum_{n\ge1}n^3(a_n^2+b_n^2)\le c\delta^4.
\end{align*}
Gaussian moment equivalence and~\eqref{eq:linear-profile-distance} yield,
for $0<p<\infty$,
\begin{equation}\label{eq:linear-profile-position}
 \sup_t\|X_\delta^m(t)-S_w(t)\|_p
       \le c_p(1+\|m\|_\infty)\sqrt\delta.
\end{equation}

For $u\in\mathbb R$, define
\[
 a_0(u,m)=\frac1C\int_{\T}w(\theta)e^{iu m(\theta)}\,d\theta,
 \qquad
 \begin{pmatrix}a_{n,c}(u,m)\\a_{n,s}(u,m)\end{pmatrix}
 =\frac1C\int_{\T}w(\theta)e^{iu m(\theta)}
       \begin{pmatrix}\cos(n\theta)\\\sin(n\theta)\end{pmatrix}
          \,d\theta.
\]
Put
\begin{align*}
 K_\delta^m(u)
 &=|a_0(u,m)|^2+2\sum_{n\ge1}|q_{n,\delta}|^2
       \frac{u^2}{u^2+\delta^2n^2}
       \bigl(|a_{n,c}(u,m)|^2+|a_{n,s}(u,m)|^2\bigr).
\end{align*}
The spectral representation gives
\begin{equation}\label{eq:linear-profile-derivative-covariance}
 \delta\,\E[(X_\delta^m)'(t)(X_\delta^m)'(s)]
 =\int_{\mathbb R}e^{iu(t-s)/\delta}|\widehat\rho(u)|^2
               K_\delta^m(u)\,\frac{du}{2\pi}.
\end{equation}
Parseval's identity and dominated convergence give
\begin{equation}\label{eq:linear-profile-kernel-limit}
 0\le K_\delta^m(u)\le\sigma_w^2,
 \qquad K_\delta^m(u)\longrightarrow\sigma_w^2\quad(u\ne0).
\end{equation}
Fourier inversion and dominated convergence give
\begin{align*}
 \delta\operatorname{Cov}\bigl((X_\delta^m)'(t),(X_\delta^m)'(s)\bigr)
 &=\sigma_w^2\int_{\mathbb R}
           \rho(v)\rho\bigl(v+(t-s)/\delta\bigr)\,dv+o(1)\\
 &\longrightarrow
 \begin{cases}
  \sigma_w^2\|\rho\|_2^2,&s=t,\\
  0,&s\ne t.
 \end{cases}
\end{align*}
The OU covariance has first derivatives bounded by one, so
\[
 \left|\operatorname{Cov}\bigl(\sqrt\delta(X_\delta^m)'(t),S_w(s)\bigr)\right|
 \le c\sqrt\delta\sum_{n\ge1}(|a_n|+|b_n|)\longrightarrow0.
\]
Joint Gaussian convergence and~\eqref{eq:linear-profile-position}
prove the assertion.
\end{proof}

\section{Crossings on prescribed paths}\label{app:linear-profile}

\begin{proof}[Proof of Lemma~\ref{lem:linear-profile}]
Fix $m,B$ as in the lemma and write $X_\delta=X_\delta^m$.
For shifts $\tau\in\mathbb R$ keeping the smoothing supports in the collar,
equation~\eqref{eq:pre-covariance} gives
\[
 \E[X_\delta(t+\tau)X_\delta(s+\tau)]
 -\E[X_\delta(t)X_\delta(s)]
 =\frac\tau{C^2}\left(\int_\T w(\theta)\,d\theta\right)^2=0.
\]
Thus $X_\delta$ is stationary. Define
\[
 \Gamma_\delta(u)=\E[X_\delta(t)X_\delta(t+u)].
\]
By Lemma~\ref{lem:linear-gaussian},
$\Gamma_\delta(0)\to\Var S_w(t)>0$.

Choose $n\ge1$ with $a_n^2+b_n^2>0$. For the coefficients
$a_{n,c},a_{n,s}$ in the proof of Lemma~\ref{lem:linear-gaussian},
there is $k_0>0$ such that
\[
 \inf_{|k|\le k_0}|\widehat\rho(k)|^2
       \bigl(|a_{n,c}(k,m)|^2+|a_{n,s}(k,m)|^2\bigr)>0,
 \qquad |\widehat\psi(\delta n)|\longrightarrow1.
\]
Choose $0<2k_1<\min\{k_0,1\}$. The spectral density of this mode gives
\begin{equation}\label{eq:profile-position-lower}
 \begin{aligned}
 \Gamma_\delta(0)-\Gamma_\delta(u)
 &\ge c
 \begin{cases}
 \displaystyle\delta\int_{k_1}^{2k_1}
       \frac{1-\cos(ux/\delta)}{n^2\delta^2+x^2}\,dx,
                                      &0<u\le\delta,\\[6pt]
 \displaystyle u\int_{k_1}^{2k_1}
       \frac{1-\cos x}{n^2u^2+x^2}\,dx,
                                      &\delta\le u\le|B|,
 \end{cases}\\
 &\ge c\min\{u,u^2/\delta\}.
 \end{aligned}
\end{equation}
The same mode also gives, for $0\le u\le|B|$,
\[
 \Gamma_\delta(0)+\Gamma_\delta(u)
 \ge c\int_0^{(1+|B|)^{-1}}
       \frac{1+\cos(u\xi)}{n^2+\xi^2}\,d\xi\ge c>0.
\]
Denote the densities of $X_\delta(t)$ and $(X_\delta(s),X_\delta(t))$
by $p_{X_\delta(t)}$ and $p_{\delta;s,t}$, respectively.
For $u=|t-s|>0$, the Gaussian density formula yields
\begin{equation}\label{eq:profile-position-density}
 \|p_{\delta;s,t}\|_\infty
 =\frac1{2\pi\sqrt{[\Gamma_\delta(0)-\Gamma_\delta(u)]
                         [\Gamma_\delta(0)+\Gamma_\delta(u)]}}
 \le
 \begin{cases}
 c\sqrt\delta/u,&0<u\le\delta,\\
 cu^{-1/2},&\delta\le u\le|B|.
 \end{cases}
\end{equation}
For the joint density $p_{S_w(s),S_w(t)}$, the same mode without smoothing gives
\begin{equation}\label{eq:profile-limit-density}
 \|p_{S_w(s),S_w(t)}\|_\infty\le c|t-s|^{-1/2}.
\end{equation}

For $b,b'>0$, put
\[
 \rho_b(x)=b^{-1}\rho(x/b),\qquad
 \ell_b=\int_B\rho_b(S_w(s)-\lambda)\,ds.
\]
Equation~\eqref{eq:profile-limit-density} and dominated convergence give
\begin{align*}
 \E[\ell_b\ell_{b'}]
 &=\int_{B^2}\int_{\mathbb R^2}
   \rho(x)\rho(y)
   p_{S_w(s),S_w(t)}(\lambda+bx,\lambda+b'y)\,dx\,dy\,ds\,dt\\
 &\longrightarrow
   \int_{B^2}p_{S_w(s),S_w(t)}(\lambda,\lambda)\,ds\,dt<\infty,
                               \qquad b,b'\downarrow0.
\end{align*}
Replacing one or both smoothing kernels by rectangular kernels gives
\[
 \lim_{b,b'\downarrow0}
 \E\left|\ell_b-\frac1{2b'}\int_B
      \mathbf1_{\{|S_w(s)-\lambda|<b'\}}\,ds\right|^2=0.
\]
The occupation-time definition and absence of time atoms identify the limit:
\begin{equation}\label{eq:profile-localtime-approximation}
 \begin{aligned}
 \|\ell_b-\ell_{S_w}^\lambda(B)\|_2&\longrightarrow0,\\
 \E[\ell_{S_w}^\lambda(B)^2]
 &=\int_{B^2}p_{S_w(s),S_w(t)}(\lambda,\lambda)\,ds\,dt.
 \end{aligned}
\end{equation}

In the coordinate of Lemma~\ref{lem:smooth-random-level},
$X_\delta-d_\delta\xi$ is independent of $\xi$, and $d_\delta\ne0$.
Conditional Sard gives
\[
 \Pp\{\exists t\in B:\ X_\delta(t)=\lambda,\ X'_\delta(t)=0\}=0,
 \qquad \Pp\{\lambda\in X_\delta(\partial B)\}=0.
\]
Smoothness and the density bounds allow~\cite[Theorem~3.2]{AW} for $k=1,2$.
Since $\E[X_\delta(t)X'_\delta(t)]=\Gamma'_\delta(0)=0$,
\begin{equation}\label{eq:profile-first-rice}
 \E n_\delta^m(B)
 =|B|p_{X_\delta(t)}(\lambda)
       \sqrt{\frac2\pi}\bigl(\Var X'_\delta(t)\bigr)^{1/2}
 =O(\delta^{-1/2}).
\end{equation}

For $s\ne t$ and $u=|t-s|$, Gaussian regression gives
\begin{align*}
 &\max_{v\in\{s,t\}}
  \left|\E[X'_\delta(v)\mid X_\delta(s)=X_\delta(t)=\lambda]\right|
       =\frac{|\lambda\Gamma'_\delta(u)|}
                    {\Gamma_\delta(0)+\Gamma_\delta(u)},\\
 &|\Gamma'_\delta(u)|
       \le\min\!\left\{
          \sqrt{\Gamma_\delta(0)\Var X'_\delta(t)},\,
          u\Var X'_\delta(t)\right\}
       \le c\min\{\delta^{-1/2},u\delta^{-1}\}.
\end{align*}
For $s<t$, equation~\eqref{eq:linear-profile-derivatives} gives
\begin{align*}
 \Var\bigl(X'_\delta(s)\mid X_\delta(s),X_\delta(t)\bigr)
 &\le\E\left|X'_\delta(s)
              -\frac{X_\delta(t)-X_\delta(s)}{t-s}\right|^2\\
 &\le u^{-1}\int_0^u cv^2\delta^{-3}\,dv
 \le cu^2\delta^{-3}.
\end{align*}
The same estimate holds at $t$. Together with the unconditional variance bound,
\[
 \max_{v\in\{s,t\}}
 \E[X'_\delta(v)^2\mid X_\delta(s)=X_\delta(t)=\lambda]
 \le c\min\{\delta^{-1},u^2\delta^{-3}\}.
\]
Define the scaled Rice integrand
\[
 Q_\delta(s,t)=\delta\,p_{\delta;s,t}(\lambda,\lambda)
 \E[|X'_\delta(s)X'_\delta(t)|
       \mid X_\delta(s)=X_\delta(t)=\lambda].
\]
Conditional Cauchy--Schwarz and~\eqref{eq:profile-position-density} give
\begin{equation}\label{eq:profile-rice-domination}
 Q_\delta(s,t)\le
 \begin{cases}
 cu\delta^{-3/2},&0<u\le\delta,\\
 cu^{-1/2},&\delta\le u\le|B|
 \end{cases}
 \le cu^{-1/2}.
\end{equation}
For fixed $s\ne t$, Lemma~\ref{lem:linear-gaussian} and Gaussian regression yield
\[
 Q_\delta(s,t)\longrightarrow
       a_w^2p_{S_w(s),S_w(t)}(\lambda,\lambda).
\]
The two-point Rice formula and dominated convergence now give
\begin{equation}\label{eq:profile-second-moment}
 \begin{aligned}
 \delta\E[n_\delta^m(B)^2]
 &=\delta\E n_\delta^m(B)+\int_{B^2}Q_\delta(s,t)\,ds\,dt\\
 &\longrightarrow
 a_w^2\int_{B^2}p_{S_w(s),S_w(t)}(\lambda,\lambda)\,ds\,dt
 =a_w^2\E[\ell_{S_w}^\lambda(B)^2].
 \end{aligned}
\end{equation}

For the mixed moment, apply~\cite[Theorem~6.4]{AW}
to the jointly Gaussian pair $(X_\delta,S_w)$,
with weight $f\mapsto\int_B\rho_b(f(s)-\lambda)\,ds$ on $C(B)$:
\begin{align*}
 &\E[\sqrt\delta\,n_\delta^m(B)\ell_b]\\
 &\quad=\int_{B^2}\sqrt\delta\,p_{X_\delta(t)}(\lambda)
   \E[|X'_\delta(t)|\rho_b(S_w(s)-\lambda)
                    \mid X_\delta(t)=\lambda]\,ds\,dt.
\end{align*}
For $s\ne t$, Lemma~\ref{lem:linear-gaussian} and Gaussian regression give
\begin{align*}
 &\sqrt\delta\,p_{X_\delta(t)}(\lambda)
   \E[|X'_\delta(t)|\rho_b(S_w(s)-\lambda)
                    \mid X_\delta(t)=\lambda]\\
 &\qquad\longrightarrow
 a_w\int_{\mathbb R}\rho_b(y-\lambda)
                    p_{S_w(t),S_w(s)}(\lambda,y)\,dy.
\end{align*}
By independence of $X_\delta(t)$ and $X'_\delta(t)$, the integrand is bounded by
\[
 \sqrt\delta\,p_{X_\delta(t)}(\lambda)
       \E|X'_\delta(t)|\,\|\rho_b\|_\infty\le c/b.
\]
Thus, for each fixed $b>0$, dominated convergence gives
\begin{align*}
 \E[\sqrt\delta\,n_\delta^m(B)\ell_b]
 &\longrightarrow
 a_w\int_{B^2}\int_{\mathbb R}\rho_b(y-\lambda)
       p_{S_w(t),S_w(s)}(\lambda,y)\,dy\,ds\,dt\\
 &=a_w\E[\ell_{S_w}^\lambda(B)\ell_b].
\end{align*}
Equation~\eqref{eq:profile-second-moment} and Cauchy--Schwarz imply
\begin{align*}
 &\limsup_{\delta\downarrow0}
  \left|\E[\sqrt\delta\,n_\delta^m(B)\ell_{S_w}^\lambda(B)]
           -a_w\E[\ell_{S_w}^\lambda(B)^2]\right|\\
 &\qquad\le 2a_w\|\ell_{S_w}^\lambda(B)\|_2
                  \|\ell_b-\ell_{S_w}^\lambda(B)\|_2
       \xrightarrow[b\downarrow0]{}0.
\end{align*}
Expanding the square,
\begin{align*}
 \|\sqrt\delta\,n_\delta^m(B)-a_w\ell_{S_w}^\lambda(B)\|_2^2
 &=\delta\E[n_\delta^m(B)^2]\\
 &\quad-2a_w\E[\sqrt\delta\,n_\delta^m(B)\ell_{S_w}^\lambda(B)]
       +a_w^2\E[\ell_{S_w}^\lambda(B)^2]\\
 &\xrightarrow[\delta\downarrow0]{}0.
\end{align*}
\end{proof}

\begin{proof}[Proof of Lemma~\ref{lem:linear-uniform}]
Write $N(\mathcal M_b,\|\cdot\|_\infty,\varepsilon)$ for the
$\varepsilon$-covering number. Sampling at spacing
$(\varepsilon/(8(1+b)))^{1/\alpha}$ and rounding to multiples of
$\varepsilon/4$ give
\[
 \log N(\mathcal M_b,\|\cdot\|_\infty,\varepsilon)
       \le c_b\varepsilon^{-1/\alpha}\log(c_b/\varepsilon),
                         \qquad 0<\varepsilon<1.
\]
Equations~\eqref{eq:linear-profile-distance}
and~\eqref{eq:linear-profile-spectral-bound} give, for $k=0,1,2$,
\[
 \|G_{\delta,k}(t,m)-G_{\delta,k}(t,m')\|_2
    \le c_k\|m-m'\|_\infty,\qquad
 \sup_{t,\delta}\|G_{\delta,k}(t,0)\|_2\le c.
\]
Dudley's bound~\cite[Theorem~2.10]{AW} and Gaussian concentration
\cite[Theorem~2.9]{AW} yield
\begin{align*}
 \sup_{t,\delta}\E\sup_{m\in\mathcal M_b}|G_{\delta,k}(t,m)|
 &\le c_b\left(1+\int_0^1
       u^{-1/(2\alpha)}\sqrt{\log(c_b/u)}\,du\right)<\infty,\\
 \sup_{t,\delta}\Pp\!\left\{
   \sup_{m\in\mathcal M_b}|G_{\delta,k}(t,m)|>c_b+u\right\}
 &\le2e^{-u^2/c_b},\qquad u>0.
\end{align*}
Integrating the tail proves~\eqref{eq:linear-profile-moments}.

On $\|m-m'\|_\infty\le\varepsilon$, the increment process has
diameter at most $c_b\varepsilon$ and product covering numbers. Hence
\begin{equation}\label{eq:linear-profile-entropy-modulus}
 \begin{aligned}
 \sup_{\substack{t\in K\\0<\delta<\delta_0}}\E
   \sup_{\substack{m,m'\in\mathcal M_b\\
                   \|m-m'\|_\infty\le\varepsilon}}
       |G_{\delta,k}(t,m)-G_{\delta,k}(t,m')|
 &\le c_b\int_0^{c_b\varepsilon}
   \sqrt{\log\!\left(2N(\mathcal M_b,\|\cdot\|_\infty,u/c_b)^2\right)}\,du\\
 &\le c_b\int_0^{c_b\varepsilon}
       u^{-1/(2\alpha)}\sqrt{\log(c_b/u)}\,du
 =:\omega_b(\varepsilon)\longrightarrow0.
 \end{aligned}
\end{equation}
\end{proof}

\begin{proof}[Proof of Lemma~\ref{lem:linear-quadratic}]
For $r\in I$, $m\in\mathcal M_b$, $|z|\le M$ and $j=0,1$, put
\[
 F_{\delta,j}(r,m,z)=\delta^{j+1/2}\int_\T
       \partial_r^jH_z(s_m(\theta),\theta)
                         T_z(s_m(\theta),\theta)\,d\theta.
\]
Let $X_{j,\theta}$ and $Y_\theta$ be the centered parts of
$\partial_r^jH_z(s_m(\theta),\theta)$ and $T_z(s_m(\theta),\theta)$.
Write $u=|\theta-\phi|_\T>0$ and $L(u)=1+\log^+(1/u)$.

Equation~\eqref{eq:pre-covariance-derivatives} and radial integration
on the fixed collar give
\[
 \int\frac{dv}{(\delta+u+|t-v|)^2}
 +\iint\frac{dv\,dv'}{(\delta+u+|v-v'|)^2}
 \le\frac c{\delta+u}.
\]
Together with~\eqref{eq:pre-log-bound}, this yields
\begin{align*}
 |\E X_{0,\theta}X_{0,\phi}|+|\E X_{0,\theta}Y_\phi|
      &\le cL(u),\\
 |\E Y_\theta Y_\phi|+|\E X_{1,\theta}Y_\phi|
      &\le c(\delta+u)^{-1},\\
 |\E X_{1,\theta}X_{1,\phi}|
      &\le c(\delta+u)^{-2}.
\end{align*}
Angular symmetry and~\eqref{eq:pre-gaussian-coordinate} give
\[
 \E X_{0,\theta}Y_\theta
 =-\Var(\xi)w_\delta(\theta)(s_m(\theta)-r_*)w_\delta'(\theta),
 \qquad \E X_{1,\theta}Y_\theta=0.
\]
The means satisfy
\[
 |\E H_z(s_m,\theta)|+|\E T_z(s_m,\theta)|\le c_{b,M},
 \qquad \E\partial_rH_z(s_m,\theta)=0.
\]
Wick's identity reads
\begin{align*}
 \E[X_{j,\theta}Y_\theta X_{j,\phi}Y_\phi]
 &=(\E X_{j,\theta}Y_\theta)(\E X_{j,\phi}Y_\phi)\\
 &\quad+(\E X_{j,\theta}X_{j,\phi})(\E Y_\theta Y_\phi)\\
 &\quad+(\E X_{j,\theta}Y_\phi)(\E Y_\theta X_{j,\phi}).
\end{align*}
Including the means and integrating in $u$ gives
\begin{align*}
 \sup_{r,m,|z|\le M}\E|F_{\delta,0}(r,m,z)|^2
 &\le c_{b,M}\delta\int_0^\pi
       \left(1+L(u)^2+\frac{1+L(u)}{\delta+u}\right)\,du
 \le c_{b,M}\delta L_\delta^2,\\
 \sup_{r,m,|z|\le M}\E|F_{\delta,1}(r,m,z)|^2
 &\le c_{b,M}\delta^3\int_0^\pi
       \left(1+\frac1{(\delta+u)^2}+\frac1{(\delta+u)^3}\right)\,du
 \le c_{b,M}\delta.
\end{align*}

Let $\operatorname{Lip}_m$ denote the Lipschitz seminorm on
$\mathcal M_b$ for the supremum distance. Since
$\partial_rT_z=\partial_\theta H_z$, equation~\eqref{eq:linear-local-moments} gives
\begin{align*}
 \E\sup_{|z|\le M}\operatorname{Lip}_mF_{\delta,0}
 &\le c_b\delta^{3/2}\int_\T
    \E\sup_{\substack{|s-r|\le c_b\delta\\|z|\le M}}
       (|\partial_rH_zT_z|+|H_z\partial_\theta H_z|)(s,\theta)\,d\theta
 \le c_{b,M},\\
 \E\sup_{|z|\le M}\operatorname{Lip}_mF_{\delta,1}
 &\le c_b\delta^{5/2}\int_\T
    \E\sup_{\substack{|s-r|\le c_b\delta\\|z|\le M}}
       (|\partial_{rr}H_zT_z|
          +|\partial_rH_z\partial_\theta H_z|)(s,\theta)\,d\theta
 \le c_{b,M}.
\end{align*}
Choose a finite $\varepsilon$-net $m_1,\ldots,m_{N_\varepsilon}$ of
$\mathcal M_b$. Since $F_{\delta,j}$ has degree at most two in $z$,
\begin{align*}
 &\sup_{r\in I}\E\sup_{\substack{m\in\mathcal M_b\\|z|\le M}}
                   |F_{\delta,j}(r,m,z)|\\
 &\quad\le c\sum_{i=1}^{N_\varepsilon}
       \sum_{\zeta\in\{-M,0,M\}}
           \sup_{r\in I}\|F_{\delta,j}(r,m_i,\zeta)\|_2+c_{b,M}\varepsilon\\
 &\quad\le c_{b,M}\left(N_\varepsilon\sqrt\delta L_\delta^{1-j}
                              +\varepsilon\right).
\end{align*}
Let $\delta\downarrow0$, then $\varepsilon\downarrow0$.
\end{proof}

\section{Estimates for Liouville motion}\label{app:turn-estimates}

Retain $\nu_{\alpha,t,d}$ from Section~\ref{sec:preliminaries} and put
$L_d=1+\log(1/d)$. The following bounds are uniform in $t\in K_1$ and small $d>0$.

\begin{lemma}\label{lem:turn-chaos-mass}
For $0<b<1$, the critical mass satisfies
\[
 \E[\nu_{\sqrt2,t,d}(\T)^b]\le c_bL_d^{-b/2}.
\]
For $\alpha>\sqrt2$ and $0<b<\sqrt2/\alpha$,
\[
 \E[\nu_{\alpha,t,d}(\T)^b]
 \le c_{\alpha,b}
    \left[d^{(\alpha-\sqrt2)^2/2}L_d^{-3\alpha/(2\sqrt2)}\right]^b.
\]
\end{lemma}

\begin{proof}
Write $C_d(\theta,\phi)=\E[h_d(t,\theta)h_d(t,\phi)]$.
For a centered Gaussian comparison field $G$ on $\T$ with
\[
 C_d(\theta,\phi)\ge\E[G(\theta)G(\phi)]-c,
\]
Kahane's inequality~\cite[Corollary~A.2]{RobV} gives, for $0<b<1$,
\[
 \E[\nu_{\alpha,t,d}(\T)^b]
 \le e^{\alpha^2b(1-b)c/2}
   \E\!\left[\left(\int_\T
      e^{\alpha G(\theta)-\alpha^2\Var(G(\theta))/2}\,d\theta\right)^b\right].
\]
At $\alpha=\sqrt2$, take $n=\lfloor d^{-1}\rfloor$.
For $x\in\T$, summation by parts and~\eqref{eq:pre-log-bound} give
\begin{align*}
 \sum_{k=1}^n\frac{\cos(kx)}k
    &=\log\frac1{n^{-1}+|x|_\T}+O(1),\\
 \sup_{t\in K_1,\theta,\phi}
 \left|C_d(\theta,\phi)
    -\E[h^{(n)}(t,\theta)h^{(n)}(t,\phi)]\right|&\le c.
\end{align*}
Stationarity of the nonzero modes and Proposition~\ref{prop:pre-critical} give
\[
 \sup_{n\ge2,\,t\in K_1}
 \E\!\left[\left(\sqrt{\log n}\int_\T
    e^{\sqrt2h^{(n)}(t,\theta)-\Var h^{(n)}(t,\theta)}\,d\theta\right)^b\right]
 <\infty.
\]
Here the zero-mode factor has moment
$\E e^{b(\sqrt2B_t-t)}=e^{-b(1-b)t}$.
The comparison above yields $\E\nu_{\sqrt2,t,d}(\T)^b\le c_bL_d^{-b/2}$.

For $\alpha>\sqrt2$, put $\vartheta=\alpha/\sqrt2$ and
$n=\lfloor\log(1/d)/\log2\rfloor$.
Let $Y_n$ be the binary branching Gaussian field on the level-$n$ dyadic
intervals of $[0,1)$, with independent edge increments of variance $\log2$.
If $x,y$ share $k$ edges, then
\[
 \E[Y_n(x)Y_n(y)]=k\log2,\qquad
 d+|2\pi x-2\pi y|_\T\le(1+2\pi)2^{-k}.
\]
Consequently,
\begin{align*}
 \E[Y_n(x)Y_n(y)]
 &\le\log\frac1{d+|2\pi x-2\pi y|_\T}+\log(1+2\pi)\\
 &\le C_d(2\pi x,2\pi y)+c.
\end{align*}
Thus
\[
 \E\nu_{\alpha,t,d}(\T)^b
 \le c_{\alpha,b}\E\!\left[
   \left(\int_0^1e^{\alpha Y_n(x)-\alpha^2n\log2/2}\,dx\right)^b\right].
\]
For a vertex $v$ at generation $n$, set $x_v=2n\log2-\sqrt2Y_n(v)$.
Then
\begin{equation}\label{eq:turn-branching-normalization}
 \int_0^1e^{\alpha Y_n-\alpha^2n\log2/2}\,dx
 =2^{-n(\alpha-\sqrt2)^2/2}\sum_{|v|=n}e^{-\vartheta x_v}.
\end{equation}
The one-generation increments have law $N(2\log2,2\log2)$, so
\[
 \begin{gathered}
 \E\sum_{|v|=1}1=2,\qquad
 \E\sum_{|v|=1}e^{-x_v}=1,\qquad
 \E\sum_{|v|=1}x_ve^{-x_v}=0,\\
 \E\sum_{|v|=1}e^{u|x_v|}<\infty\qquad(u>0).
 \end{gathered}
\]
These verify the hypotheses of~\cite[Proposition~2.1]{Mad}, which gives
\[
 \Pp\left\{n^{3\vartheta/2}\sum_{|v|=n}e^{-\vartheta x_v}
                       \ge e^{\vartheta x}\right\}
 \le c_\vartheta(1+x)e^{-x},\qquad n\ge2,\quad x\ge1.
\]
For $0<b<1/\vartheta$, integration of this tail yields
\begin{align*}
 \sup_{n\ge2}\E\!\left[
    \left(n^{3\vartheta/2}\sum_{|v|=n}e^{-\vartheta x_v}\right)^b\right]
 &\le c_{\vartheta,b}
    \left(1+\int_1^\infty(1+x)e^{-(1-\vartheta b)x}\,dx\right)<\infty,\\
 \E\nu_{\alpha,t,d}(\T)^b
 &\le c_{\alpha,b}2^{-nb(\alpha-\sqrt2)^2/2}n^{-3\vartheta b/2}\\
 &\le c_{\alpha,b}
    d^{b(\alpha-\sqrt2)^2/2}L_d^{-3\alpha b/(2\sqrt2)}.
\end{align*}
\end{proof}

\begin{proof}[Proof of Lemma~\ref{lem:turn-strip}]
For $0<\gamma<2$, points $z,z'$ in the compact cylinder and
$i,j\in\{t,\theta\}$, equation~\eqref{eq:pre-covariance-derivatives} gives
\begin{equation}\label{eq:turn-scaled-covariances}
 |\operatorname{Cov}(\delta\partial_i h_\delta(z),h_\delta(z'))|
 +|\operatorname{Cov}(\delta\partial_i h_\delta(z),
                            \delta\partial_j h_\delta(z'))|\le c.
\end{equation}
For $z=(t,\theta)$, define
\[
 O_\delta(t,\theta)
 =\sup_{\substack{|s-t|\le2\delta\\|\phi-\theta|_\T\le2\delta}}
       |h_\delta(s,\phi)-h_\delta(t,\theta)|.
\]
In a local angular chart, equation~\eqref{eq:linear-field-variances} gives,
for $z',z''$ in this window,
\[
 \|h_\delta(z')-h_\delta(z'')\|_2\le c\delta^{-1}|z'-z''|,
 \qquad
 |\operatorname{Cov}(h_\delta(z')-h_\delta(z),h_\delta(z))|\le c.
\]
Gaussian tilting, Dudley's bound and concentration
\cite[Theorems~2.10 and~2.9]{AW} yield, for $p\ge1$ and $b>0$,
\begin{equation}\label{eq:turn-tilted-oscillation}
 \sup_z\frac{\E[Z_\delta(z)^p e^{bO_\delta(z)}]}
                  {\E Z_\delta(z)^p}\le c_{p,b}.
\end{equation}
For a $\delta$-square $D$ with centre $z_D$, we have
\[
 \sup_D Z_\delta^p
 \le c_p Z_\delta(z_D)^p e^{p\gamma O_\delta(z_D)},
 \qquad
 \E Z_\delta(z_D)^p
 =e^{\gamma^2p(p-1)\Var h_\delta(z_D)/2}.
\]
Since $\Var h_\delta=\log(1/\delta)+O(1)$,
\begin{equation}\label{eq:turn-square-sup}
 \E\sup_D Z_\delta^p\le c_p\delta^{-\gamma^2p(p-1)/2},\qquad p\ge1.
\end{equation}

The identities $\partial_t\Var h_\delta=1$ and
$\partial_\theta\Var h_\delta=0$ give
\begin{align*}
 \partial_tZ_\delta
   &=(\gamma\partial_th_\delta-\gamma^2/2)Z_\delta,\\
 \partial_{tt}Z_\delta
   &=\bigl[\gamma\partial_{tt}h_\delta
        +(\gamma\partial_th_\delta-\gamma^2/2)^2\bigr]Z_\delta,\\
 \partial_\theta Z_\delta&=\gamma\partial_\theta h_\delta Z_\delta,\\
 \operatorname{Cov}(\partial_th_\delta,h_\delta)&=\tfrac12,
 \qquad
 \operatorname{Cov}(\partial_{tt}h_\delta,h_\delta)
      =-\Var(\partial_th_\delta).
\end{align*}
Gaussian tilting and~\eqref{eq:linear-field-variances} therefore give
\begin{equation}\label{eq:turn-density-derivatives}
 \begin{aligned}
 \sup_{t\in K_1,\theta}\E|\partial_t^kZ_\delta(t,\theta)|
      &\le c_k\delta^{-k},&&k=1,2,\\
 \sup_{t\in K_1,\theta}\E|\partial_\theta Z_\delta(t,\theta)|
      &\le c\delta^{-1}.
 \end{aligned}
\end{equation}
Put $s_0=t_0-M\delta$. The fundamental theorem of calculus gives
\begin{equation}\label{eq:turn-envelope-ftc}
 \begin{aligned}
 F_{\delta,M}(\theta)
 &\le Z_\delta(s_0,\theta)
      +\int_{T_{\delta,M}}|\partial_tZ_\delta(t,\theta)|\,dt\\
 &\le Z_\delta(s_0,\theta)
      +c\int_{T_{\delta,M}}Z_\delta(t,\theta)
                    (1+|\partial_th_\delta(t,\theta)|)\,dt.
 \end{aligned}
\end{equation}
Applying the same estimate to $\partial_tZ_\delta$ yields
\begin{align*}
 \delta\E\int_\T\sup_{t\in T_{\delta,M}}|\partial_tZ_\delta(t,\theta)|\,d\theta
 &\le\delta\E\int_\T|\partial_tZ_\delta(s_0,\theta)|\,d\theta\\
 &\quad+\delta\E\int_{\T\times T_{\delta,M}}
                      |\partial_{tt}Z_\delta|\,d\theta\,dt
 \le c_M.
\end{align*}

Let $0<\gamma<\sqrt2$ and $1<p<\min(2,2/\gamma^2)$.
For $A=\theta_0+[0,l]$, $\delta\le l\le1$, equation~\eqref{eq:pre-log-bound} gives
\[
 \E[h_\delta(t,\theta_0+lx)h_\delta(t,\theta_0+ly)]
 \le\log(1/l)+\log\frac1{|x-y|+\delta/l}+c,
 \qquad x,y\in[0,1].
\]
Comparison with the rescaled logarithmic field from the proof of
Lemma~\ref{lem:pre-regularization} gives
\begin{equation}\label{eq:turn-arc-moment}
 \sup_{t\in K_1}\E\!\left[\left(\int_AZ_\delta(t,\theta)\,d\theta\right)^p\right]
 \le c_p l^p e^{\gamma^2p(p-1)\log(1/l)/2}
 =c_p l^{\zeta_\gamma(p)}.
\end{equation}
Write $B^{(\delta)}=\rho_\delta*B$.
Even radial smoothing and Gaussian regression give
\[
 \E\bigl[|\delta\partial_th_\delta(t,\theta)|^p
                    \mid h_\delta(t,\cdot)\bigr]^{1/p}
 \le c_p(1+|B^{(\delta)}(t)|).
\]
The zero mode is independent of the nonzero modes, and Gaussian tilting gives
\[
 \frac{\E[(1+|B^{(\delta)}(t)|)^p e^{p\gamma B^{(\delta)}(t)}]}
      {\E e^{p\gamma B^{(\delta)}(t)}}\le c_p.
\]
Conditional Minkowski therefore yields
\begin{align*}
 \E\!\left[\left(\int_A\delta|\partial_tZ_\delta(t,\theta)|\,d\theta\right)^p\right]
 &\le c_p\E\!\left[(1+|B^{(\delta)}(t)|)^p
                          \nu_{\gamma,t,\delta}(A)^p\right]\\
 &\le c_p\E\nu_{\gamma,t,\delta}(A)^p
 \le c_p l^{\zeta_\gamma(p)}.
\end{align*}
Thus~\eqref{eq:turn-envelope-ftc} implies
\[
 \left\|\int_AF_{\delta,M}(\theta)\,d\theta\right\|_p
 \le c_p l^{\zeta_\gamma(p)/p}
          (1+|T_{\delta,M}|/\delta)
 \le c_{M,p}l^{\zeta_\gamma(p)/p}.
\]
Covering $T_{\delta,M}\times\T$ by $O_M(\delta^{-1})$ squares gives, for $b>0$,
\[
 \Pp\{\delta\|F_{\delta,M}\|_\infty>b\}
 \le c_{M,p}b^{-p}\delta^{p-1-\gamma^2p(p-1)/2}
 =c_{M,p}b^{-p}\delta^{\zeta_\gamma(p)-1}\longrightarrow0.
\]

For $\sqrt2\le\gamma<2$, define
\[
 \sigma_\delta(ds)=\delta_{t_0-M\delta}(ds)
             +\delta^{-1}\mathbf1_{T_{\delta,M}}(s)\,ds,
 \qquad \sigma_\delta(T_{\delta,M})=1+2M.
\]
For a centered Gaussian variable $Q$, write $:\!e^Q\!:=e^{Q-\Var(Q)/2}$.
Equations~\eqref{eq:turn-envelope-ftc} and~\eqref{eq:turn-scaled-covariances} give
\[
 \int_\T F_{\delta,M}\,d\theta
 \le c\sum_{\iota\in\{-1,0,1\}}
   \int_{\T\times T_{\delta,M}}
   :\!e^{\gamma h_\delta(s,\theta)
              +\iota\delta\partial_sh_\delta(s,\theta)}\!:
                 \,d\theta\,\sigma_\delta(ds),
\]
using $1+|x|\le c(e^x+e^{-x})$.
For $s,u\in T_{\delta,M}$ and $\iota\in\{-1,0,1\}$,
\begin{align*}
 &\operatorname{Cov}\bigl(
     \gamma h_\delta(s,\theta)+\iota\delta\partial_sh_\delta(s,\theta),
     \gamma h_\delta(u,\phi)+\iota\delta\partial_uh_\delta(u,\phi)\bigr)\\
 &\qquad\ge\gamma^2\log\frac1{\delta+|\theta-\phi|_\T}-c_M.
\end{align*}
Concave Kahane comparison and Lemma~\ref{lem:turn-chaos-mass} now give
\[
 \E\!\left[\left(\int_\T F_{\delta,M}\,d\theta\right)^b\right]
 \le c_{M,b}\E[\nu_{\gamma,t_0,\delta}(\T)^b]
 \longrightarrow0,\qquad 0<b<\sqrt2/\gamma.
\]
\end{proof}

\begin{proof}[Proof of Lemma~\ref{lem:turn-metric}]
Suppose $0<\gamma<\sqrt2$.
All radial integrals below are restricted to $K_1$. Since the Wick
variance is independent of angle,
\[
 \partial_\theta Y_\lambda(e^{-s},\theta)
 =-\int_{t_*}^s e^{-u}Z_\delta(u,\theta)
                     \partial_\theta h_\delta(u,\theta)\,du
   -\lambda(e^{-s}-r_*)\cos\theta.
\]
Fix $0<\varepsilon<1$ and take $M\delta<\varepsilon/2$. Put
\[
 \Psi_{\delta,\varepsilon}(\theta)
 =-\int_{t_*}^{t_0}\mathbf1_{\{|u-t_0|>\varepsilon\}}
       e^{-u}Z_\delta(u,\theta)\partial_\theta h_\delta(u,\theta)\,du.
\]
For $s\in T_{\delta,M}$, the integral from $t_0$ to $s$ lies in
$|u-t_0|\le\varepsilon$. Hence
\begin{equation}\label{eq:turn-low-split}
 G_{\delta,M}(\theta)
 \le c+|\Psi_{\delta,\varepsilon}(\theta)|
   +c\int_{|u-t_0|\le\varepsilon}
       Z_\delta(u,\theta)|\partial_\theta h_\delta(u,\theta)|\,du.
\end{equation}
Equation~\eqref{eq:turn-square-sup}, on $O_M(1)$ squares covering
$T_{\delta,M}\times\{\theta\}$, gives
\[
 \sup_{\delta,\theta}\E F_{\delta,M}(\theta)\le c_M.
\]
Angular reflection and~\eqref{eq:pre-covariance} give
\begin{align*}
 \operatorname{Cov}(\partial_\theta h_\delta(u,\theta),
                                   h_\delta(v,\theta))&=0,\\
 \big|\operatorname{Cov}(\partial_\theta h_\delta(u,\theta),
                       \partial_\theta h_\delta(v,\theta))\big|
       &\le c(\delta+|u-v|)^{-2},\\
 \sup_u\int_{K_1}(\delta+|u-v|)^{-2}\,dv&\le c\delta^{-1}.
\end{align*}
Conditionally on $h_\delta(\cdot,\theta)$, the far integral is
centered Gaussian and satisfies
\[
 \Var\!\left(\delta\Psi_{\delta,\varepsilon}(\theta)
           \,\middle|\,h_\delta(\cdot,\theta)\right)
 \le c\delta\int_{K_1}Z_\delta(u,\theta)^2\,du.
\]
Define $d\Pp_{s,\theta}=Z_\delta(s,\theta)d\Pp$. For
$s\in T_{\delta,M}$ and $|u-t_0|>\varepsilon$,
\[
 e^{\gamma^2\operatorname{Cov}(h_\delta(s,\theta),h_\delta(u,\theta))}
 \le c\varepsilon^{-\gamma^2}.
\]
The tilt leaves the angular derivative process unchanged. Thus, for $p>1$,
\[
 \|\delta\Psi_{\delta,\varepsilon}(\theta)\|_{L^p(\Pp_{s,\theta})}
 \le c_p\varepsilon^{-\gamma^2}
       \left\|\left(\delta\int_{K_1}Z_\delta(u,\theta)^2\,du\right)^{1/2}
       \right\|_p.
\]
Choose $1<p<p_1\le2$ with $p_1\gamma^2<2$ and put
$\upsilon=(1-1/p_1)(1-p_1\gamma^2/2)>0$.
Partition $K_1$ into intervals $J$ of length at most $\delta$.
Equation~\eqref{eq:turn-square-sup} gives
\begin{equation}\label{eq:turn-low-far-power}
 \left\|\left(\delta\int_{K_1}Z_\delta^2\,du\right)^{1/2}\right\|_p
 \le c\delta
       \left(\sum_J\E\sup_JZ_\delta^{p_1}\right)^{1/p_1}
 \le c\delta^\upsilon.
\end{equation}
The same estimate without $\varepsilon^{-\gamma^2}$ holds for
$\|\delta\Psi_{\delta,\varepsilon}\|_p$ under $\Pp$. For $p'=p/(p-1)$,
\[
 \sup_{s\in T_{\delta,M},\theta}
 \|\delta(1+|\partial_s h_\delta(s,\theta)|)\|_{L^{p'}(\Pp_{s,\theta})}
 \le c_{p'}.
\]
Equation~\eqref{eq:turn-envelope-ftc} and
H\"older's inequality yield
\begin{equation}\label{eq:turn-low-far}
 \begin{aligned}
 &\E\left[\delta\int_\T(1+F_{\delta,M})
              |\Psi_{\delta,\varepsilon}|\,d\theta\right]\\
 &\quad\le c_M\left(
       \sup_\theta\|\delta\Psi_{\delta,\varepsilon}(\theta)\|_p
       +\sup_{s\in T_{\delta,M},\theta}
          \|\delta\Psi_{\delta,\varepsilon}(\theta)\|_{L^p(\Pp_{s,\theta})}
                    \right)\\
 &\quad\le c_{M,p,p_1}\varepsilon^{-\gamma^2}\delta^\upsilon
       \longrightarrow0.
 \end{aligned}
\end{equation}

For the unweighted near integral, equation~\eqref{eq:turn-density-derivatives}
gives
\[
 \delta\E\int_\T\int_{|u-t_0|\le\varepsilon}
      Z_\delta(u,\theta)|\partial_\theta h_\delta(u,\theta)|\,du\,d\theta
 \le c\varepsilon.
\]
Split $|u-t_0|\le\varepsilon$ into dyadic shells $S_d$, down to
$d\asymp_M\delta$, and the remaining core. At scale $d$, partition
$\T$ into $O(d^{-1})$ intervals $J$ of length comparable to $d$.
Choose the shells so that
\[
 |S_d|\le c_Md,\qquad
 |u-s|\ge d/4\quad
 (u\in S_d,\ s\in T_{\delta,M},\ S_d\text{ not the core}).
\]
For the midpoint $\theta_J$ of $J$, define
\[
 \chi_d=h_d(t_0,\theta_J),\qquad
 V_d=\Var\chi_d=\log(1/d)+O(1).
\]
Reduce $\varepsilon$ so that $V_d\ge1$. For
$\theta\in J$, $s\in T_{\delta,M}$ and $u\in S_d$, put
\[
 h_1=h_\delta(s,\theta),\quad h_2=h_\delta(u,\theta),\qquad
 Q_1=\delta\partial_s h_\delta(s,\theta),\quad
 Q_2=\delta\partial_\theta h_\delta(u,\theta).
\]
Rescaling the covariance at $d$ and
using~\eqref{eq:turn-scaled-covariances} give, for $i=1,2$,
\begin{align*}
 c_i:=\operatorname{Cov}(h_i,\chi_d)&=V_d+O_M(1),\\
 \operatorname{Cov}(h_1,h_2\mid\chi_d)
 &=\operatorname{Cov}(h_1,h_2)-c_1c_2/V_d\le c_M,\\
 \Var Q_i+|\operatorname{Cov}(Q_i,\chi_d)|
       +\sum_{j=1}^2|\operatorname{Cov}(Q_i,h_j)|&\le c_M.
\end{align*}
The separation bound applies off the core; on the core,
$\log(d/\delta)=O_M(1)$. Conditional Gaussian regression yields
\begin{align*}
 &\E[Z_\delta(s,\theta)Z_\delta(u,\theta)\mid\chi_d]\\
 &\quad=\exp\left\{
   \frac{\gamma(c_1+c_2)\chi_d}{V_d}
  -\frac{\gamma^2(c_1^2+c_2^2)}{2V_d}
  +\gamma^2\operatorname{Cov}(h_1,h_2\mid\chi_d)\right\}.
\end{align*}
Under this conditional tilt, $Q_i$ has variance at most $c_M$ and mean
\[
 \frac{\operatorname{Cov}(Q_i,\chi_d)}{V_d}\chi_d
       +\gamma\sum_{j=1}^2\operatorname{Cov}(Q_i,h_j\mid\chi_d)
 =O_M(1+|\chi_d|/V_d).
\]
Consequently,
\begin{align*}
 &\E[Z_\delta(s,\theta)Z_\delta(u,\theta)
                   (1+|Q_1|)(1+|Q_2|)\mid\chi_d]\\
 &\quad\le c_M
  e^{2\gamma\chi_d-\gamma^2V_d+c_M(1+|\chi_d|/V_d)}
                 (1+|\chi_d|/V_d)^2.
\end{align*}
Set
\[
 A_{d,J}=\int_JF_{\delta,M}(\theta)
       \int_{S_d}Z_\delta(u,\theta)
          \delta|\partial_\theta h_\delta(u,\theta)|\,du\,d\theta.
\]
By~\eqref{eq:turn-envelope-ftc}, $|J||S_d|\le c_Md^2$ and
$1+|T_{\delta,M}|/\delta=1+2M$,
\[
 \E[A_{d,J}\mid\chi_d]
 \le c_Md^2
    e^{2\gamma\chi_d-\gamma^2V_d+c_M(1+|\chi_d|/V_d)}
                   (1+|\chi_d|/V_d)^2.
\]
Conditional Jensen and Gaussian tilting give, for $0<b\le1$,
\begin{equation}\label{eq:turn-low-cell}
 \begin{aligned}
 \E[A_{d,J}^b]
 &\le\E\bigl[\E[A_{d,J}\mid\chi_d]^b\bigr]\\
 &\le c_{M,b}d^{2b}e^{(2b^2-b)\gamma^2V_d}
 \le c_{M,b}d^{2b+\gamma^2b-2\gamma^2b^2}.
 \end{aligned}
\end{equation}
Here the tilted law of $\chi_d/V_d$ has mean $2b\gamma$ and
variance $V_d^{-1}\le1$.

Choose $b=1$ for $0<\gamma\le1/\sqrt2$ and
$b=(\sqrt2\gamma)^{-1}$ otherwise. Then
\[
 \nu=-1+2b+\gamma^2b-2\gamma^2b^2
 =\begin{cases}
  1-\gamma^2,&0<\gamma\le1/\sqrt2,\\
  (\sqrt2-\gamma)^2/(\sqrt2\gamma),&1/\sqrt2<\gamma<\sqrt2.
 \end{cases}
\]
Since $\nu>0$, subadditivity over the cells and dyadic shells gives
\begin{align*}
 &\E\left[\left(\int_\T F_{\delta,M}(\theta)
       \int_{|u-t_0|\le\varepsilon}Z_\delta(u,\theta)
            \delta|\partial_\theta h_\delta(u,\theta)|\,du\,d\theta
       \right)^b\right]\\
 &\quad\le\sum_d\sum_J\E[A_{d,J}^b]
 \le c_{M,b}\sum_{j\ge0}(2^{-j}\varepsilon)^\nu
 \le c_{M,b}\varepsilon^\nu.
\end{align*}
The bounded term in~\eqref{eq:turn-low-split} contributes at most
$c_M\delta$ in expectation. Thus, for $x>0$,
\begin{align*}
 &\limsup_{\delta\downarrow0}
 \Pp\left\{\delta\int_\T(1+F_{\delta,M})G_{\delta,M}\,d\theta>x\right\}\\
 &\quad\le c_{M,b}\bigl(x^{-1}\varepsilon+x^{-b}\varepsilon^\nu\bigr)
       \xrightarrow[\varepsilon\downarrow0]{}0.
\end{align*}

Let $\sqrt2\le\gamma<2$.
Retain $\sigma_\delta$ and the Wick notation from the proof of
Lemma~\ref{lem:turn-strip}. Then
\[
 G_{\delta,M}(\theta)
 \le c+c\int_{K_1}Z_\delta(u,\theta)
                            |\partial_\theta h_\delta(u,\theta)|\,du.
\]
For $\iota,\iota'\in\{-1,0,1\}$, set
\[
 h^{(2)}_{\delta,\iota,\iota'}(s,u,\theta)
 =\gamma h_\delta(s,\theta)+\gamma h_\delta(u,\theta)
       +\iota\delta\partial_s h_\delta(s,\theta)
       +\iota'\delta\partial_\theta h_\delta(u,\theta).
\]
Equation~\eqref{eq:turn-scaled-covariances} gives, uniformly in $s,u,\theta$,
\[
 \begin{aligned}
 &\frac12\Var h^{(2)}_{\delta,\iota,\iota'}(s,u,\theta)
 -\frac{\gamma^2}{2}\bigl[\Var h_\delta(s,\theta)
                         +\Var h_\delta(u,\theta)\bigr]\\
 &\qquad=\gamma^2\operatorname{Cov}(h_\delta(s,\theta),h_\delta(u,\theta))+O(1).
 \end{aligned}
\]
Thus~\eqref{eq:turn-envelope-ftc} and $1+|x|\le2(e^x+e^{-x})$ yield
\begin{multline}\label{eq:turn-pair-majorant}
 \delta\int_\T F_{\delta,M}G_{\delta,M}\,d\theta
 \le c\delta\int_\T F_{\delta,M}\,d\theta\\
 {}+c\sum_{\iota\in\{-1,0,1\}}
              \sum_{\iota'\in\{-1,0,1\}}
 \int_{\T\times T_{\delta,M}\times K_1}
       e^{\gamma^2\operatorname{Cov}(h_\delta(s,\theta),h_\delta(u,\theta))}
       :\!e^{h^{(2)}_{\delta,\iota,\iota'}(s,u,\theta)}\!:
       \,d\theta\,\sigma_\delta(ds)\,du.
\end{multline}
The first term tends to zero in probability by Lemma~\ref{lem:turn-strip}.
For a fixed sign pair, suppress its indices and denote its integral over
a measurable set $E\subset K_1$ of back radii by $Z_\delta^{(2)}(E)$.

Fix $\varepsilon>0$ and take $M\delta<\varepsilon/2$.
For $s,s'\in T_{\delta,M}$ and $u,u'\in K_1$ with
$|u-t_0|,|u'-t_0|>\varepsilon$, we have
\[
 \begin{aligned}
 e^{\gamma^2\operatorname{Cov}(h_\delta(s,\theta),h_\delta(u,\theta))}
     &\le c_\varepsilon,\\
 \operatorname{Cov}(h^{(2)}_\delta(s,u,\theta),
                   h^{(2)}_\delta(s',u',\phi))
     &\ge\gamma^2\log\frac1{\delta+|\theta-\phi|_\T}-c_M.
 \end{aligned}
\]
Concave Kahane comparison and Lemma~\ref{lem:turn-chaos-mass} give,
for $0<b<\sqrt2/(2\gamma)$,
\begin{equation}\label{eq:turn-pair-far}
 \E\bigl[Z_\delta^{(2)}(\{|u-t_0|>\varepsilon\})^b\bigr]
 \le c_{M,\varepsilon,b}
       \E[\nu_{\gamma,t_0,\delta}(\T)^b]
 \longrightarrow0.
\end{equation}

On a dyadic shell $d\le|u-t_0|\le2d$ with $d\ge2(M+1)\delta$,
\[
 \begin{aligned}
 e^{\gamma^2\operatorname{Cov}(h_\delta(s,\theta),h_\delta(u,\theta))}
     &\le c_Md^{-\gamma^2},\\
 \operatorname{Cov}(h^{(2)}_\delta(s,u,\theta),
                   h^{(2)}_\delta(s',u',\phi))
     &\ge4\gamma^2\log\frac1{d+|\theta-\phi|_\T}-c_M.
 \end{aligned}
\]
Here $s,s'\in T_{\delta,M}$ and $u,u'$ lie in the shell.
Comparison with $2\gamma h_d(t_0,\cdot)$ gives
\begin{align}
 \E\bigl[Z_\delta^{(2)}(\{d\le|u-t_0|\le2d\})^b\bigr]
 &\le c_{M,b}d^{b(1-\gamma^2)}
       \E[\nu_{2\gamma,t_0,d}(\T)^b]\notag\\
 &\le c_{M,b}d^{b(\gamma-\sqrt2)^2}
                        L_d^{-3\gamma b/\sqrt2}.
 \label{eq:turn-pair-shell}
\end{align}
The same comparison on the core gives
\[
 \E\bigl[Z_\delta^{(2)}(\{|u-t_0|\le2(M+1)\delta\})^b\bigr]
 \le c_{M,b}\delta^{b(\gamma-\sqrt2)^2}
                    L_\delta^{-3\gamma b/\sqrt2}
 \longrightarrow0.
\]
Choose
\[
 \frac{\sqrt2}{3\gamma}<b<\frac{\sqrt2}{2\gamma}.
\]
Subadditivity over the shells and core yields
\begin{align*}
 &\limsup_{\delta\downarrow0}
 \E\bigl[Z_\delta^{(2)}(\{|u-t_0|\le\varepsilon\})^b\bigr]\\
 &\qquad\le c_{M,b}\sum_{k\ge\log_2(1/\varepsilon)-c_M}
       2^{-kb(\gamma-\sqrt2)^2}(1+k)^{-3\gamma b/\sqrt2}
       \xrightarrow[\varepsilon\downarrow0]{}0,
 \qquad \frac{3\gamma b}{\sqrt2}>1.
\end{align*}
Together with~\eqref{eq:turn-pair-majorant} and~\eqref{eq:turn-pair-far},
this proves~\eqref{eq:turn-metric-high}.

For~\eqref{eq:turn-height-sup}, fix $0<\gamma<2$. For $k\ge1$ and sufficiently small $\delta$, the Wick identity gives
\[
 \E[Z_\delta(s,\theta)Z_\delta(u,\phi)]
 =e^{\gamma^2\operatorname{Cov}(h_\delta(s,\theta),h_\delta(u,\phi))}
 \le c_k,\qquad |s-u|\ge(2k)^{-1}.
\]
For $0<\varepsilon<1$, choose continuous $\chi_{k,\varepsilon}$ on $(K_1\times\T)^2$ with
\[
 \mathbf1_{\{|s-u|\ge k^{-1},\ |\theta-\phi|_\T\le\varepsilon\}}
 \le\chi_{k,\varepsilon}
 \le\mathbf1_{\{|s-u|>(2k)^{-1},\ |\theta-\phi|_\T<2\varepsilon\}}.
\]
Weak convergence and Fatou's lemma imply
\begin{equation}\label{eq:turn-projection-pairs}
 \begin{aligned}
 &\E(\mu_\gamma\otimes\mu_\gamma)
   \{|s-u|\ge k^{-1},\ |\theta-\phi|_\T\le\varepsilon\}\\
 &\quad\le\liminf_{\delta\downarrow0}
       \E\int\chi_{k,\varepsilon}\,d(\mu_{\gamma,\delta}\otimes\mu_{\gamma,\delta})
       \le c_k\varepsilon.
 \end{aligned}
\end{equation}
Letting $\varepsilon\downarrow0$ and then $k\uparrow\infty$ gives
\[
 \E(\mu_\gamma\otimes\mu_\gamma)\{s\ne u,\ \theta=\phi\}=0.
\]
Since $\mu_\gamma$ has no atoms,
\[
 \sup_{\theta\in\T}\mu_\gamma(K_1\times\{\theta\})^2
 \le(\mu_\gamma\otimes\mu_\gamma)\{\theta=\phi\}=0
 \qquad\Pp\text{-almost surely}.
\]
A fixed angular partition and weak convergence give, for $x>0$ and suprema over arcs,
\[
 \limsup_{\delta\downarrow0}\Pp\left\{
   \sup_{|A|\le2\delta}\mu_{\gamma,\delta}(K_1\times A)>x\right\}
 \le\Pp\left\{\sup_{|A|\le4\varepsilon}
           \mu_\gamma(K_1\times A)\ge x/2\right\}
 \xrightarrow[\varepsilon\downarrow0]{}0.
\]
Partition $\T$ into arcs $A$ with $\delta\le|A|\le2\delta$.
By angular constancy of $\Var h_\delta(s,\theta)$,
\[
 \delta\sup_{\theta\in A}Z_\delta(s,\theta)
 \le\int_A Z_\delta(s,\phi)e^{\gamma O_\delta(s,\phi)}\,d\phi.
\]
For $L>0$, integration in $s$ and~\eqref{eq:turn-tilted-oscillation} give
\begin{align*}
 \delta\sup_\theta\int_{K_1}Z_\delta(s,\theta)\,ds
 &\le c e^{\gamma L}\max_A\mu_{\gamma,\delta}(K_1\times A)\\
 &\quad+\int_{K_1\times\T}Z_\delta e^{\gamma O_\delta}
                       \mathbf1_{\{O_\delta>L\}}\,ds\,d\theta,\\
 \E\int_{K_1\times\T}Z_\delta e^{\gamma O_\delta}
        \mathbf1_{\{O_\delta>L\}}\,ds\,d\theta
 &\le e^{-L}\int_{K_1\times\T}
           \E[Z_\delta e^{(\gamma+1)O_\delta}]\,ds\,d\theta
 \le c e^{-L}.
\end{align*}
Therefore, for $x>0$,
\[
 \limsup_{\delta\downarrow0}\Pp\left\{
       \delta\sup_\theta\int_{K_1}Z_\delta(s,\theta)\,ds>x\right\}
 \le cx^{-1}e^{-L}\xrightarrow[L\uparrow\infty]{}0.
\]
The radial primitive now gives
\[
 \delta\sup_\theta|Y_\lambda(r_0,\theta)|
 \le c\delta+c\delta\sup_\theta\int_{K_1}Z_\delta(s,\theta)\,ds
 \xrightarrow{\Pp}0.
\]
\end{proof}

\section{Estimates for Liouville cycle counts}\label{app:weak-estimates}

\subsection{Derivatives of the circle load}
\label{app:weak-derivative-low}

Put $k_\delta=h_\delta-D_{1,\delta}\sin\theta$.
Write $Z_\delta^\perp(t,\theta)$ for the density of
$\nu^\perp_{\gamma,t,\delta}$ and set
\[
 b_{\delta,z}(\theta)=\frac{\sin\theta}{\pi}
       e^{\gamma z\sin\theta-\gamma^2v_\delta\sin^2\theta/2},
 \qquad
 b_z(\theta)=\frac{\sin\theta}{\pi}
       e^{\gamma z\sin\theta-\gamma^2\sin^2\theta/2}.
\]
Thus $F_\delta(t,z)=\gamma^{-1}\int_\T
b_{\delta,z}Z_\delta^\perp\,d\theta$. Fix $M>0$. Since $v_\delta\to1$,
\[
 \sup_\theta\|b_{\delta,\cdot}(\theta)-b_\cdot(\theta)\|_{C^2([-M,M])}
      \longrightarrow0.
\]
In planar coordinates $(s,u)$, define
\[
 G=[(\rho*\rho)\otimes(\psi*\psi)]*(-\log|\cdot|),
 \qquad k_0(u)=-\partial_s^2G(0,u),
 \qquad H_\gamma=\int_{\mathbb R}k_0(u)e^{\gamma^2G(0,u)}\,du .
\]
The convolution defining $G$ is on $\mathbb R^2$.
Propositions~\ref{prop:pre-subcritical} and~\ref{prop:pre-critical} give
\[
 0<\E V_\gamma(t)<\infty,
 \qquad 0<\gamma<\sqrt2,\quad t\in K_1.
\]

\begin{proof}[Proof of Lemma~\ref{lem:weak-derivative} for $0<\gamma\le1/\sqrt2$]
The moment and regression estimates below hold for $0<\gamma<\sqrt2$.
The identity $k=h-D_1\sin\theta$ gives
\[
 \Var k_\delta(t,\theta)
     =t+c_\delta-v_\delta\sin^2\theta,
 \qquad c_\delta=\log(1/\delta)+O(1).
\]
At a fixed $(t,\theta)$ and for $r>1$, define, whenever the moments are finite,
\[
 \E_r Y=\frac{\E[(Z_\delta^\perp(t,\theta))^rY]}
                  {\E[(Z_\delta^\perp(t,\theta))^r]},
 \qquad \Var_r Y=\E_r[(Y-\E_rY)^2].
\]
Gaussian regression gives
\[
 \begin{aligned}
 \E_r\partial_tk_\delta&=r\gamma/2,&
 \E_r\partial_{tt}k_\delta&=-r\gamma\Var(\partial_tk_\delta),\\
 \Var_r(\partial_t^i k_\delta)&\le c\delta^{-2i},&&i=1,2,\\
 \E[(Z_\delta^\perp)^r]&\le c_r\delta^{-\gamma^2r(r-1)/2}.
 \end{aligned}
\]
The differentiation identities used in~\eqref{eq:turn-density-derivatives}
apply to $Z_\delta^\perp$, since $\partial_t\Var k_\delta=1$.
For $j=0,1,2$, we have
$\partial_z^j b_{\delta,z}=(\gamma\sin\theta)^j b_{\delta,z}$.
Minkowski's and Sobolev's inequalities yield
\begin{equation}\label{eq:weak-derivative-polynomial}
 \sup_{t\in K_1}
 \left\|\sup_{|z|\le M}
       |\partial_t^i\partial_z^jF_\delta(t,z)|\right\|_r
 \le c_{M,r,i,j}\delta^{-i-\gamma^2(r-1)/2},
 \qquad i\in\{1,2\},\quad j\in\{0,1,2\}.
\end{equation}
Put $\widetilde k=k-B$ and
$\widetilde k_\delta=k_\delta-B^{(\delta)}$. Evenness of $\rho$ makes
$\partial_t\widetilde k_\delta(t,\cdot)$ independent of
$\widetilde k_\delta(t,\cdot)$. Separating the zero mode and the Wick
normalization gives
\begin{equation}\label{eq:weak-derivative-zero-mode}
 \begin{gathered}
 \partial_tF_\delta(t,z)
 =\int_\T b_{\delta,z}(\theta)Z_\delta^\perp(t,\theta)
                         \partial_t\widetilde k_\delta(t,\theta)\,d\theta
        +E_\delta(t,z),\\
 E_\delta(t,z)
 =\bigl(\partial_tB^{(\delta)}(t)-\gamma/2\bigr)
                  \int_\T b_{\delta,z}Z_\delta^\perp(t,\theta)\,d\theta.
 \end{gathered}
\end{equation}
Regression on $B^{(\delta)}$ and Lemma~\ref{lem:pre-regularization} give,
for $1<p<2/\gamma^2$,
\[
 \begin{aligned}
 |\E[\partial_tB^{(\delta)}\mid B^{(\delta)}]|
      &\le c|B^{(\delta)}|,\qquad
 \Var(\partial_tB^{(\delta)}\mid B^{(\delta)})\le c\delta^{-1},\\
 \sup_{t\in K_1}\|E_\delta(t,\cdot)\|_{L^p(\Pp;C^2([-M,M]))}
      &\le c_{M,p}\delta^{-1/2}.
 \end{aligned}
\]
Here $B$ is independent of $\widetilde k$, and bounded covariance
comparison preserves the residual circle-mass moments.

For distinct times $t_1,\ldots,t_m$, fix $N\ge1$ and let
$\mathcal H_{\delta,N}$ be the sigma field generated by the entire
paths of $B,A_n,D_n$, $n\le N$, and by the values at these times of
all remaining smoothed modes. Let $D>0$ be the minimum separation
of the times, taking $D=1$ if $m=1$, and put
$q_{n,\delta}=\widehat\psi(n\delta)$.
For either mode of frequency $n>N$, its position covariance matrix
$C_{n,\delta}$ and its derivative--position covariance matrix
$T_{n,\delta}$ satisfy
\[
 \lambda_{\min}(C_{n,\delta})
       \ge\frac{c_Dq_{n,\delta}^2}{n(1+n\delta)},
 \qquad (T_{n,\delta})_{ii}=0,
 \qquad |(T_{n,\delta})_{ij}|
       \le c_Dq_{n,\delta}^2e^{-nD/2}\quad(i\ne j)
\]
for all sufficiently large $n$; a zero multiplier contributes nothing.
The first bound follows by integration where $\rho>0$ and diagonal
dominance; each remaining nonzero matrix has a nonsingular limit.
For the vector $V_{n,\delta}$ of mode values, its regression mean is
$T_{n,\delta}C_{n,\delta}^{-1}V_{n,\delta}$, and
\[
 \begin{aligned}
 \|T_{n,\delta}C_{n,\delta}^{-1}T_{n,\delta}^{\mathsf T}\|
      &\le c_Dn(1+n\delta)q_{n,\delta}^2e^{-nD},\\
 \sum_{n>N}\sqrt{n(1+n\delta)}\,|q_{n,\delta}|e^{-nD/2}
      &\le c_D.
 \end{aligned}
\]
The covariance of each regression mean with its own slice is zero.

Set
\[
 K_\delta(\theta-\phi)
 =\operatorname{Cov}(\partial_th_\delta(t,\theta),
                                      \partial_th_\delta(t,\phi)),
\]
and define the normalized variance form
\[
 Q_{\delta,t}(z,z')
 =S_\delta^{-2}\iint_{\T^2} b_{\delta,z}(\theta)b_{\delta,z'}(\phi)
     Z_\delta^\perp(t,\theta)Z_\delta^\perp(t,\phi)
                       K_\delta(\theta-\phi)\,d\theta\,d\phi .
\]
Define
\[
 \zeta_{\delta,i}(z)=S_\delta^{-1}\int_\T
 b_{\delta,z}Z_\delta^\perp(t_i,\theta)
 \left(\partial_t\widetilde k_\delta(t_i,\theta)
 -\E[\partial_t\widetilde k_\delta(t_i,\theta)
                        \mid\mathcal H_{\delta,N}]\right)d\theta.
\]
Conditionally on $\mathcal H_{\delta,N}$, the $\zeta_{\delta,i}$ are
centered Gaussian. The covariance corrections are $O_N(\delta^{-1})$
on a slice and $O_{N,D}(1)$ between distinct slices. Since
\[
 \delta^{-1}S_\delta^{-2}
     \max_{1\le i\le m}\nu^\perp_{\gamma,t_i,\delta}(\T)^2
                                  \xrightarrow{\Pp}0,
\]
we obtain
\begin{equation}\label{eq:weak-derivative-regression}
 \begin{aligned}
  \E[\zeta_{\delta,i}(z)\zeta_{\delta,i}(z')
                           \mid\mathcal H_{\delta,N}]
      &=Q_{\delta,t_i}(z,z')+o_{\Pp}(1),\\
  \E[\zeta_{\delta,i}(z)\zeta_{\delta,j}(z')
                           \mid\mathcal H_{\delta,N}]&=o_{\Pp}(1)
                       \qquad(i\ne j).
 \end{aligned}
\end{equation}
The zero mode, the finitely many retained modes and the regression
means satisfy, for $1<p<2/\gamma^2$,
\[
 \max_i\|S_\delta^{-1}\partial_tF_\delta(t_i,\cdot)
             -\zeta_{\delta,i}\|_{L^p(\Pp;C([-M,M]))}
 \le c_{N,M,p}S_\delta^{-1}\delta^{-1/2}\longrightarrow0.
\]

To compute the diagonal limit, write
$C^\perp_\delta(t;\theta,\phi)=
\E[k_\delta(t,\theta)k_\delta(t,\phi)]$.
Rescaling~\eqref{eq:pre-covariance} inside the convolution gives
\begin{equation}\label{eq:weak-derivative-kernel}
 \begin{gathered}
 |K_\delta(x)|\le c(\delta+|x|_\T)^{-2},\qquad
 \delta^2K_\delta(\delta u)\longrightarrow k_0(u),\\
 C^\perp_\delta(t;\theta,\theta+\delta u)-\log(1/\delta)
       \longrightarrow t-\sin^2\theta+G(0,u).
 \end{gathered}
\end{equation}
The limits are uniform in $t,\theta$ and bounded $u$ intervals;
outside the smoothing window, direct differentiation gives the kernel bound.
The Fourier convention of Section~\ref{sec:preliminaries} yields
\[
 k_0=(\psi*\psi)*
 \left[u\longmapsto\frac12\int_{\mathbb R}
       |\xi|\,|\widehat\rho(\xi)|^2e^{-|\xi||u|}\,d\xi\right].
\]
Hence $k_0>0$, $k_0(u)\le c(1+|u|)^{-2}$ and
$0<H_\gamma<\infty$.

At a fixed $t$, define, for $u\in\mathbb R$,
\[
 \bar k_{\delta,u}(t,\theta)
    =\tfrac12[k_\delta(t,\theta)+k_\delta(t,\theta+\delta u)],
 \qquad
 M_{\delta,u}(d\theta)
   =e^{2\gamma \bar k_{\delta,u}-2\gamma^2\Var \bar k_{\delta,u}}\,d\theta .
\]
The product identity is
\begin{equation}\label{eq:weak-derivative-fusion}
 Z_\delta^\perp(t,\theta)Z_\delta^\perp(t,\theta+\delta u)\,d\theta
   =e^{\gamma^2C^\perp_\delta(t;\theta,\theta+\delta u)}
                                               M_{\delta,u}(d\theta).
\end{equation}
If $0<\gamma<1/\sqrt2$, Proposition~\ref{prop:pre-subcritical}
applied to the average of the two translated mollifiers gives, for fixed
$u\in\mathbb R$ and $f\in C(\T)$,
\[
 \int_\T f\,dM_{\delta,u}
     \xrightarrow{L^1(\Pp)}\int_\T f\,d\nu^\perp_{2\gamma,t}.
\]
After $\phi=\theta+\delta u$, the covariance
$Q_{\delta,t}(z,z')$ equals
\[
 \int_{-\pi/\delta}^{\pi/\delta}\delta^2K_\delta(\delta u)
   \int_\T b_{\delta,z}(\theta)b_{\delta,z'}(\theta+\delta u)
       e^{\gamma^2(C^\perp_\delta(t;\theta,\theta+\delta u)
                         -\log(1/\delta))}M_{\delta,u}(d\theta)\,du .
\]
The expected absolute integrand is bounded by
$c_M(1+|u|)^{-2-\gamma^2}$. Dominated convergence gives
\begin{equation}\label{eq:weak-derivative-low-covariance}
 \begin{aligned}
 Q_t(z,z')&=H_\gamma e^{\gamma^2t}
    \int_\T b_z(\theta)b_{z'}(\theta)e^{-\gamma^2\sin^2\theta}
                                      \nu^\perp_{2\gamma,t}(d\theta),\\
 \E|Q_{\delta,t}(z,z')-Q_t(z,z')|&\longrightarrow0.
 \end{aligned}
\end{equation}

At $\gamma=1/\sqrt2$, put
$\widehat M_{\delta,u}=\sqrt{\log(1/\delta)}M_{\delta,u}$.
For fixed $u$, the covariance of $\bar k_{\delta,u}$ differs from the
Fourier-cutoff covariance at $\lfloor\delta^{-1}\rfloor$ by $O_u(1)$,
and the difference tends uniformly to zero away from the diagonal. Proposition~\ref{prop:pre-critical}
and \cite[Theorem~1.1]{JScrit} give, in the weak topology of finite measures,
\[
 \widehat M_{\delta,u}\xrightarrow{d}\nu^\perp_{\sqrt2,t}.
\]

Let $P$ be a finite linear combination of Gaussian mode values and
$\Phi$ a bounded continuous functional on finite measures. Set
\[
 c_{\delta,P}=\operatorname{Cov}(P,\bar k_{\delta,u}(t,\cdot))
       \longrightarrow c_P=\operatorname{Cov}(P,k(t,\cdot))
       \quad\text{uniformly}.
\]
Gaussian tilting gives
\[
 \begin{aligned}
 \E[e^{P-\Var(P)/2}\Phi(\widehat M_{\delta,u})]
 &=\E\Phi(e^{\sqrt2c_{\delta,P}}\widehat M_{\delta,u})\\
 &\longrightarrow\E\Phi(e^{\sqrt2c_P}\nu^\perp_{\sqrt2,t})
 =\E[e^{P-\Var(P)/2}\Phi(\nu^\perp_{\sqrt2,t})].
 \end{aligned}
\]
Totality of Gaussian exponentials in $L^2(\sigma(h))$ gives stable
convergence. Since the limit is $\sigma(h)$-measurable, the convergence
is in probability.
Lemma~\ref{lem:turn-chaos-mass} and
H\"older's inequality after deleting $D_1$ give
\begin{equation}\label{eq:weak-derivative-critical-moment}
 \sup_{\substack{0<\delta<\delta_0\\t\in K_1}}
 \E[\widehat M_{\delta,0}(\T)^s]<\infty,
 \qquad 0<s<1.
\end{equation}
Moreover $2Z_\delta^\perp(\theta)Z_\delta^\perp(\phi)
\le Z_\delta^\perp(\theta)^2+Z_\delta^\perp(\phi)^2$ and
$\Var k_\delta=\log(1/\delta)+O(1)$ bound the absolute integrand
of the critical covariance by
\[
 c_M(1+|u|)^{-2}\widehat M_{\delta,0}(\T).
\]
Define $Q_t$ by~\eqref{eq:weak-derivative-low-covariance} with
$\nu^\perp_{\sqrt2,t}$. Fix $z,z'$ and suppress these arguments below;
a superscript $(U)$ restricts the $u$ integral to $[-U,U]$.
For fixed $A,U,\varepsilon>0$, dominated convergence on the bounded-mass
events gives
\[
 \begin{aligned}
 &\Pp\{|Q_{\delta,t}^{(U)}-Q_t^{(U)}|>\varepsilon,
      \ \widehat M_{\delta,0}(\T)\le A,
      \ \nu_{\sqrt2,t}^\perp(\T)\le A\}\longrightarrow0,\\
 &|Q_{\delta,t}-Q_{\delta,t}^{(U)}|+|Q_t-Q_t^{(U)}|
 \le\frac{c_M}{1+U}
       [\widehat M_{\delta,0}(\T)+\nu_{\sqrt2,t}^\perp(\T)].
 \end{aligned}
\]
Letting $\delta\downarrow0$, $U\uparrow\infty$ and $A\uparrow\infty$
gives $Q_{\delta,t}(z,z')\xrightarrow{\Pp}Q_t(z,z')$.

For $l\ge1$, $z_1,\ldots,z_l\in[-M,M]$ and $u\in\mathbb R^{m\times l}$,
\eqref{eq:weak-derivative-regression} gives
\[
 \begin{aligned}
 &\E\!\left[\exp\!\left\{\mathrm i\sum_{i=1}^m\sum_{j=1}^l
       u_{ij}\zeta_{\delta,i}(z_j)\right\}
                         \middle|\mathcal H_{\delta,N}\right]\\
 &\quad=\exp\!\left\{-\frac12\sum_{i=1}^m\sum_{j,j'=1}^l
       u_{ij}u_{ij'}Q_{\delta,t_i}(z_j,z_{j'})\right\}+o_\Pp(1).
 \end{aligned}
\]
The covariance limits give convergence jointly with the first $N$
mode paths. Conditional approximation as $N\to\infty$ gives stable
convergence relative to $\sigma(h)$.

For $1<p<2$ and $0<\delta<\delta_0$, conditional Gaussian moments
and integration in $z$ give
\begin{equation}\label{eq:weak-derivative-sobolev}
 \begin{aligned}
 &\sup_{t\in K_1}\E\|S_\delta^{-1}\partial_tF_\delta(t,\cdot)
                                  \|_{W^{2,p}([-M,M])}^p\\
 &\quad\le c_{M,p}\left[(S_\delta\sqrt\delta)^{-p}
 +\begin{cases}
 1,&\gamma<1/\sqrt2,\\
 \sup_{t\in K_1}\E[\widehat M_{\delta,0}(\T)^{p/2}],&\gamma=1/\sqrt2
 \end{cases}\right]\\
 &\quad\le c_{M,p}.
 \end{aligned}
\end{equation}
Since $W^{2,p}([-M,M])$ embeds compactly in $C^1([-M,M])$, this proves
parameter tightness and~\eqref{eq:weak-derivative-moment}.
The same computation for the full field $h$, with angular weight
$\sin\theta/\pi$, and uniform integrability give
\[
 \frac{S_\delta^{-1}\E|J_\delta'(t)|}{\E V_\gamma(t)}
       \longrightarrow\sqrt{2H_\gamma/\pi}=k_\gamma,
 \qquad t\in K_1.
\]
By~\eqref{eq:weak-derivative-low-covariance} and~\eqref{eq:weak-residual-weight},
the conditional absolute mean is
\[
 \sqrt{\frac2\pi}\,Q_t(z,z)^{1/2}=W_\gamma^\perp(t,z).
\]
\end{proof}

\subsection{The fused variance}

We first record the one-dimensional case of
\cite[Assumption~2.15, Theorem~C and Proposition~2.21]{BHmark}.
Let $k_\star$ be a smooth, even, nonnegative positive definite function supported in
$(-1,1)$, with $k_\star(0)=1$. Let $(h_s^\star)_{s\ge0}$ be a centered
Gaussian family of fields on $\mathbb R$ with independent scale
increments and covariance
\[
 \E[h_s^\star(x)h_s^\star(y)]
       =\int_0^s k_\star(e^u(x-y))\,du .
\]
Write $h^\star$ for its distributional limit,
$\mathcal F_s^\star=\sigma(h_u^\star:0\le u\le s)$ and
$\nu_{\sqrt2}^\star$ for its critical chaos in the
$\sqrt{s}$ normalization. Let $(Y_s)_{s\ge0}$ be real continuous random
fields, independent of $\mathcal F_s^\star$ at each $s$, such that
$Y_s(\cdot)\overset{d}=Y(e^s\cdot)$ for a stationary field $Y$.
Assume that $Y_s(x)$ and $Y_s(y)$ are independent when
$|x-y|>e^{-s}$ and that $\E e^{pY(0)}<\infty$ for every $p>\sqrt2$.
For $j>\sqrt2$ define
\[
 \nu_{j,s}^Y(dx)
   =s^{3j/(2\sqrt2)}e^{(j-\sqrt2)^2s/2}
       e^{j h_s^\star(x)-j^2s/2+jY_s(x)}\,dx .
\]
Use the vague topology on locally finite measures and stable
convergence relative to $\sigma(h^\star)$.
\begin{proposition}\label{prop:weak-decorated-chaos}
There is a random measure $\nu_j^Y$ on an extension of the probability
space such that
\[
 \nu_{j,s}^Y\xrightarrow[s\to\infty]{\rm st}\nu_j^Y.
\]
For some $c_{j,Y}\in(0,\infty)$ and every
$0\le f\in C_c(\mathbb R)$,
\[
 \E\!\left[e^{-\nu_j^Y(f)}\mid\sigma(h^\star)\right]
   =\exp\!\left\{-c_{j,Y}
              \int_{\mathbb R}f^{\sqrt2/j}\,d\nu_{\sqrt2}^\star
         \right\}.
\]
\end{proposition}

To pass from a star field to the GFF, we use
\cite[Theorem~A]{JSWdecomp}. Let $U$ be a domain in $\mathbb R^d$,
and let $G_1,G_2$ be centered Gaussian random
elements of $H^s_{\mathrm{loc}}(U)$, for some $s\in\mathbb R$, with
locally integrable covariance kernels $C_1,C_2$. Suppose
$C_1-C_2\in H^{d+\epsilon}_{\mathrm{loc}}(U\times U)$ for some
$\epsilon>0$.

\begin{proposition}\label{prop:weak-gaussian-coupling}
On each $U'\Subset U$, copies of $G_1,G_2$ can be
coupled with a Gaussian field $\Delta G$ whose sample paths are almost
surely H\"older continuous, so that
\[
                  G_1=G_2+\Delta G\quad\hbox{on }U'.
\]
\end{proposition}

Fix $1/\sqrt2<\gamma<\sqrt2$ and retain $q=\sqrt2/\gamma$ and
$S_\delta$ from the Introduction. Use the kernels $K_\delta,k_0$ and
the residual density $Z_\delta^\perp$ defined above. For
$f\in C(\T)$ put
\[
 Q_{\delta,t}^\perp(f)
 =\frac1{\delta S_\delta^2}\int_\T f(\theta)
       \int_{|u|\le\pi/\delta} k_0(u)
       Z_\delta^\perp(t,\theta)Z_\delta^\perp(t,\theta+\delta u)
                          \,du\,d\theta .
\]
Fix distinct deterministic $t_1,\ldots,t_m\in K_1$.
Use the weak topology of finite measures on $\T$ and stable
convergence relative to $\sigma(k)$.

\begin{lemma}\label{lem:weak-fused-variance}
There are random measures $Q_{t_1}^\perp,\ldots,Q_{t_m}^\perp$ on
an extension of the probability space such that
\[
 (Q_{\delta,t_i}^\perp)_{i=1}^m
       \xrightarrow{\rm st}(Q_{t_i}^\perp)_{i=1}^m.
\]
The limits are conditionally independent given $\sigma(k)$.
For some $c_\gamma\in(0,\infty)$ and every $0\le f\in C(\T)$,
\begin{equation}\label{eq:weak-fused-laplace}
 \E\!\left[e^{-Q_t^\perp(f)}\mid\sigma(k)\right]
 =\exp\!\left\{-c_\gamma\int_\T
      f(\theta)^{q/2}
      e^{(1-\gamma/\sqrt2)(t-\sin^2\theta)}
                         \nu_{\sqrt2,t}^\perp(d\theta)\right\}.
\end{equation}
\end{lemma}

\begin{proof}
Write $L=\log(1/\delta)$. Since
\[
 \delta^{-1-\gamma^2}S_\delta^{-2}
       =e^{(2\gamma-\sqrt2)^2L/2}L^{3\gamma/\sqrt2},
\]
Lemma~\ref{lem:turn-chaos-mass} and bounded covariance comparison
after deleting $D_1$ give, for $0<p<q/2$,
\begin{equation}\label{eq:weak-fused-mass}
 \sup_{\substack{0<\delta<\delta_0\\t\in K_1}}\E\!\left[\left(
      \delta^{-1-\gamma^2}S_\delta^{-2}
                   \nu_{2\gamma,t,\delta}^\perp(\T)\right)^p\right]<\infty.
\end{equation}
The inequality $2ab\le a^2+b^2$, the bound
$k_0(u)\le c(1+|u|)^{-2}$ and
$\Var k_\delta(t,\theta)=L+O(1)$ imply
\begin{equation}\label{eq:weak-fused-tail}
 \frac1{\delta S_\delta^2}\int_\T\int_{|u|>U}
       k_0(u)Z_\delta^\perp(t,\theta)
                     Z_\delta^\perp(t,\theta+\delta u)\,du\,d\theta
 \le\frac{c}{1+U}\,
      \delta^{-1-\gamma^2}S_\delta^{-2}
                         \nu_{2\gamma,t,\delta}^\perp(\T).
\end{equation}
The $u$ integrals remain restricted to $|u|\le\pi/\delta$.
By~\eqref{eq:weak-fused-mass}, the tail is $o_\Pp(1)$ as $U\uparrow\infty$,
uniformly in $\delta,t$. On a line, the same bound holds after enlarging
the support of the compact test by one.

Let $K_\star$ be the normalized autocorrelation of a nonnegative
smooth radial function supported in $B(0,1/6)\subset\mathbb R^2$.
Choose a centered Gaussian planar star field $h^\star$ with covariance
\[
 \E[h^\star(x)h^\star(y)]
       =\int_0^\infty K_\star(e^s(x-y))\,ds,
                   \qquad x,y\in\mathbb R^2.
\]
Its restriction to a line satisfies
Proposition~\ref{prop:weak-decorated-chaos} with $k_\star(x)=K_\star(0,x)$.
Let $h_s^\star$ contain the scales up to $s$, and let
$\nu_{\sqrt2,t}^\star$ be the critical
measure on the line with first coordinate $t$. Define
$Z_\delta^\star,Q_{\delta,t}^\star$ using the same smoothing, with
$\T$ replaced by $\mathbb R$ and $|u|\le\delta^{-1}$.
By stationarity, take $t=0$.

For bounded $u$, put
\[
 \bar h_{\delta,u}^\star(x)
   =\tfrac12\bigl(h_\delta^\star(0,x)
                       +h_\delta^\star(0,x+\delta u)\bigr),
 \qquad
 :e^{2\gamma \bar h_{\delta,u}^\star}:
   =e^{2\gamma \bar h_{\delta,u}^\star-2\gamma^2\Var \bar h_{\delta,u}^\star}.
\]
The part of $Q_{\delta,0}^\star(f)$ with $|u|\le U$ is
\begin{equation}\label{eq:weak-fused-wick}
 \delta^{-1-\gamma^2}S_\delta^{-2}
 \int_{\mathbb R}f(x)\int_{-U}^{U}
             H_\delta(u):e^{2\gamma \bar h_{\delta,u}^\star(x)}:\,du\,dx,
\end{equation}
where
\[
 H_\delta(u)=k_0(u)
   e^{\gamma^2(\operatorname{Cov}(h_\delta^\star(0,0),
                                      h_\delta^\star(0,\delta u))-L)}.
\]
If $a_\star$ is the diagonal regular part of the star covariance,
rescaling gives
\[
 H_\delta(u)\longrightarrow
 H(u):=k_0(u)e^{\gamma^2(G(0,u)+a_\star)}
              \quad\hbox{uniformly on }[-U,U].
\]
Positivity of $H$ and~\eqref{eq:weak-fused-mass} allow this replacement
inside~\eqref{eq:weak-fused-wick} with error $o_\Pp(1)$.

Fix $b>0$, set $s=L-b$, and split $h^\star$ at scale $s$.
Write $(h^\star-h_s^\star)_\delta$ for the smoothed fine field and put
\[
 W_{s,u}(x)=\tfrac12\bigl[(h^\star-h_s^\star)_\delta(0,x)
                 +(h^\star-h_s^\star)_\delta(0,x+\delta u)\bigr].
\]
Replacing the coarse part by $h_s^\star(0,x)$ gives
\begin{equation}\label{eq:weak-fused-covariance-error}
 \begin{aligned}
 &\sup_{\substack{x,y\in\mathbb R\\|u|,|v|\le U}}
 \bigl|\operatorname{Cov}(\bar h_{\delta,u}^\star(x),
                          \bar h_{\delta,v}^\star(y))\\
 &\qquad-\operatorname{Cov}(h_s^\star(0,x)+W_{s,u}(x),
                            h_s^\star(0,y)+W_{s,v}(y))\bigr|\\
 &\quad\le c(1+U)\delta\int_0^s e^r\|\nabla K_\star\|_\infty\,dr
       \le c(1+U)e^{-b}.
 \end{aligned}
\end{equation}
For centered Gaussian fields $G_1,G_2$ whose covariance kernels differ
by at most $\epsilon>0$, Kahane's inequality,
after adding a scalar Gaussian of variance $\epsilon$ on either side, gives
\begin{equation}\label{eq:weak-fused-laplace-comparison}
 \left|\E e^{-\int:e^{jG_1}:d\sigma}
             -\E e^{-\int:e^{jG_2}:d\sigma}\right|
                    \le c_j(\sqrt\epsilon+\epsilon)
\end{equation}
for $j>0$ and every positive deterministic finite measure $\sigma$, since
\[
 \sup_{y\ge0,z\in\mathbb R}|\partial_z e^{-e^zy}|\le e^{-1}.
\]
Apply this bound on the product space of $(x,u)$ with the measure
in~\eqref{eq:weak-fused-wick}.

The fine family has law $(W_{b,u}(e^s x))_{x,u}$ for a stationary
family $W_{b,u}$. Define
\[
 Y_b(x)=\frac1{2\gamma}\log\int_{-U}^{U}
       H(u)e^{2\gamma W_{b,u}(x)
                      -2\gamma^2\Var W_{b,u}(x)}\,du .
\]
The field $Y_b$ is continuous and independent of the coarse scales. For
large $b$, $|u|,|v|\le U$ and $|x-y|>1$,
\[
 \begin{gathered}
 1/3+2e^{-b}(U+c)<1,\qquad
 \operatorname{Cov}(W_{b,u}(x),W_{b,v}(y))=0,\\
 \E e^{pY_b(0)}
 =\E\left(\int_{-U}^{U}H(u)
         e^{2\gamma W_{b,u}(0)-2\gamma^2\Var W_{b,u}(0)}\,du
          \right)^{p/(2\gamma)}<\infty\qquad(p>0).
 \end{gathered}
\]
Thus Proposition~\ref{prop:weak-decorated-chaos} applies with $j=2\gamma$.
The normalization changes by
\[
 \frac{L^{3\gamma/\sqrt2}e^{(2\gamma-\sqrt2)^2L/2}}
      {s^{3\gamma/\sqrt2}e^{(2\gamma-\sqrt2)^2s/2}}
             \longrightarrow e^{(2\gamma-\sqrt2)^2b/2}.
\]
Consequently the comparator has limiting Laplace functional
\[
 \E\exp\!\left\{-c_{U,b}\int
                 f^{q/2}\,d\nu_{\sqrt2,0}^\star\right\},
                         \qquad 0<c_{U,b}<\infty.
\]

Choose $U_n,b_n\to\infty$ with $(1+U_n)e^{-b_n}\to0$.
Equations~\eqref{eq:weak-fused-tail} and
\eqref{eq:weak-fused-laplace-comparison} give, for each
$f\in C_c(\mathbb R)$ with $f\ge0$,
\begin{equation}\label{eq:weak-fused-constant-limit}
 \lim_{n\to\infty}\limsup_{\delta\downarrow0}
 \left|\E e^{-Q_{\delta,0}^\star(f)}
  -\E e^{-c_{U_n,b_n}\nu_{\sqrt2,0}^\star(f^{q/2})}\right|=0.
\end{equation}
For $f$ positive on a nondegenerate compact interval $E$, put
\[
 \widehat h_\delta^\star(x)=\tfrac12\int_{-1}^1\bar h_{\delta,u}^\star(x)\,du .
\]
Jensen's inequality in~\eqref{eq:weak-fused-wick} gives
\[
 Q_{\delta,0}^\star(f)\ge
 c\delta^{-1-\gamma^2}S_\delta^{-2}
       \int_E :e^{2\gamma\widehat h_\delta^\star(x)}:\,dx.
\]
Indeed, the increment variances and covariance error satisfy
\[
 \sup_{|u|\le1}\Var(\bar h_{\delta,u}^\star-\widehat h_\delta^\star)
       \le c,\qquad
 \sup_{x,y}|\operatorname{Cov}(\widehat h_\delta^\star(x),
             \widehat h_\delta^\star(y))
       -\operatorname{Cov}(h_L^\star(0,x),h_L^\star(0,y))|\le c.
\]
Kahane's inequality gives a positive lognormal $\Lambda$, independent
of $h^\star$, such that, for $v>0$,
\[
 \E e^{-vQ_{\delta,0}^\star(f)}
 \le\E\exp\!\left\{-cv\Lambda\,
    \delta^{-1-\gamma^2}S_\delta^{-2}
          \int_E :e^{2\gamma h_L^\star(0,x)}:\,dx\right\}.
\]
By Proposition~\ref{prop:weak-decorated-chaos} with $Y=0$, the normalized
integral converges to a strictly positive random variable. Therefore
\[
 \lim_{y\downarrow0}\limsup_{\delta\downarrow0}
       \Pp\{Q_{\delta,0}^\star(f)<y\}
 \le\lim_{v\uparrow\infty}\limsup_{\delta\downarrow0}
                  \E e^{-vQ_{\delta,0}^\star(f)}=0.
\]
Put $\Psi_f(c)=\E e^{-c\nu_{\sqrt2,0}^\star(f^{q/2})}$.
This is continuous and strictly decreasing from one to zero.
Tightness, the preceding bound and~\eqref{eq:weak-fused-constant-limit} give
\[
 \begin{gathered}
 0<\liminf_n c_{U_n,b_n}\le\limsup_n c_{U_n,b_n}<\infty,\\
 \lim_{n,m\to\infty}|\Psi_f(c_{U_n,b_n})-\Psi_f(c_{U_m,b_m})|=0,
 \qquad c_{U_n,b_n}\longrightarrow c_\star\in(0,\infty).
 \end{gathered}
\]
The limit $c_\star$ is independent of the compact test $f$.

For $P=\langle h^\star,\phi\rangle$ with
$\phi\in C_c^\infty(\mathbb R^2)$, put
$c_P(x)=\operatorname{Cov}(P,h^\star(0,x))$.
The smoothed covariances converge locally uniformly to $c_P$.
Gaussian tilting and $(e^{2\gamma c_P})^{q/2}=e^{\sqrt2c_P}$ give
\begin{align*}
 \E\left[e^{P-\Var(P)/2}e^{-Q_{\delta,0}^\star(f)}\right]
 &\longrightarrow
 \E\exp\left\{-c_\star\nu_{\sqrt2,0}^\star
                   (f^{q/2}e^{\sqrt2c_P})\right\}\\
 &=\E\left[e^{P-\Var(P)/2}
          e^{-c_\star\nu_{\sqrt2,0}^\star(f^{q/2})}\right].
\end{align*}
Totality of Gaussian exponentials proves stable convergence relative
to the planar star field.

For $m\ge2$, choose $e^{-s_0}<\frac13\min_{i\ne j}|t_i-t_j|$.
The fine fields near the lines are conditionally independent given
$\mathcal F_{s_0}^\star$. For fixed $s_0$ and $\delta'=e^{s_0}\delta$,
\[
 \frac{S_{\delta'}^2}{S_\delta^2}
 =e^{-2a_\gamma s_0}\left(1-\frac{s_0}{L}\right)^{-2b_\gamma}
 \longrightarrow e^{-2a_\gamma s_0}.
\]
Up to a factor tending uniformly to one, the multiplier and its $q/2$ power are
\[
 e^{-2a_\gamma s_0}e^{2\gamma h_{s_0}^\star-\gamma^2s_0},
 \qquad
 \left(e^{-2a_\gamma s_0}e^{2\gamma h_{s_0}^\star-\gamma^2s_0}\right)^{q/2}
       =e^{\sqrt2h_{s_0}^\star-2s_0}.
\]
The last factor is the critical density with its line Jacobian. For
$V\in L^\infty(\mathcal F_{s_0}^\star)$ and $0\le f_i\in C_c(\mathbb R)$,
conditional independence and the one-line limit give
\[
 \E\!\left[V\exp\!\left\{-\sum_iQ_{\delta,t_i}^\star(f_i)\right\}\right]
 \longrightarrow
 \E\!\left[V\exp\!\left\{-c_\star\sum_i
                \nu_{\sqrt2,t_i}^\star(f_i^{q/2})\right\}\right].
\]
Conditional approximation as $s_0\uparrow\infty$ proves joint stable
convergence.

On a cut cylinder, both fields belong almost surely to
$H^{-\epsilon}_{\mathrm{loc}}$ for every $\epsilon>0$
by their logarithmic covariance~\cite[Section~2.1]{JSWdecomp}.
Their covariance difference is smooth because
\[
 \log\frac{|e^{-t+i\theta}-e^{-s+i\phi}|}
                    {|(t,\theta)-(s,\phi)|}
\]
extends smoothly across the diagonal and the star covariance has a
smooth regular part. Proposition~\ref{prop:weak-gaussian-coupling}
gives a H\"older continuous Gaussian field $\Delta h$ with
$h=h^\star+\Delta h$ on compact subcharts. Extend the coupling to the
full field by its conditional law given the chart restriction, and put
\[
 \Delta k=\Delta h-D_1(t)\sin\theta,\qquad
 k=h^\star+\Delta k,\qquad
 d(t,\theta)=t-\sin^2\theta-a_\star.
\]
Then $d$ is the diagonal covariance difference, and uniformly on
compact subcharts,
\begin{align*}
 Z_\delta^\perp
   &=Z_\delta^\star
      \exp\{\gamma\Delta k-\tfrac12\gamma^2d+o_\Pp(1)\},\\
 \nu_{\sqrt2,t}^\perp(d\theta)
   &=e^{\sqrt2\Delta k(t,\theta)-d(t,\theta)}
                                  \nu_{\sqrt2,t}^\star(d\theta).
\end{align*}
The critical comparison above gives the second equality. The fused
multiplier satisfies
\[
 e^{q\gamma\Delta k-q\gamma^2d/2}\nu_{\sqrt2,t}^\star
     =e^{(1-\gamma/\sqrt2)d}\nu_{\sqrt2,t}^\perp.
\]
For a bounded random variable $V$ on the coupling space and
nonnegative deterministic compact tests $f_1,\ldots,f_m$, measurability
with respect to $h^\star$ gives
\[
 \begin{aligned}
 \E\left[V e^{-\sum_iQ_{\delta,t_i}^\star(f_i)}\right]
 &=\E\left[\E(V\mid h^\star)e^{-\sum_iQ_{\delta,t_i}^\star(f_i)}\right]\\
 &\longrightarrow
 \E\left[V e^{-c_\star\sum_i\nu_{\sqrt2,t_i}^\star(f_i^{q/2})}\right].
 \end{aligned}
\]
Put $g_i=f_i e^{2\gamma\Delta k(t_i,\cdot)-\gamma^2d(t_i,\cdot)}$.
Choose nonnegative $C_c(\mathbb R)$-valued simple random variables
$g_{i,n}$, supported in a common compact interval $E$, with
$\max_i\|g_i-g_{i,n}\|_\infty\xrightarrow{\Pp}0$.
The preceding limit applies on each event of the simple functions, and
\[
 \sum_i|Q_{\delta,t_i}^\star(g_i)-Q_{\delta,t_i}^\star(g_{i,n})|
 \le\max_i\|g_i-g_{i,n}\|_\infty
                       \sum_iQ_{\delta,t_i}^\star(E).
\]
Tightness removes this error as $n\to\infty$ and gives
\eqref{eq:weak-fused-laplace} on the chart, with
$c_\gamma=c_\star e^{-(1-\gamma/\sqrt2)a_\star}$.

For the angular seam, put
$R_{\delta,t}=\delta^{-1-\gamma^2}S_\delta^{-2}\nu_{2\gamma,t,\delta}$.
Rotation invariance gives, for every arc $E$ and $A>0$,
\[
 \E[R_{\delta,t}(E)\mathbf1_{\{R_{\delta,t}(\T)\le A\}}]
 =\frac{|E|}{2\pi}
    \E[R_{\delta,t}(\T)\mathbf1_{\{R_{\delta,t}(\T)\le A\}}]
 \le\frac{A|E|}{2\pi}.
\]
Let $E^{U\delta}$ be the $U\delta$-neighbourhood of $E$ in $\T$.
The inequality $2ab\le a^2+b^2$ gives
\[
 Q_{\delta,t}^\perp(E)
 \le ce^{2\gamma|D_{1,\delta}(t)|+c}
       \left(R_{\delta,t}(E^{U\delta})
                      +\frac{R_{\delta,t}(\T)}{1+U}\right).
\]
For $x,A>0$, truncation and the preceding rotation identity give
\[
 \begin{aligned}
 \Pp\{Q_{\delta,t}^\perp(E)>x\}
 &\le\Pp\{R_{\delta,t}(\T)>A\}
       +\Pp\{|D_{1,\delta}(t)|>A\}\\
 &\quad+cx^{-1}Ae^{2\gamma A+c}
          \left(|E|+2U\delta+\frac1{1+U}\right).
 \end{aligned}
\]
Letting $\delta\downarrow0$, $|E|\downarrow0$, $U\uparrow\infty$ and
$A\uparrow\infty$, in this order, yields
\[
 \lim_{|E|\downarrow0}\limsup_{\delta\downarrow0}
               \Pp\{Q_{\delta,t}^\perp(E)>x\}=0.
\]
The critical measure has no atoms, so the chart limits extend to $\T$.
\end{proof}

\begin{proof}[Proof of Lemma~\ref{lem:weak-derivative} for $1/\sqrt2<\gamma<\sqrt2$]
For a smooth real angular weight $b$,
\eqref{eq:weak-derivative-kernel}, \eqref{eq:weak-fused-mass} and
\eqref{eq:weak-fused-tail} give
\begin{equation}\label{eq:weak-fused-variance-replacement}
 \frac1{S_\delta^2}\iint_{\T^2} b(\theta)b(\phi)
     K_\delta(\phi-\theta)Z_\delta^\perp(t,\theta)
                            Z_\delta^\perp(t,\phi)\,d\theta\,d\phi
              -Q_{\delta,t}^\perp(b^2)\xrightarrow{\Pp}0.
\end{equation}
On $|\phi-\theta|\le U\delta$, the error is
$o(1)\delta^{-1-\gamma^2}S_\delta^{-2}\nu_{2\gamma,t,\delta}^\perp(\T)$;
the complement is bounded by~\eqref{eq:weak-fused-tail}.
Polarization gives the corresponding covariance limits.

By~\eqref{eq:weak-derivative-regression} and
Lemma~\ref{lem:weak-fused-variance}, the limiting derivative is
centered Gaussian conditional on $Q_t^\perp$ and $k$, with variance
$Q_t^\perp(b^2)$; innovations at
distinct times are conditionally independent. Integrating out
$Q_t^\perp$ in~\eqref{eq:weak-fused-laplace} gives its conditional
characteristic function
\[
 \exp\!\left\{-2^{-q/2}c_\gamma|u|^q
       \int_\T |b(\theta)|^q
       e^{(1-\gamma/\sqrt2)(t-\sin^2\theta)}
                         \nu_{\sqrt2,t}^\perp(d\theta)\right\}.
\]
Let $\Gamma$ denote Euler's gamma function. For $v>0$ and a positive
random variable $T$,
\[
 \E e^{-sT}=e^{-vs^{q/2}}\ (s\ge0)
 \quad\Longrightarrow\quad
 \E T^{1/2}=v^{1/q}\frac{\Gamma(1-1/q)}{\sqrt\pi}.
\]
The conditional mean absolute derivative is
\begin{equation}\label{eq:weak-glass-absolute-mean}
 \frac{\sqrt2}{\pi}\Gamma(1-1/q)c_\gamma^{1/q}
 \left(\int_\T |b(\theta)|^q
       e^{(1-\gamma/\sqrt2)(t-\sin^2\theta)}
                      \nu_{\sqrt2,t}^\perp(d\theta)\right)^{1/q}.
\end{equation}
For $b=b_z$ from Section~\ref{app:weak-derivative-low}, the identities
$q\gamma=\sqrt2$ and $q\gamma^2/2+1-\gamma/\sqrt2=1$ reduce
\eqref{eq:weak-glass-absolute-mean} to $W_\gamma^\perp(t,z)$, with
\[
 k_\gamma=\frac{\sqrt2}{\pi}\Gamma(1-1/q)c_\gamma^{1/q}.
\]

For $1<p<q$, conditional Gaussian moments,
\eqref{eq:weak-fused-mass} and~\eqref{eq:weak-derivative-zero-mode} give
\[
 \sup_{\substack{0<\delta<\delta_0\\t\in K_1}}\E\left|
     S_\delta^{-1}\int_\T b(\theta)Z_\delta^\perp(t,\theta)
                            \partial_t k_\delta(t,\theta)\,d\theta
                        \right|^p\le c_p\|b\|_\infty^p.
\]
Applied to $b_{\delta,z}$ and its first two $z$ derivatives, this gives
\eqref{eq:weak-derivative-moment} and parameter tightness by the same
Sobolev embedding; homogeneity removes the weight approximation.
The same computation for the full field $h$ and uniform integrability give
\[
 \frac{S_\delta^{-1}\E|J_\delta'(t)|}{\E V_\gamma(t)}
       \longrightarrow k_\gamma,
 \qquad t\in K_1.
\]
\end{proof}

\subsection{Crossing windows}\label{app:weak-crossings}

\begin{proof}[Proof of Lemma~\ref{lem:weak-crossings}]
Fix $B=[u,v]\subset K$, $u<v$, and reduce $\delta_0$ so that
$q_\delta,v_\delta\ge1/2$.
For $M>0$, choose smooth nondecreasing $b_M$ such that
\[
 \begin{gathered}
 b_M(x)=x\quad(|x|\le M+1),\qquad
 b_M'(x)=0\quad(|x|\ge M+2),\\
 |b_M(x)|>M+1\quad(|x|>M+1),\qquad
 \sup_M(\|b_M'\|_\infty+\|b_M''\|_\infty)<\infty,
 \end{gathered}
\]
and put $A_\delta^M=b_M(A_\delta)$, $A^M=b_M(A)$.
Subscripts $t,z$ denote partial derivatives. At $z=A_\delta(t)$,
implicit differentiation gives
\begin{equation}\label{eq:weak-threshold-derivatives}
 \begin{aligned}
 A_\delta'&=-\frac{F_{\delta,t}}{F_{\delta,z}},\\
 A_\delta''&=-\frac{F_{\delta,tt}
       +2F_{\delta,tz}A_\delta'
       +F_{\delta,zz}(A_\delta')^2}{F_{\delta,z}}.
 \end{aligned}
\end{equation}
Since $|F_{\delta,zz}|\le\gamma F_{\delta,z}$ and
$(A_\delta^M)''=b_M''(A_\delta)(A_\delta')^2
+b_M'(A_\delta)A_\delta''$, the inverse floor gives
\[
 \begin{aligned}
 |(A_\delta^M)'(t)|
 &\le c_Mm_{t,\delta}^{-1}
                    \sup_{|z|\le M+2}|F_{\delta,t}(t,z)|,\\
 |(A_\delta^M)''(t)|
 &\le c_M\sup_{|z|\le M+2}\left(
       \frac{|F_{\delta,tt}|}{m_{t,\delta}}
       +\frac{|F_{\delta,t}|^2+|F_{\delta,t}F_{\delta,tz}|}
                    {m_{t,\delta}^2}\right)(t,z).
 \end{aligned}
\]
H\"older's inequality, \eqref{eq:weak-derivative-polynomial} and
Lemma~\ref{lem:weak-derivative} give $1<p<q$ and $N_M>0$ with
\begin{equation}\label{eq:weak-saturated-bounds}
 \begin{aligned}
 \sup_{\substack{0<\delta<\delta_0\\t\in B}}
       \E|S_\delta^{-1}(A_\delta^M)'(t)|^p&\le c_M,\\
 \sup_{t\in B}\E|(A_\delta^M)''(t)|&\le c_M\delta^{-N_M}.
 \end{aligned}
\end{equation}
Fix $t\in B$ and an integer $n\ge1$. Proposition~\ref{prop:pre-subcritical}
and the weights in~\eqref{eq:weak-level-regularized}--\eqref{eq:weak-level-limit}
give
\[
 \|F_\delta(t,\cdot)-F(t,\cdot)\|_{C^1([-n,n])}
                    \xrightarrow{\Pp}0.
\]
By~\eqref{eq:weak-inverse-floor}, on $\{|A(t)|\le n\}$,
\[
 |A_\delta(t)-A(t)|
 \le m_{t,\delta}^{-1}\sup_{|z|\le n}|F_\delta(t,z)-F(t,z)|.
\]
The uniform inverse moments imply, for every $\varepsilon>0$,
\[
 \limsup_{\delta\downarrow0}\Pp\{|A_\delta(t)-A(t)|>\varepsilon\}
 \le\Pp\{|A(t)|>n\}\xrightarrow[n\to\infty]{}0.
\]
Equation~\eqref{eq:weak-threshold-derivatives},
Lemma~\ref{lem:weak-derivative} and the compact support of $b_M'$ now give,
jointly at distinct times,
\[
 S_\delta^{-1}(A_\delta^M)'(t)
 \xrightarrow{\rm st}-\frac{b_M'(A(t))}{j(t)}\Xi_t(A(t)).
\]
The limiting expression is zero where $b_M'(A(t))=0$.

Choose $N>N_M+2$ and put $\Delta=\delta^N$, $l=\Delta S_\delta$.
Conditional expectations below use the marginal laws in
Lemma~\ref{lem:weak-derivative}, whose scales are jointly measurable in $(t,z)$.
For $R>0$, define
\[
 \begin{aligned}
 T_{\delta,R}(t)
   &=\max\{-R,\min(R,S_\delta^{-1}(A_\delta^M)'(t))\},\\
 W_{M,R}(t)
   &=\E\left[\min\left\{R,
        \frac{|b_M'(A(t))\Xi_t(A(t))|}{j(t)}\right\}
                                  \middle|\,\sigma(k)\right],\\
 W_M(t)&=\frac{|b_M'(A(t))|}{j(t)}
                         W_\gamma^\perp(t,A(t)),\\
 H_{\delta,R}(t)
   &=\mathbf1_{\{(D_{1,\delta}(t)-A_\delta^M(t))
       (D_{1,\delta}(t)-A_\delta^M(t)-lT_{\delta,R}(t))<0\}},\\
 C_{\delta,R}&=l^{-1}\int_u^{v-\Delta}H_{\delta,R}(t)\,dt.
 \end{aligned}
\]
The conditional density argument of Lemma~\ref{lem:weak-local-time}
defines $\ell_{D_1-A^M}^0$. Put
\[
 L_{M,R}=\int_B W_{M,R}\,d\ell_{D_1-A^M}^0,\qquad
 L_{M,R,b}=\int_B W_{M,R}(t)\kappa_b(D_1(t)-A^M(t))\,dt.
\]
Let $p^{\rm OU}_{\delta;s,t}$ be the density of
$(D_{1,\delta}(s),D_{1,\delta}(t))$. For fixed $s\ne t$,
\[
 \begin{aligned}
 &l^{-2}\E[H_{\delta,R}(s)H_{\delta,R}(t)\mid\sigma(k)]\\
 &=|T_{\delta,R}(s)T_{\delta,R}(t)|
   \int_{[0,1]^2}p^{\rm OU}_{\delta;s,t}
     \bigl(A_\delta^M(s)+lxT_{\delta,R}(s),
           A_\delta^M(t)+lyT_{\delta,R}(t)\bigr)\,dx\,dy\\
 &=p^{\rm OU}_{s,t}(A^M(s),A^M(t))
          |T_{\delta,R}(s)T_{\delta,R}(t)|+o_{L^1}(1).
 \end{aligned}
\]
Equation~\eqref{eq:profile-position-density}, for the first sine mode, gives
\[
 l^{-2}\E[H_{\delta,R}(s)H_{\delta,R}(t)\mid\sigma(k)]
 \le c_R
 \begin{cases}
  \min\{l^{-1},\sqrt\delta/|t-s|\},&0<|t-s|<\delta,\\
  |t-s|^{-1/2},&|t-s|\ge\delta.
 \end{cases}
\]
Since
\[
 \int_0^\delta\min\{l^{-1},\sqrt\delta/r\}\,dr
 \le c\sqrt\delta\bigl(1+|\log\delta|\bigr)\longrightarrow0,
\]
two-time stable convergence and dominated convergence yield
\begin{align*}
 \E C_{\delta,R}^2
 &\longrightarrow\int_{B^2}\E\!\left[
 p^{\rm OU}_{s,t}(A^M(s),A^M(t))W_{M,R}(s)W_{M,R}(t)\right]ds\,dt\\
 &=\E L_{M,R}^2.
\end{align*}
For fixed $b>0$, one-time stable convergence gives
\[
 \begin{aligned}
 \E[C_{\delta,R}L_{M,R,b}]
 &\longrightarrow\int_{B^2}\E\!\left[
 W_{M,R}(s)W_{M,R}(t)
 \int_\mathbb R\kappa_b(y-A^M(s))
       p^{\rm OU}_{s,t}(y,A^M(t))\,dy\right]ds\,dt\\
 &=\E[L_{M,R}L_{M,R,b}],
 \qquad
 \|L_{M,R,b}-L_{M,R}\|_2\xrightarrow[b\downarrow0]{}0.
 \end{aligned}
\]
The first limit is dominated by $c_R/b$; the second follows from the
two-point density bound in Lemma~\ref{lem:weak-local-time}.
Thus
\begin{align}
 \limsup_{\delta\downarrow0}
   |\E[C_{\delta,R}L_{M,R}]-\E L_{M,R}^2|
 &\le c_R\|L_{M,R,b}-L_{M,R}\|_2
       \xrightarrow[b\downarrow0]{}0,\notag\\
 \E|C_{\delta,R}-L_{M,R}|^2&\longrightarrow0.
 \label{eq:weak-window-limit}
\end{align}

Let $n_\delta^M$ count the zeros of
$X_\delta=D_{1,\delta}-A_\delta^M$ in $B$, and put
\[
 C_\delta=\Delta^{-1}\int_u^{v-\Delta}
          \mathbf1_{\{X_\delta(t)X_\delta(t+\Delta)<0\}}\,dt.
\]
A Cameron--Martin projection of $D_1$ along a radial function equal to
one on the collar gives
$D_{1,\delta}=q_\delta\xi+D_{1,\delta}^0$, with $\xi$ independent of
$(D_{1,\delta}^0,k)$ and of bounded Gaussian density.
Lemma~\ref{lem:linear-count-comparison}, averaged over the grid origin, gives
\begin{equation}\label{eq:weak-window-grid}
 \begin{aligned}
 \E|S_\delta^{-1}n_\delta^M-S_\delta^{-1}C_\delta|
 &\le cS_\delta^{-1}\Delta
       \int_B\E\bigl(|(A_\delta^M)''|+|(D_{1,\delta}^0)''|\bigr)\,dt
                         +2S_\delta^{-1}\\
 &\le c_MS_\delta^{-1}\Delta
           (\delta^{-N_M}+\delta^{-3/2})+2S_\delta^{-1}
 \longrightarrow0.
 \end{aligned}
\end{equation}
The Gaussian midpoint of $D_{1,\delta}(t),D_{1,\delta}(t+\Delta)$
is independent of their increment and has bounded density. Hence
\[
 \begin{aligned}
 \E|D_{1,\delta}(t+\Delta)-D_{1,\delta}(t)|
     &\le c\Delta\delta^{-1/2},\\
 \E|A_\delta^M(t+\Delta)-A_\delta^M(t)-\Delta(A_\delta^M)'(t)|
     &\le c_M\Delta^2\delta^{-N_M},\\
 \E|S_\delta^{-1}(A_\delta^M)'(t)-T_{\delta,R}(t)|
     &\le c_MR^{1-p}.
 \end{aligned}
\]
The bounded position density therefore gives
\[
 \begin{aligned}
 \E|S_\delta^{-1}C_\delta-C_{\delta,R}|
 &\le c_MS_\delta^{-1}
             (\delta^{-1/2}+\Delta\delta^{-N_M})+c_MR^{1-p},\\
 \limsup_{\delta\downarrow0}
       \E|S_\delta^{-1}n_\delta^M-C_{\delta,R}|
 &\le c_MR^{1-p}.
 \end{aligned}
\]
Also,
\[
 \E[\ell_{D_1-A^M}^0(dt)\mid\sigma(k)]
       =\varphi(A^M(t))\,dt,\qquad
 \E\int_B(W_M-W_{M,R})\,d\ell_{D_1-A^M}^0
       \le c_MR^{1-p}.
\]
Letting $R\uparrow\infty$ in~\eqref{eq:weak-window-limit} proves
\begin{equation}\label{eq:weak-saturated-count}
 S_\delta^{-1}n_\delta^M
 \xrightarrow{L^1(\Pp)}L_M:=\int_BW_M\,d\ell_{D_1-A^M}^0.
\end{equation}

Put $T=\{t\in B:|A_\delta(t)|>M+1\}$.
For $\tau\in\{A_\delta,A_\delta^M\}$, let $n_\tau(T)$ count the zeros
of $D_{1,\delta}-\tau$ in $T$, and let $\varphi_{v_\delta}$ be the
$N(0,v_\delta)$ density. The conditional area formula gives
\[
 \E[n_\tau(T)\mid\sigma(k)]
 =\int_T\varphi_{v_\delta}(\tau(t))
       \E[|D_{1,\delta}'(t)-\tau'(t)|\mid\sigma(k)]\,dt.
\]
On the slabs $n\le|z|\le n+1$, Lemma~\ref{lem:weak-derivative}
and the inverse moments in~\eqref{eq:weak-inverse-floor} yield
\[
 \begin{aligned}
 \sup_{\delta,t}\left\|S_\delta^{-1}
       \sup_{n\le|z|\le n+1}|F_{\delta,t}(t,z)|\right\|_p
 &\le c_p e^{\gamma(n+1)},\\
 \sup_{\delta,t}\E\left[S_\delta^{-1}
       \sup_{n\le|z|\le n+1}
          \left|\frac{F_{\delta,t}}{F_{\delta,z}}(t,z)\right|\right]
 &\le ce^{\gamma(n+1)}.
 \end{aligned}
\]
The first bound uses $|\partial_z^i b_{\delta,z}|\le ce^{\gamma(n+1)}$,
$i=0,1,2$, in the derivative proof. Since
$|n_\delta(B)-n_\delta^M|\le n_{A_\delta}(T)+n_{A_\delta^M}(T)$,
\begin{equation}\label{eq:weak-saturation-tail}
 \sup_{0<\delta<\delta_0}S_\delta^{-1}
       \E|n_\delta(B)-n_\delta^M|
 \le c\sum_{n\ge\lfloor M\rfloor}e^{-c_1n^2+c_2n}
       +ce^{-c_1M^2+c_2M}=:\varepsilon_M\longrightarrow0.
\end{equation}

For bounded deterministic $\zeta:B\to\mathbb R$, conditional occupation
gives the common second-moment and mixed-moment kernel
\[
 \frac{p^{\rm OU}_{s,t}(A(s),A(t))}{j(s)j(t)}
 \le cm_s^{-1}m_t^{-1}|s-t|^{-1/2}.
\]
The integrability in Lemma~\ref{lem:weak-local-time} gives
\[
 \E\left[\left(\int_B\zeta\,d\ell_J^\lambda
       -\int_B\frac{\zeta(t)}{j(t)}\ell_{D_1-A}^0(dt)\right)^2
                  \middle|\,\sigma(k)\right]=0,
 \qquad \ell_J^\lambda=j^{-1}\ell_{D_1-A}^0.
\]
Truncation and~\eqref{eq:weak-weight-on-level} identify
$L_B=\int_BW_\gamma\,d\ell_J^\lambda$.
For integers $M,N\ge1$, equations~\eqref{eq:weak-saturated-count}
and~\eqref{eq:weak-saturation-tail} give
\[
 \E|L_M-L_N|\le\varepsilon_M+\varepsilon_N,\qquad
 L_M=L_B\quad\text{on }\{\sup_B|D_1|<M-1\}.
\]
Thus $L_M\to L_B$ almost surely and in $L^1$, and
\[
 \limsup_{\delta\downarrow0}\E|S_\delta^{-1}n_\delta(B)-L_B|
 \le\varepsilon_M+\E|L_M-L_B|\xrightarrow[M\to\infty]{}0.
\]
\end{proof}

\subsection{Signed radial derivatives}

Fix $0<\gamma<\sqrt2$, $\zeta\in C^\infty(\T)$ and $c_*>0$, and retain
$q$ from the Introduction. For $j\ge1$, define
\[
 T_{j,\delta}(t,v)=\int_0^v\zeta(\theta)
           \partial_t^jZ_\delta(t,\theta)\,d\theta,
 \qquad 0\le v\le2\pi.
\]
Take the sine direction of Lemma~\ref{lem:smooth-random-level} or the
positive-arc direction of Lemma~\ref{lem:weak-transfer}, and write
$h=\xi e+V$ as in~\eqref{eq:pre-gaussian-coordinate}. Put
$e_\delta=\psi_\delta*e$ on the collar, and let $T_{j,\delta}^z$ use
the scalar density $Z_\delta^z$ of Section~\ref{sec:weak-return}.
Take $\delta_0$ so that all radial windows lie in the enlarged collar.
Fix $\varepsilon>0$, integers $j\ge1$, $\ell\ge0$, and $M>0$.

\begin{lemma}\label{lem:weak-local-jets}
The primitives satisfy
\begin{equation}\label{eq:weak-local-jets}
 \sup_{t\in K_1}
 \left\|\sup_{\substack{|s-t|\le c_*\delta\\0\le v\le2\pi}}
                    |T_{j,\delta}(s,v)|\right\|_{L^q}
 \le c_{j,\varepsilon}\delta^{1-j-a_\gamma-\varepsilon}.
\end{equation}
The scalar families satisfy
\[
 \sup_{t\in K_1}
 \left\|\sup_{\substack{|s-t|\le c_*\delta,\ 0\le v\le2\pi\\|z|\le M}}
                |\partial_z^\ell T_{j,\delta}^z(s,v)|\right\|_{L^q}
 \le c_{j,\ell,M,\varepsilon}\delta^{1-j-a_\gamma-\varepsilon}.
\]
\end{lemma}

\begin{proof}
Put $\vartheta=q/2\le1$.
Partition an arc $E$ of length $l\ge\delta$ into $O(l/\delta)$ arcs $J$
of length at most $\delta$. For $q<2$, concave Kahane comparison
with a common Gaussian of variance $(\log(1/\delta)-c)_+$ gives
\begin{equation}\label{eq:weak-jet-mass}
 \begin{aligned}
 \E[\nu_{2\gamma,t,\delta}(E)^\vartheta]
 &\le\sum_J\E[\nu_{2\gamma,t,\delta}(J)^\vartheta]\\
 &\le c(l/\delta)\delta^{\vartheta+2\gamma^2\vartheta(1-\vartheta)}
 =cl\delta^{\vartheta-1+2\gamma^2\vartheta(1-\vartheta)}.
 \end{aligned}
\end{equation}
For $q=2$, the same bound is $\E\nu_{2\gamma,t,\delta}(E)=l$.

Let $\mathcal W$ be the isonormal process on the Gaussian Hilbert space
$\mathcal H$ of $h$. At fixed $\delta$, write
\[
 h_\delta(t,\theta)=\mathcal W(f_{t,\theta}),\qquad
 f_{t,\theta}^{(i)}=\partial_t^if_{t,\theta}.
\]
Differentiation and rescaling of~\eqref{eq:pre-covariance} give
\begin{equation}\label{eq:weak-jet-kernels}
 \begin{aligned}
 |\langle f_{t,\theta}^{(i)},f_{t,\phi}^{(m)}\rangle_{\mathcal H}|
 &\le c_{i,m}(\delta+|\theta-\phi|_\T)^{-i-m},&&i,m\ge1,\\
 |\langle f_{t,\theta},f_{t,\phi}\rangle_{\mathcal H}|
 &\le cL_\delta.
 \end{aligned}
\end{equation}
Let $D$ be Gaussian differentiation and $\mathfrak d^m$ the adjoint of $D^m$.
Denote by $\mathbb D^{m,q}(\mathcal H^{\otimes m})$ the Gaussian Sobolev
space of tensors of order $m$ with $m$ derivatives in $L^q$.
For $U\in\mathbb D^{m,q}(\mathcal H^{\otimes m})$,
\cite[Section~2.8, equation~(11)]{NualMeyer} gives
\begin{equation}\label{eq:weak-meyer}
 \|\mathfrak d^mU\|_{L^q}
 \le c_{q,m}\sum_{n=0}^m
   \big\|\|D^nU\|_{\mathcal H^{\otimes(m+n)}}\big\|_{L^q},
 \qquad q>1,\quad m\ge1.
\end{equation}
Writing $\operatorname{Sym}$ for symmetrization, define, for positive
integers $i_1+\cdots+i_m=j$,
\[
 U_{i_1,\ldots,i_m}=\int_E\zeta(\theta)Z_\delta(t,\theta)
       \operatorname{Sym}(f_{t,\theta}^{(i_1)}\otimes\cdots
                         \otimes f_{t,\theta}^{(i_m)})\,d\theta.
\]
Wick differentiation gives
\[
 \int_E\zeta(\theta)\partial_t^jZ_\delta(t,\theta)\,d\theta
 =\sum_{m=1}^j\ \sum_{\substack{i_1+\cdots+i_m=j\\i_1,\ldots,i_m\ge1}}
       \frac{j!\gamma^m}{m!i_1!\cdots i_m!}
                       \mathfrak d^mU_{i_1,\ldots,i_m}.
\]
Indeed, pairing with $e^{\mathcal W(u)-\|u\|_{\mathcal H}^2/2}$ reduces
both sides to $\partial_t^j e^{\gamma\langle f_{t,\theta},u\rangle}$
under the angular integral. These exponentials are total in $L^2$.

All tensors have finite Gaussian Sobolev norms at fixed $\delta$.
For $U=U_{i_1,\ldots,i_m}$ and $0\le n\le m$,
$D^nZ_\delta=\gamma^nZ_\delta f_{t,\theta}^{\otimes n}$ gives
\[
 \begin{aligned}
 \|D^nU\|_{\mathcal H^{\otimes(m+n)}}^2
 &\le cL_\delta^n\int_{E^2}
    \frac{Z_\delta(t,\theta)Z_\delta(t,\phi)}
         {(\delta+|\theta-\phi|_\T)^{2j}}\,d\theta\,d\phi\\
 &\le cL_\delta^n\delta^{1-2j}\int_EZ_\delta(t,\theta)^2\,d\theta\\
 &\le cL_\delta^n\delta^{1-2j-\gamma^2}
                         \nu_{2\gamma,t,\delta}(E).
 \end{aligned}
\]
Equations~\eqref{eq:weak-jet-mass} and~\eqref{eq:weak-meyer} imply
\begin{equation}\label{eq:weak-jet-interval}
 \left\|\int_E\zeta(\theta)\partial_t^jZ_\delta(t,\theta)\,d\theta
        \right\|_{L^q}
 \le c_jL_\delta^{c_j}l^{1/q}\delta^{1-j-a_\gamma},
\end{equation}
since
\[
 \frac{1-2j-\gamma^2}{2}
 +\frac{\vartheta-1+2\gamma^2\vartheta(1-\vartheta)}q
 =1-j-\left(\frac1q+\frac{\gamma^2(q-1)}2\right)=1-j-a_\gamma.
\]
The fundamental theorem and~\eqref{eq:weak-jet-interval} at orders $j,j+1$ give
\[
 \begin{aligned}
 &\left\|\sup_{|s-t|\le c_*\delta}
       \left|\int_E\zeta(\theta)\partial_s^jZ_\delta(s,\theta)\,d\theta
       \right|\right\|_{L^q}\\
 &\qquad\le c_jL_\delta^{c_j}l^{1/q}
       (\delta^{1-j-a_\gamma}+\delta\,\delta^{-j-a_\gamma})
 \le c_jL_\delta^{c_j}l^{1/q}\delta^{1-j-a_\gamma}.
 \end{aligned}
\]
At each dyadic scale $l\ge\delta$, taking the maximum over
$O(l^{-1})$ arcs cancels $l^{1/q}$.
For a $\delta$-square $Q$ with centre $x_Q$, differentiating the Wick
exponential and the covariance kernel gives
\[
 \begin{gathered}
 \delta^j|\partial_t^jZ_\delta|
 \le c_j Z_\delta
       \left(1+\sum_{i=1}^j|\delta^i\partial_t^ih_\delta|\right)^j,\\
 \sup_{x,y\in Q}\left|\operatorname{Cov}
   (\delta^i\partial_t^ih_\delta(x),h_\delta(y))\right|\le c_i,
       \qquad 1\le i\le j.
 \end{gathered}
\]
Gaussian tilting, \eqref{eq:linear-field-variances} and
\eqref{eq:turn-tilted-oscillation} give
\[
 \frac{\E\!\left[Z_\delta(x_Q)^q e^{q\gamma O_\delta(x_Q)}
      \left(1+\sum_{i=1}^j\sup_Q
                    |\delta^i\partial_t^ih_\delta|\right)^{jq}\right]}
      {\E Z_\delta(x_Q)^q}\le c_{j,q}.
\]
Hence
\[
 \E\sup_Q|\partial_t^jZ_\delta|^q
 \le c_j\delta^{-jq-\gamma^2q(q-1)/2}.
\]
Cover the radial window by $O(\delta^{-1})$ such squares.
The final arcs of length $O(\delta)$ satisfy
\[
 \left\|\delta\max_Q\sup_Q|\partial_t^jZ_\delta|\right\|_{L^q}
 \le c_j\delta^{1-j-1/q-\gamma^2(q-1)/2}
 =c_j\delta^{1-j-a_\gamma}.
\]
Every prefix contains at most one dyadic arc per scale and one final arc.
Therefore
\[
 \left\|\sup_{\substack{|s-t|\le c_*\delta\\0\le v\le2\pi}}
              |T_{j,\delta}(s,v)|\right\|_{L^q}
 \le c_jL_\delta^{c_j+1}\delta^{1-j-a_\gamma}
 \le c_{j,\varepsilon}\delta^{1-j-a_\gamma-\varepsilon}.
\]

For either scalar direction,
\begin{equation}\label{eq:weak-scalar-density}
 Z_\delta^z(t,\theta)=Z_\delta(t,\theta)
                           e^{\gamma(z-\xi)e_\delta(\theta)}.
\end{equation}
Put $g_{\delta,\ell,z}=(\gamma e_\delta)^\ell
e^{\gamma(z-\xi)e_\delta}$. On $|\xi|\le1$, $|z|\le M$,
\[
 \|g_{\delta,\ell,z}\|_{C^1(\T)}\le c_{\ell,M},\qquad
 \partial_z^\ell T_{j,\delta}^z(s,v)
 =g_{\delta,\ell,z}(v)T_{j,\delta}(s,v)
    -\int_0^v g_{\delta,\ell,z}'(\theta)T_{j,\delta}(s,\theta)\,d\theta.
\]
The scalar-family supremum is $\sigma(V)$-measurable. Independence of
$\xi,V$ and the preceding estimate give
\[
 \left\|\sup_{s,v,|z|\le M}|\partial_z^\ell T_{j,\delta}^z(s,v)|\right\|_q
 \le c_{\ell,M}\Pp\{|\xi|\le1\}^{-1/q}
              \left\|\sup_{s,v}|T_{j,\delta}(s,v)|\right\|_q,
\]
where $|s-t|\le c_*\delta$ and $0\le v\le2\pi$.
\end{proof}

\subsection{Comparison with the return map}\label{app:weak-transfer}

\begin{proof}[Proof of Lemma~\ref{lem:weak-transfer}]
Retain $B,M,d_0$ from Section~\ref{sec:weak-return} and take
$\varepsilon>0$ sufficiently small. Put $u_\gamma=2\gamma-\gamma^2/2$.
For $0<\gamma<2$, covering the enlarged cylinder by
$O(\delta^{-2})$ squares and using~\eqref{eq:turn-square-sup} with
$p=2/\gamma$ gives
\[
 \Pp\{\|Z_\delta\|_\infty>\delta^{-u_\gamma-\varepsilon}\}
 \le c\delta^{p(u_\gamma+\varepsilon)-2-\gamma^2p(p-1)/2}
 =c\delta^{p\varepsilon}.
\]
Together with the Gaussian maximal bounds following
\eqref{eq:linear-field-variances}, this proves
\begin{equation}\label{eq:weak-field-sup}
 \Pp\left\{\|Z_\delta\|_\infty\le\delta^{-u_\gamma-\varepsilon},\quad
       \delta^j\|\nabla^j h_\delta\|_\infty\le\delta^{-\varepsilon}
                          \ (j=1,2)\right\}\longrightarrow1.
\end{equation}

Return to $0<\gamma<\sqrt2$ and choose $1/d_0<p_0<2/\gamma^2$.
For a fixed nonempty arc $E$, Lemma~\ref{lem:pre-regularization}
and covariance comparison give, for every $r>0$,
\[
 \sup_{\delta,t,\theta}\E\left[
   \left(\int_\T Z_\delta(t,\phi)\,d\phi\right)^{p_0}
  +\left(\int_{K_1}Z_\delta(s,\theta)\,ds\right)^{p_0}
  +\left(\int_E Z_\delta(t,\phi)\,d\phi\right)^{-r}\right]<\infty.
\]
Take coordinate grids $\{t_j\},\{\theta_k\}$ of mesh
$\delta^{1+2\varepsilon}$. The union bound yields
\begin{align*}
 \Pp\left\{\max_j\int_\T Z_\delta(t_j,\theta)\,d\theta
       +\max_k\int_{K_1}Z_\delta(t,\theta_k)\,dt
                         >\delta^{-d_0}\right\}
     &\le c\delta^{p_0d_0-1-2\varepsilon},\\
 \Pp\left\{\min_j\int_E Z_\delta(t_j,\theta)\,d\theta
                         <2\delta^\varepsilon\right\}
     &\le c_r\delta^{r\varepsilon-1-2\varepsilon}.
\end{align*}
On~\eqref{eq:weak-field-sup}, neighbouring grid lines have density
ratio $\exp\{O(\delta^\varepsilon)\}$. Choose
$r>(1+2\varepsilon)/\varepsilon$ and $p_0d_0>1+2\varepsilon$ to obtain
\begin{equation}\label{eq:weak-transfer-line-bounds}
 \sup_t\int_\T Z_\delta(t,\theta)\,d\theta
 +\sup_\theta\int_{K_1}Z_\delta(t,\theta)\,dt
       \le c\delta^{-d_0},\qquad
 \inf_t\int_E Z_\delta(t,\theta)\,d\theta\ge\delta^\varepsilon
\end{equation}
with probability tending to one, simultaneously for any fixed finite
family of arcs $E$.

Use either scalar family from Lemma~\ref{lem:weak-local-jets}.
For $r=e^{-t}$, write $R^z(v)=R^z(v;r)$.
Let $\Omega_\delta$ be the event in
\eqref{eq:weak-field-sup}--\eqref{eq:weak-transfer-line-bounds}, and let
$E_{\delta,M}\in\sigma(V)$ impose these bounds uniformly for
$|z|\le M+1$, with constants depending on $M$.
By~\eqref{eq:weak-scalar-density} and independence,
\[
 \Omega_\delta\cap\{|\xi|\le1\}\subset E_{\delta,M},\qquad
 \Pp(E_{\delta,M}^c)\Pp\{|\xi|\le1\}
       \le\Pp(\Omega_\delta^c)\longrightarrow0.
\]
The radial primitive and the inverse arc bound give, on $E_{\delta,M}$,
\begin{equation}\label{eq:weak-transfer-geometry-bounds}
 \|Y_{\lambda,\theta}^z\|_\infty
       \le c_M\delta^{-1-d_0-\varepsilon},\qquad
 \inf_{t,|z|\le M+1}\partial_zF_\delta^e(t,z)
       \ge c_M\delta^\varepsilon.
\end{equation}
For the second inequality, $\sin\theta\,e_\delta(\theta)\ge0$ and
is bounded below on a fixed arc.

Stop $R^z$ when $|R^z-r|=\delta^{1+2\varepsilon}$.
The density ratio is at most two before stopping, and
\eqref{eq:turn-velocity} gives
\[
 \eta\|Y_{\lambda,\theta}^z\|_\infty=o(1),\qquad
 \operatorname{TV}(R^z)\le c_M\eta\delta^{-d_0}
                   =o(\delta^{1+2\varepsilon}).
\]
Thus every turn is completed, and uniformly in $t\in K$, $|z|\le M+1$,
\begin{equation}\label{eq:weak-transfer-path}
 \operatorname{TV}(R^z)\le c_M\eta\delta^{-d_0},\qquad
 \frac{Z_\delta^z(-\log R^z(v),v)}{Z_\delta^z(t,v)}
       =1+O_M(\eta\delta^{-1-d_0-\varepsilon}).
\end{equation}
Using
\[
 |\nabla H_\lambda^z|\le c_M\delta^{-1-\varepsilon}(1+Z_\delta^z),
 \qquad \partial_rY_{\lambda,\theta}^z=\partial_\theta H_\lambda^z,
 \qquad \eta\|H_\lambda^z\|_\infty=o(1),
\]
in~\eqref{eq:linear-exact-velocity-derivative} yields
\begin{equation}\label{eq:weak-transfer-variational}
 \sup_{t,z}\int_0^{2\pi}
       |\partial_rb_{\eta,\lambda}^z(R^z(v),v)|\,dv
       \le c_M\eta\delta^{-1-d_0-c\varepsilon}=o(1).
\end{equation}

For $\zeta\in C^\infty(\T)$, extend $T_{j,\delta}^z$ from
Lemma~\ref{lem:weak-local-jets} to $j=0$ by the same integral.
For $j=0,1$, differentiation in the physical radius $x$ gives
\[
 \begin{aligned}
 &\frac d{dv}
   [\partial_x^jT_{0,\delta}^z(-\log x,v)]_{x=R^z(v)}\\
 &\quad=\zeta(v)
   [\partial_x^jZ_\delta^z(-\log x,v)]_{x=R^z(v)}
   +(R^z)'(v)
   [\partial_x^{j+1}T_{0,\delta}^z(-\log x,v)]_{x=R^z(v)}.
 \end{aligned}
\]
Integration gives
\[
 \begin{aligned}
 &\left|\int_0^{2\pi}\zeta(v)
       [\partial_x^jZ_\delta^z(-\log x,v)]_{x=R^z(v)}\,dv
             -\partial_r^jT_{0,\delta}^z(-\log r,2\pi)\right|\\
 &\quad\le2\operatorname{TV}(R^z)
       \sup_{|x-r|\le c\delta,\,v}
               |\partial_x^{j+1}T_{0,\delta}^z(-\log x,v)|.
 \end{aligned}
\]
The identities
\[
 \partial_xT_{0,\delta}^z(-\log x,v)
       =-x^{-1}T_{1,\delta}^z(-\log x,v),\qquad
 \partial_{xx}T_{0,\delta}^z(-\log x,v)
       =x^{-2}(T_{1,\delta}^z+T_{2,\delta}^z)(-\log x,v)
\]
and Lemma~\ref{lem:weak-local-jets} yield
\[
 \sup_{t\in K}\E\left[\mathbf1_{E_{\delta,M}}
   \sup_{|z|\le M+1}\operatorname{TV}(R^z)
   \sup_{|x-r|\le c\delta,\,v}
       |\partial_x^{j+1}T_{0,\delta}^z(-\log x,v)|\right]
 \le c_M\eta\delta^{-j-a_\gamma-d_0-c\varepsilon}.
\]

Angular stationarity and the smooth scalar direction imply
\[
 \begin{aligned}
 \Var(\partial_\theta V_\delta(s,\theta))&\le c\delta^{-2},\\
 \big|\operatorname{Cov}(\partial_\theta V_\delta(s,\theta),
                 V_\delta(t,\theta)+V_\delta(s,\theta))\big|&\le c.
 \end{aligned}
\]
Gaussian tilting therefore gives
\[
 \E\sup_{|z|\le M+1}
   [Z_\delta^z(t,\theta)|\partial_\theta Z_\delta^z(s,\theta)|]
 \le c_M\delta^{-1}(\delta+|t-s|)^{-\gamma^2}.
\]
Integration of the radial primitive yields
\begin{equation}\label{eq:weak-transfer-back-moment}
 \begin{aligned}
 &\E\sup_{|z|\le M+1}\int_\T
    (1+Z_\delta^z(t,\theta))
    (1+|Y_{\lambda,\theta}^z(r,\theta)|)\,d\theta\\
 &\quad\le c_M\delta^{-1}\int_{K_1}
                 (\delta+|t-s|)^{-\gamma^2}\,ds+c_M\delta^{-1}
 \le c_M L_\delta\delta^{-\max(1,\gamma^2)}.
 \end{aligned}
\end{equation}
Write $Z_R^z(v)=Z_\delta^z(-\log R^z(v),v)$ and
$T_R^z(v)=Y_{\lambda,\theta}^z(R^z(v),v)$. On $E_{\delta,M}$,
\[
 Z_R^z(v)\le2Z_\delta^z(t,v),\qquad
 |T_R^z(v)-Y_{\lambda,\theta}^z(r,v)|
 \le c_M\eta\delta^{-1-d_0-c\varepsilon}(1+Z_\delta^z(t,v)).
\]
Since $\E\sup_z(1+Z_\delta^z(t,v))^2\le c_M\delta^{-\gamma^2}$,
\eqref{eq:weak-transfer-back-moment} implies
\[
 \sup_t\E\left[\mathbf1_{E_{\delta,M}}\sup_z\int_\T
      \bigl((1+Z_R^z)|T_R^z|+(1+Z_R^z)^2\bigr)\,dv\right]
 \le c_ML_\delta\delta^{-\max(1,\gamma^2)-c\varepsilon}.
\]
For $p=\min(3,2/\gamma)$, the Wick moment and
\eqref{eq:weak-field-sup} give
\[
 \begin{aligned}
 \E[\mathbf1_{E_{\delta,M}}\sup_z(Z_\delta^z(t,v))^3]
 &\le c_M\delta^{-(3-p)(u_\gamma+\varepsilon)
                         -\gamma^2p(p-1)/2},\\
 \sup_t\E\left[\mathbf1_{E_{\delta,M}}\sup_z
                   \int_\T(1+Z_R^z)^3\,dv\right]
 &\le c_M
 \begin{cases}
  \delta^{-3\gamma^2},&0<\gamma<2/3,\\
  \delta^{-3u_\gamma+2-c\varepsilon},&2/3\le\gamma<\sqrt2.
 \end{cases}
 \end{aligned}
\]
The powers satisfy
\[
 \begin{gathered}
 a_\gamma+d_0>\max(1,\gamma^2),\\
 3\gamma^2-2<a_\gamma+d_0\quad(\gamma<2/3),\qquad
 3u_\gamma-4<a_\gamma+\gamma^2/2<a_\gamma+d_0
                                  \quad(\gamma\ge2/3).
 \end{gathered}
\]
Using
\[
 |\Phi_\eta(H)-H|\le\eta^2|H|^3,\qquad
 |\Phi_\eta'(H)-1|\le3\eta^2H^2,
\]
in~\eqref{eq:turn-velocity} and
\eqref{eq:linear-exact-velocity-derivative}, with the primitive
estimates at orders $j=0,1$, gives
\[
 \begin{aligned}
 &\E\left[\mathbf1_{E_{\delta,M}}\sup_z
   \left(|D_\delta-F_\delta^e|(t,z)
    +\delta\left|\frac{\log\partial_rP_\delta^z(e^{-t})}{\eta}
          +\pi a e^t\partial_tF_\delta^e(t,z)\right|\right)\right]\\
 &\quad\le c\eta\delta^{-a_\gamma-d_0-c\varepsilon}
   +c\eta\delta^{-c\varepsilon}
    \E\left[\mathbf1_{E_{\delta,M}}\sup_z\int_\T
       \bigl((1+Z_R^z)|T_R^z|+(1+Z_R^z)^2\bigr)\,dv\right]\\
 &\qquad+c\eta^2\delta^{-c\varepsilon}
    \E\left[\mathbf1_{E_{\delta,M}}\sup_z
                                  \int_\T(1+Z_R^z)^3\,dv\right]
 \le c_M\eta\delta^{-a_\gamma-d_0-c\varepsilon}.
 \end{aligned}
\]
Lemma~\ref{lem:weak-local-jets} and
\eqref{eq:weak-transfer-variational} imply
\[
 \E[\mathbf1_{E_{\delta,M}}\sup_z
           |\log\partial_rP_\delta^z|/\eta]
       \le c_M\delta^{-a_\gamma-c\varepsilon},\qquad
 \sup_{t,z}|\log\partial_rP_\delta^z|
       \le c_M\eta\delta^{-1-d_0-c\varepsilon}.
\]
Thus $|e^x-1-x|\le cx^2$ for $|x|\le1$ gives
\[
 \E\left[\mathbf1_{E_{\delta,M}}\sup_z
  \frac{|\partial_rP_\delta^z-1-\log\partial_rP_\delta^z|}{\eta}\right]
 \le c_M\eta\delta^{-1-a_\gamma-d_0-c\varepsilon}.
\]
Since $\partial_tD_\delta=-e^{-t}(\partial_rP_\delta^z-1)/(\pi a\eta)$,
we obtain
\begin{equation}\label{eq:weak-transfer-error}
 \sup_{t\in K}\E\left[\mathbf1_{E_{\delta,M}}
       \sup_{|z|\le M+1}
       \bigl(|D_\delta-F_\delta^e|
             +\delta|\partial_tD_\delta-\partial_tF_\delta^e|\bigr)(t,z)\right]
 \le c_{M,\varepsilon}\eta\delta^{-a_\gamma-d_0-c\varepsilon}.
\end{equation}

Take the positive-arc direction for the scalar derivative. In physical
coordinates,
\[
 \begin{aligned}
 \partial_zH_\lambda^z&=e_\delta Z_\delta^z,\\
 \partial_zY_{\lambda,\theta}^z
 &=e_\delta'\int_{r_*}^r Z_\delta^z(-\log s,\theta)\,ds
   +\gamma e_\delta
       [Y_{\lambda,\theta}^z+\lambda(r-r_*)\cos\theta],\\
 \eta^{-1}\partial_zb_{\eta,\lambda}^z
 &=(a\sin\theta-\eta Y_{\lambda,\theta}^z)
       \Phi_\eta'(H_\lambda^z)e_\delta Z_\delta^z
       -\eta\Phi_\eta(H_\lambda^z)\partial_zY_{\lambda,\theta}^z.
 \end{aligned}
\]
Equations~\eqref{eq:weak-transfer-path}--\eqref{eq:weak-transfer-variational}
give
\[
 \frac{\partial_rR^z(2\pi;r)}{\partial_rR^z(v;r)}
    =1+O_M(\eta\delta^{-1-d_0-c\varepsilon}),\qquad
 \Phi_\eta'(H_\lambda^z(R^z(v),v))
    =1+O_M(\eta^2\delta^{-2u_\gamma-c\varepsilon}).
\]
Since $\sin\theta$ is bounded below on $\operatorname{supp}e_\delta$,
the response formula~\eqref{eq:smooth-bias-response} yields
\[
 \begin{aligned}
 \left|\frac{\partial_zD_\delta}{\partial_zF_\delta^e}-1\right|
 &\le c_M\left[
   \eta\delta^{-1-d_0-c\varepsilon}
          \left(1+\frac1{\partial_zF_\delta^e}\right)
   +\frac{\eta\delta^{-2d_0-c\varepsilon}}{\partial_zF_\delta^e}
   +\eta^2\delta^{-2u_\gamma-c\varepsilon}\right]\\
 &\le c_M\left(\delta^{1-d_0-c\varepsilon}
              +\delta^{2-2d_0-c\varepsilon}
              +\delta^{4-2u_\gamma-c\varepsilon}\right).
 \end{aligned}
\]
Choose $c_1=\tfrac12\min(1-d_0,4-2u_\gamma)>0$ and reduce
$\varepsilon$ to obtain
\begin{equation}\label{eq:weak-transfer-scalar}
 \sup_{t,|z|\le M+1}
       \left|\frac{\partial_zD_\delta}{\partial_zF_\delta^e}-1\right|
       \le c_M\delta^{c_1},\qquad
 \partial_zD_\delta\ge\tfrac12\partial_zF_\delta^e>0.
\end{equation}

For the count lower bound, use the sine direction of
Lemma~\ref{lem:smooth-random-level}.
Let $g_\delta$ be the smooth inverse defined by
$F_\delta^e(t,g_\delta(t))=0$.
Choose $s_M\in C^\infty(\mathbb R)$ nondecreasing, equal to the identity
on $[-M,M]$ and constant outside $[-M-1,M+1]$, and put
$\bar g_\delta=s_M\circ g_\delta$.
Their crossings agree at levels in $(-M,M)$.

Write $M_\delta^z(t)=\int_\T Z_\delta^z(t,\theta)\,d\theta$ and
$M_{\delta,\sin^2}^z(t)=\int_\T\sin^2\theta Z_\delta^z(t,\theta)\,d\theta$.
On $E_{\delta,M}$, weighted Cauchy--Schwarz gives
\[
 \begin{aligned}
 \frac{|\partial_tF_\delta^e|^2}{|\partial_zF_\delta^e|^2}
 &\le c_M\delta^{-2-c\varepsilon}
               \frac{M_\delta^z}{M_{\delta,\sin^2}^z},&
 \frac{|\partial_{tt}F_\delta^e|}{\partial_zF_\delta^e}
 &\le c_M\delta^{-2-c\varepsilon}
           \left(\frac{M_\delta^z}{M_{\delta,\sin^2}^z}\right)^{1/2},\\
 \frac{|\partial_{tz}F_\delta^e|}{\partial_zF_\delta^e}
 &\le c_M\delta^{-1-c\varepsilon},&
 \frac{|\partial_{zz}F_\delta^e|}{\partial_zF_\delta^e}&\le c_M.
 \end{aligned}
\]
Equation~\eqref{eq:weak-threshold-derivatives} gives
\[
 \begin{aligned}
 \bar g_\delta''
 &=s_M'(g_\delta)g_\delta''+s_M''(g_\delta)(g_\delta')^2,\\
 |\bar g_\delta''(t)|
 &\le c_M\delta^{-2-c\varepsilon}
       \left(1+\sup_{|z|\le M+1}
                       \frac{M_\delta^z(t)}{M_{\delta,\sin^2}^z(t)}\right).
 \end{aligned}
\]
For $1<p<2/\gamma^2$, circle and inverse arc moments give
\[
 \sup_{t\in K}\E\sup_{|z|\le M+1}
       \frac{M_\delta^z(t)}{M_{\delta,\sin^2}^z(t)}
 \le c_M\sup_{t\in K}\|M_\delta^0(t)\|_{L^p}
       \|(M_{\delta,\sin^2}^0(t))^{-1}\|_{L^{p/(p-1)}}
 \le c_{M,p}.
\]
Consequently,
\begin{equation}\label{eq:weak-transfer-curvature}
 \sup_{t\in K}\E[\mathbf1_{E_{\delta,M}}|\bar g_\delta''(t)|]
       \le c_M\delta^{-2-c\varepsilon}.
\end{equation}

Choose $1-a_\gamma<\vartheta<1-d_0$ and a grid on $B$ of mesh
$\Delta_\delta\asymp\delta^{1+\vartheta}$.
Let $C_\delta^0,C_\delta$ count its strict sign changes for
$F_\delta^e(t,\xi),D_\delta(t,\xi)$, respectively.
The area-formula estimate in Lemma~\ref{lem:linear-count-comparison} gives
\[
 \E[\mathbf1_{E_{\delta,M}}\mathbf1_{\{|\xi|<M\}}
                   (n_\delta(B)-C_\delta^0)]
 \le c_M\Delta_\delta\delta^{-2-c\varepsilon}.
\]
At a vertex, opposite signs require
$|F_\delta^e(t,\xi)|\le\sup_{|z|\le M}|D_\delta-F_\delta^e|(t,z)$.
Conditioning on $V$ and using~\eqref{eq:weak-transfer-geometry-bounds}
and~\eqref{eq:weak-transfer-error},
\[
 \E[\mathbf1_{E_{\delta,M}}\mathbf1_{\{|\xi|<M\}}
                         |C_\delta-C_\delta^0|]
 \le c_M\Delta_\delta^{-1}\eta
                    \delta^{-a_\gamma-d_0-c\varepsilon}.
\]
By Lemma~\ref{lem:weak-simple}, $C_\delta\le\countm(B)$ on
$E_{\delta,M}\cap\{|\xi|<M\}$. Therefore
\[
 \begin{aligned}
 &S_\delta^{-1}\E[\mathbf1_{E_{\delta,M}}\mathbf1_{\{|\xi|<M\}}
                    (n_\delta(B)-\countm(B))_+]\\
 &\quad\le c_M(\log(1/\delta))^{b_\gamma}
     \left(\delta^{\vartheta-1+a_\gamma-c\varepsilon}
             +\delta^{1-d_0-\vartheta-c\varepsilon}\right)
       \longrightarrow0.
 \end{aligned}
\]
For small enough $\varepsilon$ and every $x>0$,
\[
 \limsup_{\delta\downarrow0}\Pp\left\{
       S_\delta^{-1}(n_\delta(B)-\countm(B))_+>x\right\}
 \le\Pp\{|\xi|\ge M\}\xrightarrow[M\to\infty]{}0.
\]
Relabelling the auxiliary small exponent in
\eqref{eq:weak-transfer-error} gives the stated expectation bound.
\end{proof}

\subsection{Simplicity of the return zeros}\label{app:weak-simple}

Let $g\in L^1(\T)$, $c_1,\ldots,c_j\in\mathbb R\setminus\{0\}$ and
$\theta_1,\ldots,\theta_j\in\T$, where $j\ge1$ and
$(\theta_i-\theta_k)/(2\pi)\notin\mathbb Q$ for $i\ne k$. Put
\[
 \sigma=g(\theta)\,d\theta+\sum_{i=1}^j c_i\delta_{\theta_i},
 \qquad
 \widehat\sigma(n)=\int_\T e^{-in\theta}\sigma(d\theta).
\]

\begin{lemma}\label{lem:weak-fourier-atoms}
The zero Fourier coefficients have asymptotic density zero:
\[
 \lim_{N\to\infty}\frac1N
       \#\{1\le n\le N:\widehat\sigma(n)=0\}=0.
\]
\end{lemma}

\begin{proof}
Let $z_\theta=(e^{-i\theta_1},\ldots,e^{-i\theta_j})$, let $G_\theta$ be
the closed subgroup it generates, and let $m_G$ be its Haar probability.
For every character $\chi$ of $G_\theta$,
\[
 \frac1N\sum_{n=1}^N\chi(z_\theta^n)
 \longrightarrow\mathbf1_{\{\chi(z_\theta)=1\}}
 =\int_{G_\theta}\chi\,dm_G.
\]
Thus $(z_\theta^n)$ is equidistributed. On the identity torus
$G_\theta^0$, with Haar probability $m_0$, the coordinate characters
are distinct, since their ratios have infinite order.
For $P(z)=\sum_i c_i z_i$ and $w\in G_\theta$,
\[
 \int_{G_\theta^0}|P(wz)|^2\,m_0(dz)=\sum_i|c_i|^2>0.
\]
On each component, $P$ is a nonzero trigonometric polynomial. Hence
\[
 m_G\{P=0\}=0,\qquad
 \lim_{\varepsilon\downarrow0}\limsup_{N\to\infty}\frac1N
       \#\{1\le n\le N:|P(z_\theta^n)|\le\varepsilon\}=0.
\]
Since $\widehat g(n)\to0$ by the Riemann--Lebesgue lemma,
\[
 \{\widehat\sigma(n)=0\}\subset\{|P(z_\theta^n)|\le\varepsilon\}
 \quad\text{for all sufficiently large }n.
\]
\end{proof}

\begin{proof}[Proof of Lemma~\ref{lem:weak-simple}]
For the Gaussian load, set $Z_\delta\equiv1$ in this proof; for the
Liouville load, retain its definition from Section~\ref{sec:liouville-turn}.
Write $b=b_{\eta,\lambda}$ from~\eqref{eq:smooth-velocity}.
Subscripts $X_r,X_\theta$ on $b$ denote partial derivatives of
$-X_rX_\theta/(1+X_r^2)$ with respect to these two arguments.
For a Cameron--Martin direction $e$ and its smoothing $e_\delta$,
\begin{equation}\label{eq:weak-height-variation}
 \dot X_e(r,\theta)=\partial_eX(r,\theta)
 =\eta\int_{r_*}^rZ_\delta(-\log s,\theta)e_\delta(-\log s,\theta)\,ds.
\end{equation}
Work on an enlarged log-radius collar containing
$[-\log r_+,-\log r_-]$ and the smoothing supports.
Set $\mathbb N_\delta=\{n\ge1:\widehat\psi(\delta n)\ne0\}$.
For $n\in\mathbb N_\delta\cup\{0\}$ and a smooth radial profile $v$,
choose a smooth periodic extension of $t\mapsto v(e^{-t})$,
of period $\ell$, such that
\[
 \widehat\rho(2\pi\delta k/\ell)\ne0\quad(k\in\mathbb Z),
 \qquad
 v_N(t)=\sum_{|k|\le N}a_ke^{2\pi ikt/\ell}
       \longrightarrow v(e^{-t})\quad\text{in }C^3\text{ on the collar}.
\]
Only countably many periods are excluded. Let $\chi$ be a smooth cutoff,
equal to one on the collar and its smoothing neighborhood, with compact support in $(0,\infty)$.
The real and imaginary parts of
\[
 e_N(t,\theta)=\chi(t)\sum_{|k|\le N}
   \frac{a_ke^{2\pi ikt/\ell+in\theta}}
        {\widehat\rho(2\pi\delta k/\ell)\widehat\psi(\delta n)}
\]
are Cameron--Martin directions, and on the collar
\[
 e_{N,\delta}(t,\theta)=v_N(t)e^{in\theta}
                 \longrightarrow v(e^{-t})e^{in\theta}\quad\text{in }C^3.
\]
Fix countable dense profile families and rational linear combinations
of these real directions.

For small $\delta$, $1,2,3\in\mathbb N_\delta$. If
$\operatorname{supp}\psi\subset[-L_\psi,L_\psi]$, Jensen's formula gives
\[
 \widehat\psi(0)=1,\qquad
 |\widehat\psi(\delta z)|\le e^{L_\psi\delta|z|},\qquad
 \#\{z\in\mathbb C:|z|\le N,\ \widehat\psi(\delta z)=0\}
       \le\frac{2L_\psi\delta N}{\log2}.
\]
Hence
\begin{equation}\label{eq:weak-available-modes}
 \liminf_{N\to\infty}\frac{\#(\mathbb N_\delta\cap[1,N])}{N}
       \ge1-\frac{2L_\psi\delta}{\log2}>0.
\end{equation}

For a smooth pair of scalar conditions $A=(A_1,A_2)$, condition on
the Gaussian complement of two field directions. In their coordinates $z\in\mathbb R^2$,
\[
 \det\partial_zA(r,z)\ne0,\quad A(r,z)=0
 \quad\Longrightarrow\quad
 z=\mathbf g(r)\ \text{locally},\qquad
 \operatorname{Leb}_2(\operatorname{im}\mathbf g)=0.
\]
The Gaussian density and countably many charts exclude such zeros almost surely.
The $C^3$ approximation above preserves nonzero ranks for the target products.

For each rational angle $\alpha$, the variation of $(X_r,X_{r\theta})(r,\alpha)$ is
\[
 \begin{pmatrix}\partial_eX_r\\ \partial_eX_{r\theta}\end{pmatrix}
 =\eta
 \begin{pmatrix}Z_\delta&0\\ \partial_\theta Z_\delta&Z_\delta\end{pmatrix}
 \begin{pmatrix}e_\delta\\ \partial_\theta e_\delta\end{pmatrix}.
\]
The determinant is $\eta^2Z_\delta^2>0$. Thus no $X_r(r,\cdot)$ vanishes on an arc.
For $r\ne r_*$, choose $v\ge0$ nonzero with support strictly between $r$ and $r_*$,
and take $e_\delta(-\log s,\theta)=v(s)T(\theta)$. Put
\[
 I_v(r,\alpha)=\eta\int_{r_*}^rZ_\delta(-\log s,\alpha)v(s)\,ds\ne0.
\]
If $T(\alpha)=0$, then
\[
 \begin{pmatrix}\partial_eX_\theta\\ \partial_eX_{\theta\theta}\end{pmatrix}(r,\alpha)
 =\begin{pmatrix}I_v(r,\alpha)&0\\
                   2\partial_\alpha I_v(r,\alpha)&I_v(r,\alpha)\end{pmatrix}
       \begin{pmatrix}T'(\alpha)\\T''(\alpha)\end{pmatrix}.
\]
At $\alpha=0$ this excludes $X_\theta(r,\cdot)\equiv0$; at $r=r_*$,
$X_\theta=f'\not\equiv0$. A circular orbit would then force $X_r$ to vanish
on an arc where $X_\theta\ne0$, which is impossible.

For $d\in2\pi\mathbb Q\setminus2\pi\mathbb Z$, coincident moving arcs
under the shift $d$ would give, at an angle $\alpha\in2\pi\mathbb Q$
and some $r\ne r_*$ with $b(r,\alpha)\ne0$,
\begin{equation}\label{eq:weak-translated-arcs}
 \begin{split}
 b(r,\alpha)&=b(r,\alpha+d),\\
 (b_\theta+bb_r)(r,\alpha)&=(b_\theta+bb_r)(r,\alpha+d).
 \end{split}
\end{equation}
Choose $v$ as above and a real trigonometric polynomial of degree at most three with
\[
 T(\alpha)=0,\qquad
 T(\alpha+d)=T'(\alpha+d)=T''(\alpha+d)=0.
\]
Hermite interpolation permits arbitrary $T'(\alpha),T''(\alpha)$.
The support of $v$ gives
\[
 \partial_eX_r=\partial_eX_{rr}=\partial_eX_{r\theta}=0
                    \quad\text{at radius }r,
 \qquad
 \partial_eX_\theta(r,\alpha+d)=\partial_eX_{\theta\theta}(r,\alpha+d)=0.
\]
The variation matrix of the two differences in~\eqref{eq:weak-translated-arcs} is
\[
 \begin{pmatrix}
  b_{X_\theta}(r,\alpha)I_v(r,\alpha)&0\\
  *&b_{X_\theta}(r,\alpha)I_v(r,\alpha)
 \end{pmatrix},
 \qquad
 b_{X_\theta}(r,\alpha)=-\frac{X_r(r,\alpha)}{1+X_r(r,\alpha)^2}\ne0.
\]
Thus the available modes exclude all these coincidences.

Fix a sample satisfying the exclusions and a periodic orbit $R$.
Evaluate the height derivatives along $R$ and define
\[
 L_R(\theta)=\exp\left\{\int_\theta^{2\pi}b_r(R(v),v)\,dv\right\},
\]
\[
 c_R=L_R(b_{X_r}-bb_{X_\theta})
       =-\frac{L_RX_\theta}{(1+X_r^2)^2},\qquad
 d_R=L_Rb_{X_\theta}=-\frac{L_RX_r}{1+X_r^2}.
\]
Equation~\eqref{eq:smooth-bias-response} and
$\partial_\theta\dot X_e=\frac d{d\theta}\dot X_e(R(\theta),\theta)
-b\partial_r\dot X_e$ give
\begin{equation}\label{eq:weak-orbit-response}
 \partial_eP_\delta
 =\int_0^{2\pi}
   \left[c_R\partial_r\dot X_e+
         d_R\frac d{d\theta}\dot X_e(R(\theta),\theta)\right]d\theta.
\end{equation}
Choose an open interval $I_0$ of regular values of $R$, compactly contained
in its range and avoiding $r_*,R(0)$. Its inverse image has finitely many
smooth branches $\theta_i(r)\in(0,2\pi)$, $1\le i\le j$. Put
\[
 \varepsilon_r(\theta)=\mathbf1_{\{r_*<r<R(\theta)\}}
                     -\mathbf1_{\{R(\theta)<r<r_*\}},
 \qquad r\in I_0.
\]
With $d_R'$ denoting differentiation along the orbit, define
\[
 \begin{split}
 \sigma_r={}&\sum_{i=1}^j
  \frac{c_R(\theta_i(r))Z_\delta(-\log r,\theta_i(r))}
       {|R'(\theta_i(r))|}\,\delta_{\theta_i(r)}\\
 &-d_R'(\theta)Z_\delta(-\log r,\theta)\varepsilon_r(\theta)
                                      \,d\theta\big|_{(0,2\pi)}\\
 &+[d_R(2\pi)-d_R(0)]Z_\delta(-\log r,0)\varepsilon_r(0)\,\delta_0.
 \end{split}
\]
For $e_\delta(-\log r,\theta)=v(r)T(\theta)$, $v\in C_c^\infty(I_0)$,
integration by parts and the area formula give
\begin{equation}\label{eq:weak-response-measure}
 \eta^{-1}\partial_eP_\delta
 =\int_{I_0}v(r)\int_\T T(\theta)\,\sigma_r(d\theta)\,dr.
\end{equation}
Every branch atom is nonzero, since
$R'(\theta_i(r))\ne0$ implies $X_\theta(r,\theta_i(r))\ne0$.
For $r,s\in I_0$, the area formula gives
\[
 \|\varepsilon_r-\varepsilon_s\|_{L^1(\T)}
 =\int_{r\wedge s}^{r\vee s}\sum_{i=1}^j
                   \frac{du}{|R'(\theta_i(u))|}
 \xrightarrow[s\to r]{}0,
 \qquad
 \widehat\sigma_s(n)\longrightarrow\widehat\sigma_r(n).
\]

If all available variations vanished, equation~\eqref{eq:weak-response-measure} would give
\begin{equation}\label{eq:weak-fourier-annihilation}
 \widehat\sigma_r(n)=0\qquad(r\in I_0,\ n\in\mathbb N_\delta).
\end{equation}
Put $\theta_0(r)=0$. The translated-arc exclusion and strict monotonicity give,
for $0\le i<k\le j$ and $d\in2\pi\mathbb Q$,
\[
 \operatorname{int}_{I_0}
       \{r\in I_0:\theta_i(r)-\theta_k(r)=d\}=\varnothing.
\]
These sets are closed. Baire's theorem gives an $r\in I_0$ such that
\[
 \frac{\theta_i(r)-\theta_k(r)}{2\pi}\notin\mathbb Q
                         \qquad(0\le i<k\le j).
\]
Omit the atom at $0$ if its coefficient vanishes.
Lemma~\ref{lem:weak-fourier-atoms} contradicts
\eqref{eq:weak-fourier-annihilation} and~\eqref{eq:weak-available-modes}.
Continuity then gives a nonzero return variation in a direction from the fixed countable family.

Condition on its Gaussian complement and write $z$ for the scalar coordinate.
Each zero with $\partial_zP_\delta\ne0$ lies in a chart
\[
 P_\delta(r,z)=r\ \Longleftrightarrow\ z=g(r),\qquad
 \partial_rP_\delta(r,g(r))-1
       =-\partial_zP_\delta(r,g(r))g'(r).
\]
The conditional Sard argument of Lemma~\ref{lem:smooth-random-level},
with countably many charts and directions, proves simplicity and endpoint
avoidance. When all turns from $I$ are completed, $P_\delta$ is smooth
on a neighbourhood of $I$; the simple zeros of $r\mapsto P_\delta(r)-r$
cannot accumulate in $I$.
Otherwise $\countm=0$ by definition.
Thus $\countm(K)<\infty$ almost surely.
\end{proof}

\subsection{The singular radial measure and its return}\label{app:weak-high}

\begin{proof}[Proof of Lemma~\ref{lem:weak-high-projection}]
Define the unweighted radial projection by
\[
 \bar\mu_\gamma(B)=\int_{B\times\T}e^{2t}\mu_\gamma(dt,d\theta),
 \qquad B\in\mathcal B(K).
\]
Let $\mathcal F_n$ be generated by the entire Fourier-mode paths in
$h^{(n)}$, and let $h_\delta^{(n)}$ be its smoothing. Put
\[
 Z_n(t)=\int_\T e^{\gamma h^{(n)}(t,\theta)
                  -\gamma^2\Var h^{(n)}(t,\theta)/2}\,d\theta.
\]
For $f\in C(K)$, independence of the omitted modes gives
\begin{align*}
 \E\left[\int_{K\times\T}f(t)Z_\delta(t,\theta)\,dt\,d\theta
                                      \,\middle|\,\mathcal F_n\right]
 &=\int_{K\times\T}f(t)e^{\gamma h_\delta^{(n)}
                     -\gamma^2\Var h_\delta^{(n)}/2}\,dt\,d\theta\\
 &\xrightarrow[\delta\downarrow0]{L^1(\Pp)}
                         \int_K f(t)Z_n(t)\,dt.
\end{align*}
The planar $L^1$ convergence in Proposition~\ref{prop:pre-subcritical}
therefore yields
\begin{equation}\label{eq:weak-projection-conditional}
 \E[\bar\mu_\gamma(dt)\mid\mathcal F_n]=Z_n(t)\,dt.
\end{equation}
For $\gamma>\sqrt2$, use independent copies $h_1,h_2$ and
$\gamma h\stackrel{\mathrm{law}}=\sqrt2h_1+\sqrt{\gamma^2-2}\,h_2$.
Conditional Jensen and Proposition~\ref{prop:pre-critical} give, for $0<b<1$,
\[
 \E[Z_n(t)^b]
 \le\E\left[\left(\int_\T
    e^{\sqrt2h^{(n)}(t,\theta)-\Var h^{(n)}(t,\theta)}\,d\theta\right)^b\right]
 \longrightarrow0.
\]
The same limit holds at $\gamma=\sqrt2$, and
$\E Z_n(t)^b\le(\E Z_n(t))^b=(2\pi)^b$.
Write $g(\omega,t)\,dt$ for the absolutely continuous part of
$\bar\mu_\gamma$, with $g$ jointly measurable. Then
\[
 \E\int_Kg\,dt\le2\pi|K|,\qquad
 0\le\E[g\mid\mathcal F_n\otimes\mathcal B(K)]\le Z_n(t).
\]
The Fourier paths generate the field, so martingale convergence gives
\[
 \E[g\mid\mathcal F_n\otimes\mathcal B(K)]\longrightarrow g
       \quad(\Pp\otimes dt)\text{-almost everywhere}.
\]
Fatou's lemma and dominated convergence yield
\[
 0\le\E\int_Kg^b\,dt
 \le\liminf_{n\to\infty}\int_K\E[Z_n(t)^b]\,dt=0.
\]
Hence $\bar\mu_\gamma\perp dt$ and $\sigma_\gamma^\pm\perp dt$.

Let $U_\pm$ be the two open sine sectors of a larger annulus.
The domain Markov decomposition~\cite[Section~2.6]{Sheff} gives
zero-boundary fields $h_\pm$ and harmonic remainders $H_\pm$, with
$h_+\perp\!\!\!\perp h_-$ and $h_\pm\perp\!\!\!\perp H_\pm$.
Writing $\mu_\gamma^{U_\pm}$ for the chaos of $h_\pm$ with its own variance
in the Wick normalization, we have
\[
 h=h_\pm+H_\pm,\qquad
 \mu_\gamma=e^{\gamma H_\pm-\gamma^2\Var H_\pm/2}\mu_\gamma^{U_\pm}
                \quad\text{on }U_\pm.
\]
Define their weighted radial projections by
\[
 \tau_\pm(B)=\frac1{\pi\gamma}
       \int_{(B\times\T)\cap U_\pm}
              (\pm\sin\theta)_+e^{2t}\mu_\gamma^{U_\pm}(dt,d\theta).
\]
The Wick factors are strictly positive and continuous on compact subsectors.
Exhaustion gives
\[
 \sigma_\gamma^\pm\ll\tau_\pm\ll\sigma_\gamma^\pm,\qquad
 \tau_\pm\perp dt,\qquad \E\tau_\pm(dt)=\frac2{\pi\gamma}\,dt.
\]
By differentiation of measures, the measurable carrier
\[
 N_+=\left\{t\in K:\limsup_{n\to\infty}2^{n-1}
          \tau_+((t-2^{-n},t+2^{-n})\cap K)=\infty\right\}
\]
satisfies $|N_+|=0$ and $\tau_+(K\setminus N_+)=0$. Independence yields
\[
 \E[\tau_-(N_+)\mid\tau_+]
      =\frac2{\pi\gamma}|N_+|=0,
 \qquad
 \tau_+\perp\tau_-,
 \qquad
 \sigma_\gamma^+\perp\sigma_\gamma^-.
\]

For $0<\alpha<2$ and a nonempty open rectangle
$Q\Subset\operatorname{int}K_1\times\T$, let $\mu_\alpha^{(>n)}$
be the chaos of $h-h^{(n)}$. Then
\[
 \mu_\alpha|_Q
 =e^{\alpha h^{(n)}-\alpha^2\Var h^{(n)}/2}\mu_\alpha^{(>n)}|_Q,
 \qquad
 \{\mu_\alpha(Q)=0\}=\{\mu_\alpha^{(>n)}(Q)=0\}.
\]
The zero-mass event is a Fourier-tail event. Kolmogorov's zero--one law gives
\begin{equation}\label{eq:weak-planar-positivity}
 \begin{gathered}
 \Pp\{\mu_\alpha(Q)=0\}\in\{0,1\},
 \qquad
 \E\mu_\alpha(Q)=\int_Qe^{-2t}\,dt\,d\theta>0,\\
 \Pp\{\mu_\alpha(Q)>0\}=1.
 \end{gathered}
\end{equation}
Taking $\alpha=\gamma$ and a countable rectangle basis in each sine sector gives
$\operatorname{supp}\sigma_\gamma^\pm=K$.
\end{proof}

\begin{proof}[Proof of Lemma~\ref{lem:weak-high-return}]
Use the interval $K_1$ fixed in Section~\ref{sec:preliminaries}.
For $\varepsilon>0$, we first prove
\begin{equation}\label{eq:weak-high-line-mass}
 \Pp\left\{\sup_{t\in K_1}\int_\T Z_\delta(t,\theta)\,d\theta
       +\sup_{\theta\in\T}\int_{K_1}Z_\delta(t,\theta)\,dt
             \le\delta^{1-u_\gamma-\varepsilon}\right\}\longrightarrow1.
\end{equation}
Write $M_\delta(A)=\int_AZ_\delta(t,\theta)\,dt\,d\theta$ and take
$p=2/\gamma\in(1,2)$, $\vartheta=p-1\in(0,1)$.
Concave covariance comparison gives, for $\delta\le\ell\le1$,
\[
 \E[M_\delta(A)^\vartheta]
 \le c_\gamma|A|^\vartheta
                  \ell^{\gamma^2\vartheta(1-\vartheta)/2},
 \qquad \operatorname{diam}A\le c\ell.
\]
Let $S$ be a coordinate strip of width $\delta$ and bounded length.
For $x=(t,\theta)$ and $y=(s,\phi)$, put
\[
 |x-y|=|t-s|+|\theta-\phi|_\T,\qquad
 C_\delta(x,y)=\E[h_\delta(x)h_\delta(y)].
\]
For $x\in S$, split $S$ into the core
$A_\delta(x)=S\cap\{|x-y|\le2\delta\}$ and dyadic annuli
$A_\ell(x)=S\cap\{\ell<|x-y|\le2\ell\}$,
$\ell=2^j\delta$, $j\ge1$. Then
\[
 |A_\ell(x)|\le c\delta\ell,\qquad
 \sup_{y\in A_\ell(x)}C_\delta(x,y)\le\log(1/\ell)+c,
\]
and Gaussian tilting and concavity give
\begin{align*}
 \E[M_\delta(S)^p]
 &=\int_S\E\left[\left(\int_S e^{\gamma^2C_\delta(x,y)}
                              Z_\delta(y)\,dy\right)^\vartheta\right]dx\\
 &\le c_\gamma\delta^{1+\vartheta}
       \sum_{\substack{\ell=2^j\delta\le c\\j\ge0}}
                 \ell^{\vartheta(1-\gamma^2p/2)}
 \le c_\gamma\delta^{1+\vartheta(2-\gamma)}.
\end{align*}
Here $\gamma^2p/2=\gamma>1$.
For $O(\delta^{-1})$ strips covering each coordinate direction,
\[
 p(2-u_\gamma)=\vartheta(2-\gamma),\qquad
 \Pp\left\{\max_SM_\delta(S)>\delta^{2-u_\gamma-\varepsilon}\right\}
       \le c_\gamma\delta^{p\varepsilon}.
\]
The Gaussian maximal estimates following~\eqref{eq:linear-field-variances}
give, on a strip around a coordinate line,
\[
 \begin{aligned}
 \sup_{\substack{x,y\text{ on a coordinate segment}\\|x-y|\le c\delta}}
       |\log Z_\delta(x)-\log Z_\delta(y)|
       &\le c\delta(1+\|\nabla h_\delta\|_\infty)\\
       &=O_{\Pp}(\sqrt{L_\delta})=o_{\Pp}(L_\delta).
 \end{aligned}
\]
Using $\varepsilon/3$ in the last two bounds, the sum in
\eqref{eq:weak-high-line-mass} is at most
\[
 c\delta^{-1-\varepsilon/3}\max_SM_\delta(S)
 \le c\delta^{1-u_\gamma-2\varepsilon/3}
 \le\delta^{1-u_\gamma-\varepsilon}
\]
with probability tending to one.

Fix $0<\varepsilon<(2-u_\gamma)/8$. Equations~\eqref{eq:weak-field-sup}
and~\eqref{eq:weak-high-line-mass} give events $\Omega_\delta$, with
$\Pp(\Omega_\delta)\to1$, on which
\begin{equation}\label{eq:weak-high-geometry-bounds}
 \begin{aligned}
 \|H_\lambda\|_\infty&\le c\delta^{-u_\gamma-\varepsilon},&
 \|\nabla h_\delta\|_\infty&\le\delta^{-1-\varepsilon},\\
 \|\partial_\theta Y_\lambda\|_\infty
       &\le c\delta^{-u_\gamma-2\varepsilon},&
 \sup_r\int_\T(1+Z_\delta(-\log r,\theta))\,d\theta
       &\le c\delta^{1-u_\gamma-\varepsilon}.
 \end{aligned}
\end{equation}
The third bound follows directly from
$|\partial_\theta Y_\lambda|
\le c+c\|\partial_\theta h_\delta\|_\infty\sup_\theta\int_{K_1}Z_\delta\,dt$.

Stop at $\tau_r=\inf\{v:|R(v;r)-r|\ge\delta^{1+2\varepsilon}\}\wedge2\pi$.
On $\Omega_\delta$, uniformly in $r\in I$ and $v\le\tau_r$,
\[
 \frac{Z_\delta(-\log R(v;r),v)}{Z_\delta(-\log r,v)}
       =1+O(\delta^\varepsilon),\qquad
 \eta\|\partial_\theta Y_\lambda\|_\infty
       \le c\delta^{2-u_\gamma-2\varepsilon}=o(1).
\]
The velocity~\eqref{eq:smooth-velocity} therefore gives
\[
 \sup_{r\in I}\int_0^{\tau_r}|R'(v;r)|\,dv
 \le c\eta\delta^{1-u_\gamma-\varepsilon}
 \le c\delta^{3-u_\gamma-\varepsilon}
 =o(\delta^{1+2\varepsilon}).
\]
Consequently,
\[
 \tau_r=2\pi\quad(r\in I),\qquad
 \sup_{r\in I,\,v\le2\pi}\frac{|R(v;r)-r|}{\delta}
       \le c\delta^{2-u_\gamma-\varepsilon}\longrightarrow0.
\]

Integrating~\eqref{eq:smooth-velocity}, we obtain
\[
 D_\delta(t)=\frac1\pi\int_0^{2\pi}
   \frac{H_\lambda(R(v;e^{-t}),v)}
             {1+\eta^2H_\lambda(R(v;e^{-t}),v)^2}
       \left(\sin v-\frac\eta a
           \partial_\theta Y_\lambda(R(v;e^{-t}),v)\right)dv.
\]
The density ratio and~\eqref{eq:weak-high-geometry-bounds} imply, on $\Omega_\delta$,
\begin{align*}
 |D_\delta(t)-J_\delta(t)+\lambda|
 &\le c\left[\delta^\varepsilon+
       \eta\|\partial_\theta Y_\lambda\|_\infty+
                       (\eta\|H_\lambda\|_\infty)^2\right]
                \left(1+\int_\T Z_\delta(t,\theta)\,d\theta\right),\\
 \E\left[\mathbf1_{\Omega_\delta}
       \int_K|D_\delta-J_\delta+\lambda|\,dt\right]
 &\le c\left[\delta^\varepsilon+\delta^{2-u_\gamma-2\varepsilon}
                         +\delta^{4-2u_\gamma-2\varepsilon}\right]
 \longrightarrow0.
\end{align*}
Here $\E\int_K(1+\int_\T Z_\delta\,d\theta)\,dt=(1+2\pi)|K|$.
Markov's inequality completes the proof.
\end{proof}

\section{Estimates for occupied cells}\label{app:cells-estimates}

\subsection{Quantitative load estimates}

\begin{proof}[Proof of Lemma~\ref{lem:cells-local-geometry}]
The strip $T\times\T$ meets $O(\delta^{-1})$ smoothing squares. By
\eqref{eq:turn-square-sup},
\[
 \E M_T^q\le c\delta^{-1-\gamma^2q(q-1)/2}
                       =c\delta^{-qa_\gamma}.
\]
Lemma~\ref{lem:weak-local-jets}, with $j=1$ and weights $1,\sin$,
gives the bound for $L_T$.

Choose $M\ge c_*/2$ and centre $T_{\delta,M}$ at the midpoint of $T$,
so that $T\subset T_{\delta,M}$.
Put $g=\gamma^2$ and choose
$1<p_1<\min(2,2/g)$. Set
\[
 \upsilon=(1-1/p_1)(1-p_1g/2)>0,\qquad
 \nu=-1+2\vartheta+g\vartheta-2g\vartheta^2
       =q(1-a_\gamma)>0.
\]
For sufficiently small $\epsilon>2M\delta$, the splitting
\eqref{eq:turn-low-split}, the far bound~\eqref{eq:turn-low-far}
and the shell bound~\eqref{eq:turn-low-cell} give
\[
 \begin{aligned}
 \E[(\delta V_T)^\vartheta]
 &\le\E\left[\left(\delta\int_\T
                   (1+F_{\delta,M})G_{\delta,M}\,d\theta\right)^\vartheta\right]\\
 &\le c\left(\delta^\vartheta
       +\epsilon^{-g\vartheta}\delta^{\upsilon\vartheta}
       +\epsilon^\vartheta+\epsilon^\nu\right).
 \end{aligned}
\]
Take $\epsilon=\delta^\tau$, where
$0<\tau<\min(1,\upsilon/g)$. Then
\[
 \E[(\delta V_T)^\vartheta]\le c\delta^{\varepsilon_*},\qquad
 \varepsilon_*=
 \min\{\vartheta,\ \vartheta(\upsilon-g\tau),\
                   \tau\vartheta,\ \tau\nu\}>0.
\]
\end{proof}

\begin{proof}[Proof of Lemma~\ref{lem:cells-high-moments}]
Put $g=\gamma^2$, $A=(\gamma-\sqrt2)^2/2$ and
$q_0=\sqrt2/\gamma$. The envelope comparison in Lemma~\ref{lem:turn-strip},
followed by concave comparison on arcs of length $\delta$, gives
\[
 \E\!\left[\left(\int_\T F_{\delta,M}\,d\theta\right)^\vartheta\right]
 \le c_M\delta^{-1+\vartheta+g\vartheta(1-\vartheta)/2}
 =c_M\delta^{1-d_\gamma}.
\]

Write $C_\delta(z,z')=\E[h_\delta(z)h_\delta(z')]$ and retain
$Z_\delta^{(2)}(E)$ for a fixed sign pair in~\eqref{eq:turn-pair-majorant}.
Divide the back radius into dyadic shells $S_d$ at distance and width comparable
to $d$ from $t_0$, down to $d\asymp_M\delta$, and retain the
core as the last shell. Partition the angular circle into
$O(d^{-1})$ arcs of length comparable to $d$.

For one arc centred at $\theta_J$, put $\varepsilon=\delta/d$ and write
\[
 \theta=\theta_J+dx,\qquad \phi=\theta_J+dx',\qquad
 u=t_0+dy,\qquad u'=t_0+dy'.
\]
Take $s,s'\in T_{\delta,M}$ and $u,u'$ in one component of a
noncore shell, so all four front--back radial distances are comparable
to $d$.
The mollified logarithmic covariance gives the four bounds
\begin{align}
 C_\delta((s,\theta),(s',\phi))
 &\ge\log(1/d)+\log\frac1{\varepsilon+|x-x'|}-c_M,
                       \notag\\
 C_\delta((u,\theta),(u',\phi))
 &\ge\log(1/d)+\log\frac1{\varepsilon+|y-y'|+|x-x'|}-c_M,
                       \notag\\
 C_\delta((s,\theta),(u',\phi))
 &\ge\log(1/d)-c_M,\qquad
 C_\delta((u,\theta),(s',\phi))\ge\log(1/d)-c_M.
                       \label{eq:cells-pair-covariances}
\end{align}
The normalization multiplier satisfies
\[
 e^{gC_\delta((s,\theta),(u,\theta))}\le c_Md^{-g}.
\]
The scaled jets change the covariance bounds by $O_M(1)$,
by~\eqref{eq:turn-scaled-covariances}.
Take independent centered Gaussian fields $X_\varepsilon,Y_\varepsilon$
with covariance kernels
\[
 K_\varepsilon^{(j)}(z)
   =\int_1^{1/\varepsilon}
         \prod_{i=1}^j(1-v|z_i|)_+\,\frac{dv}{v},
                  \qquad j=1,2.
\]
These mixtures of products of interval autocorrelations are positive
definite and satisfy, on bounded sets,
\[
 K_\varepsilon^{(j)}(z)
       =\log^+\frac1{\varepsilon+|z|}+O(1),\qquad j=1,2.
\]
Equations~\eqref{eq:cells-pair-covariances} therefore allow comparison
with $\gamma X_\varepsilon(x)+\gamma Y_\varepsilon(y,x)$ plus an
independent Gaussian of variance $4g\log(1/d)$.
The finitely many macroscopic shells use bounded coarse variance.
Define
\begin{align*}
 M_\varepsilon^{(1)}
   &=\int_0^1 e^{\gamma X_\varepsilon(x)
                       -g\log(1/\varepsilon)/2}\,dx,\\
 M_\varepsilon^{(2)}
   &=\int_{[0,1]^2}
        e^{\gamma X_\varepsilon(x)+\gamma Y_\varepsilon(u,x)
                       -g\log(1/\varepsilon)}\,du\,dx.
\end{align*}
Subdivide the line into $\varepsilon$-cells. Concave comparison and
subadditivity give
\begin{equation}\label{eq:cells-fine-line}
 \E[(M_\varepsilon^{(1)})^{q_0}]
 \le c\varepsilon^{-1+q_0+gq_0(1-q_0)/2}
 =c\varepsilon^{Aq_0}.
\end{equation}
For $|x-x'|\le\varepsilon$,
\[
 K_\varepsilon^{(1)}(x-x')\ge\log(1/\varepsilon)-c,\qquad
 K_\varepsilon^{(2)}(u-u',x-x')
             \ge K_\varepsilon^{(1)}(u-u')-c.
\]
Angular subdivision, comparison and~\eqref{eq:cells-fine-line} yield
\begin{equation}\label{eq:cells-fine-pair}
 \E[(M_\varepsilon^{(2)})^{q_0}]
 \le c\varepsilon^{-1+q_0+gq_0(1-q_0)/2}
                              \E[(M_\varepsilon^{(1)})^{q_0}]
 \le c\varepsilon^{2Aq_0}.
\end{equation}
Since $0<b<q_0<1$, Jensen's inequality gives
$\E[(M_\varepsilon^{(2)})^b]\le c\varepsilon^{2Ab}$.
Bounded reference densities and the front radial averaging measure
only change the constants.

Restore the two lengths $d$, the multiplier $d^{-g}$ and the
coarse Gaussian. Summing over the angular arcs gives, for each
shell $S_d$,
\begin{align}
 \E[Z_\delta^{(2)}(S_d)^b]
 &\le c_M d^{-1+(2-g)b+2gb(1-b)}(\delta/d)^{2Ab}
       \notag\\
 &=c_M d^{1-d_\gamma}(\delta/d)^{2Ab}.
       \label{eq:cells-pair-shell-rate}
\end{align}
In the core, $d\asymp_M\delta$ and each of the four covariances
is at least $\log(1/d)-c_M$. Comparison with the coarse constant
alone gives the same bound. Direct calculation gives
\[
 2Ab-(1-d_\gamma)=\frac{A^2}{2g}>0.
\]
Subadditivity over the shells now gives
\[
 \E[Z_\delta^{(2)}(K_1)^b]
 \le c_M\delta^{1-d_\gamma}
     \sum_{j\ge0}2^{-j(2Ab-(1-d_\gamma))}
 \le c_M\delta^{1-d_\gamma}.
\]
For the remaining term in~\eqref{eq:turn-pair-majorant},
equations~\eqref{eq:turn-envelope-ftc} and~\eqref{eq:turn-density-derivatives} give
\[
 \E\left[\left(\delta\int_\T F_{\delta,M}\,d\theta\right)^b\right]
 \le\left(\delta\E\int_\T F_{\delta,M}\,d\theta\right)^b
 \le c_M\delta^b\le c_M\delta^{1-d_\gamma},\qquad
 b-(1-d_\gamma)=\frac{6-g}{8}>0.
\]
\end{proof}

\subsection{The field near a marked point}
\label{app:cells-marked}

Fix a compact rectangle $Q$ in an interior cylinder chart and write
$y=(t,\theta)$ and $dy=dt\,d\theta$. Let $B\subset\mathbb R^2$ be a
closed rectangle containing zero in its interior. For an integer $k\ge0$,
put $E_B=\{u\in C^k(B):u(0)=0\}$ and $L=\log(1/\delta)$.
Recall the convolution kernel $G$ from Appendix~\ref{app:weak-derivative-low}.
Set $b(z)=G(z)-G(0)$, and let $h^\circ$ be the centered smooth Gaussian field
with $h^\circ(0)=0$ and covariance
\begin{equation}\label{eq:cells-tangent-covariance}
 \E[h^\circ(z)h^\circ(z')]=G(z-z')-G(z)-G(z')+G(0).
\end{equation}
It is the scale-one convolution of a whole-plane GFF, with its value
at zero subtracted. For $W_\delta=\alpha h_\delta$, $0<\alpha<2$, define
\[
 \begin{gathered}
 Z_{\alpha,\delta}(y)
 =e^{\alpha h_\delta(y)-\alpha^2\Var h_\delta(y)/2},\qquad
 \xi_\delta(y)=h_\delta(y)-\alpha\Var h_\delta(y),\\
 I_{\delta,y}(z)=h_\delta(y+\delta z)-h_\delta(y).
 \end{gathered}
\]
Thus $Z_{\gamma,\delta}=Z_\delta$ and
$Z_{\alpha,\delta}(y)\,dy=e^{2t}\mu_{\alpha,\delta}(dy)$.
For a bounded continuous function
$\Phi:Q\times\mathbb R\times E_B\to\mathbb R$ supported on $|x|\le C$
for some $C<\infty$, set
\[
 c_{\alpha,\Phi}(y)=\frac1{\sqrt{2\pi}}
       \int_{\mathbb R}\E[\Phi(y,x,h^\circ+\alpha b)]\,dx.
\]

\begin{lemma}\label{lem:cells-marked-window}
For every $f\in C(Q)$,
\begin{equation}\label{eq:cells-marked-window}
 \sqrt L\int_Q f(y)Z_{\alpha,\delta}(y)
       \Phi(y,\xi_\delta(y),I_{\delta,y})\,dy
 \xrightarrow{L^1(\Pp)}
 \int_Q f(y)c_{\alpha,\Phi}(y)e^{2t}\mu_\alpha(dy).
\end{equation}
\end{lemma}

\begin{proof}
In the chart the covariance of $h$ is
$\log(1/|y-y'|)$ plus a smooth function. Its diagonal regular part
is $t$, by~\eqref{eq:pre-covariance}. Convolution and rescaling give
\begin{align}
 \Var h_\delta(y)&=L+t+G(0)+o(1),\label{eq:cells-center-variance}\\
 \operatorname{Cov}(I_{\delta,y}(z),h_\delta(y))&\longrightarrow b(z),
 \notag\\
 \operatorname{Cov}(I_{\delta,y}(z),I_{\delta,y}(z'))
 &\longrightarrow\E[h^\circ(z)h^\circ(z')].
 \label{eq:cells-window-covariance}
\end{align}
The errors converge to zero uniformly in $y\in Q$ and in every fixed
derivative order in $z,z'$. In particular the increment laws are tight
in $C^k(B)$.

Choose
\[
 1<p<\min(2,4/\alpha^2),\qquad
 \zeta_2(\alpha,p)=2p-\frac{\alpha^2p(p-1)}2>2,
 \qquad D>\frac{p}{2(\zeta_2(\alpha,p)-2)}.
\]
For $\epsilon\in(0,1)$, partition $Q$ into complete squares $S$
of side $l=L^{-D}$ and retain their concentric
$(1-\epsilon)$-interiors $S^\circ_\epsilon$.
For every measurable set $A\subset Q$, Gaussian tilting gives
\begin{equation}\label{eq:cells-strip-bound}
 \sqrt L\,\E\int_A Z_{\alpha,\delta}(y)
                 \mathbf1_{\{|\xi_\delta(y)|\le C\}}\,dy
 \le c_C|A|.
\end{equation}
Since $|Q\setminus\bigcup_S S^\circ_\epsilon|\le c(\epsilon+l)$,
the discarded integral has $L^1$ norm at most $c(\epsilon+l)$.
The domain Markov decomposition~\cite[Section~2.6]{Sheff} writes the
field as a harmonic field and independent Dirichlet GFFs in the squares,
independent of the harmonic field. Let $\mathcal F_{\rm H}$ be the sigma-field
generated by the harmonic field. Write $h_\delta=A+F$ on each square, with
$A$ and $F$ the mollified harmonic and Dirichlet parts. At a retained
centre $y$, put
\[
 \begin{gathered}
 v=\Var A(y),\qquad s^2=\Var F(y),\\
 J_A(z)=A(y+\delta z)-A(y),\qquad
 J_F(z)=F(y+\delta z)-F(y).
 \end{gathered}
\]
Interior Green-function bounds and Sobolev's inequality give
\begin{equation}\label{eq:cells-harmonic-bounds}
 \begin{gathered}
 v=O_\epsilon(\log L),\qquad s^2=L+O_\epsilon(\log L),\\
 \sup_y\E\!\left[(1+e^{\alpha A(y)-\alpha^2v/2})
                       \|J_A\|_{C^k(B)}^2\right]
       \le c_{\epsilon,k}(\delta/l)^2\longrightarrow0.
 \end{gathered}
\end{equation}
Indeed, a covariance derivative of total order $j\ge1$ is
$O_\epsilon(l^{-j})$; rescaling contributes $\delta^j$, also to
the mean under the harmonic Wick tilt.

Put $b_F(z)=\operatorname{Cov}(J_F(z),F(y))$. Equations
\eqref{eq:cells-window-covariance}--\eqref{eq:cells-harmonic-bounds}
give $b_F\to b$ and the covariance limit~\eqref{eq:cells-tangent-covariance}.
Under the tilt $e^{\alpha F(y)-\alpha^2s^2/2}$, conditioning on
$\xi_\delta(y)=x$ and $\mathcal F_{\rm H}$ gives the mean and covariance of $J_F$:
\begin{equation}\label{eq:cells-fine-regression}
 \alpha b_F+\frac{x-A(y)+\alpha v}{s^2}b_F,
 \qquad
 \operatorname{Cov}(J_F)-\frac{b_F\otimes b_F}{s^2}.
\end{equation}
Under the harmonic Wick tilt, $A(y)-\alpha v$ is centered normal of
variance $v=O_\epsilon(\log L)$. Hence, uniformly on retained centres,
\[
 \sup_{|x|\le C}\E\left[
 e^{\alpha A(y)-\alpha^2v/2}
 \left|\frac{\sqrt L}{\sqrt{2\pi s^2}}
  e^{-(x-A(y)+\alpha v)^2/(2s^2)}
        -\frac1{\sqrt{2\pi}}\right|\right]\longrightarrow0.
\]
The density factor is bounded. Gaussian regression, tightness in
$C^k(B)$ and bounded continuity of $\Phi$ yield
\begin{equation}\label{eq:cells-conditional-mean}
 \sup_y\E\left[
 \left|\sqrt L\,\E\!\left[
 Z_{\alpha,\delta}(y)\Phi(y,\xi_\delta(y),I_{\delta,y})
                \mid\mathcal F_{\rm H}\right]
 -c_{\alpha,\Phi}(y)e^{\alpha A(y)-\alpha^2v/2}\right|\right]
 \longrightarrow0,
\end{equation}
where the supremum is over retained centres.

The planar moment bound, rescaling and covariance comparison
\cite[Propositions~3.3 and 3.5]{RobV} give
\begin{equation}\label{eq:cells-square-moment}
 \E\!\left[\left(\int_S Z_{\alpha,\delta}(y)\,dy\right)^p\right]
 \le c_p l^{\zeta_2(\alpha,p)},\qquad \delta\le l.
\end{equation}
If $y_S$ is the lower-left corner of $S$, then after $y=y_S+lx$ the covariance is
$\log(1/l)+\log(1/(|x-x'|\vee(\delta/l)))+O(1)$.
The first term contributes $l^{-\alpha^2p(p-1)/2}$ and the
rescaled mass has bounded $p$th moment.
Set
\[
 Y_S=\sqrt L\int_{S^\circ_\epsilon}f(y)Z_{\alpha,\delta}(y)
                 \Phi(y,\xi_\delta(y),I_{\delta,y})\,dy.
\]
Conditional on $\mathcal F_{\rm H}$, these variables are independent.
Symmetrization and $p\le2$ give
\begin{equation}\label{eq:cells-square-concentration}
 \E\left|\sum_S\{Y_S-\E[Y_S\mid\mathcal F_{\rm H}]\}\right|^p
 \le c_p\sum_S\E|Y_S|^p
 \le c_p L^{p/2}l^{\zeta_2(\alpha,p)-2}.
\end{equation}
The same bound without $L^{p/2}$ holds for the unmarked integral
tested against $f c_{\alpha,\Phi}$. Equations
\eqref{eq:cells-strip-bound}, \eqref{eq:cells-conditional-mean} and
\eqref{eq:cells-square-concentration} give
\[
 \begin{aligned}
 &\left\|\sqrt L\int_Q fZ_{\alpha,\delta}
       \Phi(y,\xi_\delta(y),I_{\delta,y})\,dy
       -\int_Q f c_{\alpha,\Phi}e^{2t}\,d\mu_{\alpha,\delta}\right\|_1\\
 &\qquad\le c(\epsilon+l)+o_\epsilon(1)
             +c_\epsilon L^{1/2}l^{(\zeta_2(\alpha,p)-2)/p}.
 \end{aligned}
\]
Let $\delta\downarrow0$ and then $\epsilon\downarrow0$.
The coefficient $c_{\alpha,\Phi}$ is continuous by dominated convergence,
and $\E\mu_\alpha(\partial Q)=0$; Proposition~\ref{prop:pre-subcritical}
therefore gives~\eqref{eq:cells-marked-window}.

\end{proof}

For $0<\alpha_1,\alpha_2<2$ and $0<\tau<1$, define
\begin{equation}\label{eq:cells-two-scale-weight}
 \begin{split}
 \bar\alpha&=\tau\alpha_1+(1-\tau)\alpha_2,\\
 W_\delta(y)&=\alpha_2h_\delta(y)
                 +(\alpha_1-\alpha_2)h_{\delta^\tau}(y),\\
 m^W_\delta(y)&=\operatorname{Cov}(h_\delta(y),W_\delta(y)),\qquad
 Z_\delta^W(y)=e^{W_\delta(y)-\Var W_\delta(y)/2}.
 \end{split}
\end{equation}
In the next lemma the mark is $\xi_\delta=h_\delta-m^W_\delta$;
$I_{\delta,y}$ and $c_{\alpha_2,\Phi}$ retain their preceding meanings.

\begin{lemma}\label{lem:cells-two-scale-window}
For every $f\in C(Q)$,
\begin{equation}\label{eq:cells-two-scale-window}
 \sqrt L\int_Q f(y)Z_\delta^W(y)
              \Phi(y,\xi_\delta(y),I_{\delta,y})\,dy
 \xrightarrow{L^1(\Pp)}
 \int_Q f(y)c_{\alpha_2,\Phi}(y)e^{2t}\mu_{\alpha_1}(dy).
\end{equation}
\end{lemma}

\begin{proof}
Write $d=|y-y'|$. Convolution of the logarithmic covariance gives
\begin{align}
 \operatorname{Cov}(W_\delta(y),W_\delta(y'))
 ={}&\alpha_1^2\log^+\frac1{d\vee \delta^\tau}\notag\\
 &+\alpha_2^2\left(\log^+\frac1{d\vee\delta}
                   -\log^+\frac1{d\vee \delta^\tau}\right)+O(1),
 \label{eq:cells-two-scale-covariance}
\end{align}
uniformly in $y,y'\in Q$; the mixed convolution has cutoff $\delta^\tau$.
Let $\alpha_+=\max(\alpha_1,\alpha_2)$ and choose
\[
 1<p<\min(2,4/\alpha_+^2),\qquad
 D>\frac{p}{2(\zeta_2(\alpha_+,p)-2)},\qquad l=L^{-D}.
\]
For fixed $\epsilon\in(0,1)$, use the preceding square decomposition;
both convolution kernels lie inside each retained square.
Covariance comparison yields
\[
 \E\!\left[\left(\int_S Z_\delta^W(y)\,dy\right)^p\right]
 \le c_p l^{\zeta_2(\alpha_+,p)},\qquad \delta\le \delta^\tau\le l.
\]
Then~\eqref{eq:cells-square-concentration} applies with $\alpha_+$.

Write $A^{\rm H}_\delta,A^{\rm H}_{\delta^\tau}$ for the harmonic values and
$W^{\rm H}=\alpha_2A^{\rm H}_\delta+(\alpha_1-\alpha_2)A^{\rm H}_{\delta^\tau}$.
Under its Wick tilt,
$A^{\rm H}_\delta-\operatorname{Cov}(A^{\rm H}_\delta,W^{\rm H})$ is centered
normal of variance $O_\epsilon(\log L)$.
The harmonic increments satisfy~\eqref{eq:cells-harmonic-bounds}, and
\[
 \begin{aligned}
 \operatorname{Cov}(I_{\delta,y},h_{\delta^\tau}(y))
       &=O_{C^k(B)}(\delta^{1-\tau}),\\
 \operatorname{Cov}(I_{\delta,y},W_\delta(y))
       &=\alpha_2b+o_{C^k(B)}(1).
 \end{aligned}
\]
In~\eqref{eq:cells-fine-regression}, replace $\alpha b_F$ by
$\alpha_2b+o(1)$ and $x-A(y)+\alpha v$ by
$x-A^{\rm H}_\delta+\operatorname{Cov}(A^{\rm H}_\delta,W^{\rm H})$.
Thus~\eqref{eq:cells-conditional-mean} holds with coefficient
$c_{\alpha_2,\Phi}$ and weight $e^{W^{\rm H}-\Var W^{\rm H}/2}$.

Set
$D^{\rm H}=(\alpha_1-\alpha_2)(A^{\rm H}_{\delta^\tau}-A^{\rm H}_\delta)$.
Gaussian exponential moments and the interior derivative bound give
\[
 \begin{aligned}
 \Var D^{\rm H}&\le c_\epsilon(\delta^\tau/l)^2,\\
 \E\left|e^{W^{\rm H}-\Var W^{\rm H}/2}
       -e^{\alpha_1A^{\rm H}_\delta
                -\alpha_1^2\Var A^{\rm H}_\delta/2}\right|
 &\le\bigl(e^{\Var D^{\rm H}}-1\bigr)^{1/2}\longrightarrow0.
 \end{aligned}
\]
The estimates are uniform on retained centres. Apply
\eqref{eq:cells-square-concentration} to $Z_\delta^W$ and
$Z_{\alpha_1,\delta}$, then Proposition~\ref{prop:pre-subcritical}, to obtain
\eqref{eq:cells-two-scale-window}.
\end{proof}

For either $W_\delta=\alpha h_\delta$ or the field in
\eqref{eq:cells-two-scale-weight}, let $\Pp^W_{\delta,y,x}$ be the
Gaussian law obtained by tilting by $Z_\delta^W(y)$ and conditioning on
$h_\delta(y)=m^W_\delta(y)+x$, and write $\E^W_{\delta,y,x}$ for expectation
under this law. For smooth test functions $u,v$, write
$h(u)=\langle h,u\rangle$ and $C_{\delta,y}(u)=
\operatorname{Cov}(h(u),h_\delta(y))$. Its mean and covariance are
\begin{align}
 \E^W_{\delta,y,x}h(u)
 &=\operatorname{Cov}(h(u),W_\delta(y))
       +\frac{x\,C_{\delta,y}(u)}{\Var h_\delta(y)},\notag\\
 \operatorname{Cov}^W_{\delta,y,x}(h(u),h(v))
 &=\operatorname{Cov}(h(u),h(v))
       -\frac{C_{\delta,y}(u)C_{\delta,y}(v)}{\Var h_\delta(y)}.
 \label{eq:cells-rooted-law}
\end{align}
For any nonnegative measurable functional $R_\delta(y,h)$,
\begin{equation}\label{eq:cells-marked-loss}
 \begin{split}
 &\sqrt L\,\E\int_Q Z_\delta^W(y)
    \mathbf1_{\{|\xi_\delta(y)|\le C\}}R_\delta(y,h)\,dy\\
 &\quad=\int_Q\int_{-C}^C
  \frac{\sqrt L\,e^{-x^2/(2\Var h_\delta(y))}}
       {\sqrt{2\pi\Var h_\delta(y)}}
       \E^W_{\delta,y,x}[R_\delta(y,h)]\,dx\,dy .
 \end{split}
\end{equation}
In particular, $\sup_{y,|x|\le C}\E^W_{\delta,y,x}R_\delta\le\varepsilon$
bounds the left-hand side by $c_C\varepsilon$.

For the two-scale weight, put
\[
 G_1=\int_{\mathbb R^2}(\rho\otimes\psi)(z)\log(1/|z|)\,dz,
 \qquad
 v_W=\tau\alpha_1^2+(1-\tau)\alpha_2^2.
\]
Rescaling the mixed covariance at scale $\delta^\tau$ gives
\begin{equation}\label{eq:cells-two-scale-center}
 \begin{split}
 m^W_\delta(y)&=\bar\alpha L+\alpha_1t
          +\alpha_2G(0)+(\alpha_1-\alpha_2)G_1+o(1),\\
 \Var W_\delta(y)&=v_WL+O(1).
 \end{split}
\end{equation}
The errors are uniform on $Q$. For $\delta\le d\le d_0<1$ put
$s=\log(1/d)$. Equations~\eqref{eq:cells-rooted-law} and
\eqref{eq:cells-two-scale-covariance} imply, uniformly for $|x|\le C$,
\begin{equation}\label{eq:cells-two-scale-coarse}
 \begin{split}
 \E^W_{\delta,y,x}h_d(y)
   &=\alpha_1\min(s,\tau L)
      +\alpha_2(s-\tau L)_++O_C(1),\\
 \Var^W_{\delta,y,x}h_d(y)
   &\le c\{1+\min(s,L-s)\}.
 \end{split}
\end{equation}
Indeed, $\Var h_d(y)=s+O(1)$ and
$\operatorname{Cov}(h_d(y),h_\delta(y))=s+O(1)$ give
\[
 \Var^W_{\delta,y,x}h_d(y)=s-\frac{s^2}{L}+O(1)
          \le \min(s,L-s)+O(1).
\]
At $d=\delta^\tau$, Gaussian tails imply, for every $\varepsilon>0$,
\begin{equation}\label{eq:cells-coarse-restriction}
 \sup_{\substack{y\in Q\\|x|\le C}}
 \Pp^W_{\delta,y,x}\!\left(
 |h_{\delta^\tau}(y)-\alpha_1\Var h_{\delta^\tau}(y)|
                  >\varepsilon L\right)\longrightarrow0.
\end{equation}
On $|\xi_\delta|\le C$ and the complementary event,
\begin{equation}\label{eq:cells-two-scale-density-cap}
 \sqrt L\,Z_\delta^W(y)
 \le c_C\sqrt L\,
       \delta^{-v_W/2-|\alpha_1-\alpha_2|\varepsilon}.
\end{equation}
Indeed,
\[
 \begin{aligned}
 h_\delta&=\bar\alpha L+O_C(1),&
 |h_{\delta^\tau}-\alpha_1\tau L|&\le\varepsilon L+O(1),\\
 W_\delta&\le v_WL+|\alpha_1-\alpha_2|\varepsilon L+O_C(1).
 \end{aligned}
\]

Finally, suppose $\gamma\bar\alpha-\gamma^2/2=1$ and
$\eta=\kappa\delta$ for a fixed $\kappa>0$. Define
\[
 c_\gamma^W(y)=
 \gamma\{\alpha_1t+\alpha_2G(0)+(\alpha_1-\alpha_2)G_1\}
       -\frac{\gamma^2}{2}\{t+G(0)\}.
\]
Uniformly on every fixed rescaled window,
\begin{equation}\label{eq:cells-balanced-profile}
 \eta Z_\delta(y+\delta z)
 =\kappa\exp\{c_\gamma^W(y)+\gamma \xi_\delta(y)
                       +\gamma I_{\delta,y}(z)+o(1)\}.
\end{equation}
For a single charge take $\alpha_1=\alpha_2=
\gamma/2+1/\gamma$, so $c_\gamma^W(y)=t+G(0)$.
At $\gamma=\sqrt2$, choose
$\alpha_1<\sqrt2<\alpha_2<2$ and
$\tau=(\alpha_2-\sqrt2)/(\alpha_2-\alpha_1)$.
Then $m^W_\delta-\sqrt2\Var h_\delta=O(1)$, while the limiting
microscopic field is $h^\circ+\alpha_2b$.

\subsection{Localization under a marked centre}
\label{app:cells-rooted-tails}

For $\sqrt2\le\gamma<2$, use the weight $W_\delta$ from
Section~\ref{sec:cells-peaks} and the Gaussian laws
$\Pp^W_{\delta,y,x}$ defined by~\eqref{eq:cells-rooted-law}.
Fix a rectangle $Q\Subset K_1^\circ\times\T$ and $C,M>0$.
Throughout this subsection, $y=(t_0,\theta_0)\in Q$, and
$\sup_{y,x}$ means $y\in Q$, $|x|\le C$.
Put
\[
 T_{\delta,y}=\{s:|s-t_0|\le M\delta\},\qquad
 M_{\delta,y}(\theta)=\sup_{s\in T_{\delta,y}}Z_\delta(s,\theta).
\]
For a radial set $E\subset K_1$, define
\[
 H_{\delta,E}(\theta)
 =\int_E Z_\delta(u,\theta)
                (1+\delta|\partial_\theta h_\delta(u,\theta)|)\,du,
 \qquad H_\delta=H_{\delta,K_1}.
\]
Fix $b_0,B>0$ and an integer $j\ge0$. Angular distances are circular distances.

\begin{lemma}\label{lem:cells-rooted-tails}
The angular and radial tails satisfy
\begin{align}
 &\lim_{N\to\infty}\limsup_{\delta\downarrow0}
 \sup_{y,x}\Pp^W_{\delta,y,x}\left\{
  \int_{|\theta-\theta_0|_\T>N\delta}
       M_{\delta,y}(1+H_\delta)\,d\theta>b_0\right\}=0,
       \label{eq:cells-rooted-outer}\\
 &\lim_{N\to\infty}\limsup_{\delta\downarrow0}
 \sup_{y,x}\Pp^W_{\delta,y,x}\left\{
  \int_\T M_{\delta,y}
       H_{\delta,\{|u-t_0|>N\delta\}}\,d\theta>b_0\right\}=0.
       \label{eq:cells-rooted-back}
\end{align}
\begin{equation}\label{eq:cells-rooted-back-jets}
 \lim_{N\to\infty}\limsup_{\delta\downarrow0}
 \sup_{y,x}\Pp^W_{\delta,y,x}\left\{
 \sup_{|\theta-\theta_0|_\T\le B\delta}
 \int_{\substack{u\in K_1\\|u-t_0|>N\delta}}
       \sum_{i=0}^j|\delta^i\partial_\theta^iZ_\delta(u,\theta)|\,du
       >b_0\right\}=0.
\end{equation}
Moreover,
\begin{multline}\label{eq:cells-rooted-baseline}
 \lim_{\delta\downarrow0}\sup_{y,x}\Pp^W_{\delta,y,x}
 \left\{
 \delta\sup_{\theta\in\T}\int_{K_1}Z_\delta(u,\theta)\,du
 \right.\\
 \left.
 {}+\int_{T_{\delta,y}\times\T}Z_\delta(s,\theta)
       (1+\delta|\partial_\theta h_\delta(s,\theta)|)
                         \,ds\,d\theta>b_0
 \right\}=0.
\end{multline}
The sleeve loads are tight:
\begin{equation}\label{eq:cells-rooted-sleeve}
 \lim_{R\to\infty}\limsup_{\delta\downarrow0}
 \sup_{y,x}\Pp^W_{\delta,y,x}
       \left\{\int_\T M_{\delta,y}(\theta)\,d\theta>R\right\}=0.
\end{equation}
\end{lemma}

\begin{proof}
Write $g=\gamma^2$. Use dyadic scales $d\in[\delta,d_0]$, with fixed
small $d_0$, a core of radius $O_M(\delta)$, and finitely many
macroscopic charts. For $p\in K_1\times\T$, set
\[
 V_d=\Var h_d(y),\qquad
 F_d(p)=h_\delta(p)-h_d(y).
\]
On a chart where $|p-y|\asymp d$, convolution of the logarithmic
kernel~\eqref{eq:pre-log-bound} gives
\begin{align*}
 \operatorname{Cov}(h_d(y),h_\delta(y))&=V_d+O(1),&
 \operatorname{Cov}(F_d(p),h_\delta(y))&=O(1),\\
 \operatorname{Cov}(F_d(p),h_d(y))&=O(1),&
 \operatorname{Cov}(F_d(p),F_d(p'))
   &=\log^+\frac d{\delta+|p-p'|}+O(1).
\end{align*}
The conditional covariance has the same bound, and the conditional
mean is bounded. For the two-scale tilt, also
\[
 \operatorname{Cov}(F_d(p),h_{\delta^\tau}(y))=O(1).
\]
Fine fields on charts of radii $d,l$ with $l\ge4d$ have bounded
cross covariance. On each chart,
\[
 Z_\delta(p)=e^{\gamma h_d(y)-gV_d/2}
  e^{\gamma F_d(p)-g\Var F_d(p)/2-g\operatorname{Cov}(h_d(y),F_d(p))}.
\]
Each fixed scaled jet has bounded conditional mean, variance and
covariance with the fine fields. The bounds
\[
 |z|^m\le c_m(e^z+e^{-z}),\qquad m\ge0,
\]
and~\eqref{eq:turn-envelope-ftc} therefore include finitely many
scaled jets and a cutoff-sleeve supremum in the same comparisons.

First suppose $\gamma>\sqrt2$, and put
\[
 A=\frac{(\gamma-\sqrt2)^2}{2},\qquad
 q_0=\frac{\sqrt2}{\gamma}.
\]
Apply~\eqref{eq:cells-two-scale-coarse} with $\alpha_1=\alpha_2=\alpha_\gamma$.
Since $\gamma\alpha_\gamma-g/2=1$, for $e>0$ and $D>1$ define
$\mathcal E_D$ by the bounds, at all dyadic scales,
\begin{equation}\label{eq:cells-rooted-barrier}
 e^{\gamma h_d(y)-gV_d/2}
 \le Dd^{-1}\min\{(d/\delta)^e,d^{-e}\}.
\end{equation}
Gaussian tails give
\[
 \sup_{\delta,y,x}\Pp^W_{\delta,y,x}(\mathcal E_D^c)
 \le c_e\sum_{n\ge0}\exp\left\{-c_e
                 \frac{(\log D+en)^2}{1+n}\right\}
 \xrightarrow[D\to\infty]{}0.
\]

Let $\varepsilon=\delta/d$. Equation~\eqref{eq:cells-fine-line}
and covariance comparison give, for a fine line mass
$J_\varepsilon$ on a bounded interval,
\begin{equation}\label{eq:cells-rooted-fine-line}
 \E^W_{\delta,y,x}[J_\varepsilon^{q_0}]
 \le c\varepsilon^{-1+q_0+gq_0(1-q_0)/2}
 =c\varepsilon^{Aq_0}.
\end{equation}
On a front--back chart, let $J^{(2)}_\varepsilon$ integrate the two fine densities
against normalized angular--radial measure, including the front
sleeve measure and the scaled jets above. The shell decomposition in
\eqref{eq:cells-pair-covariances}--\eqref{eq:cells-pair-shell-rate},
with exponent $q_0/2$, gives
\begin{equation}\label{eq:cells-rooted-fine-pair}
 \begin{aligned}
 \E^W_{\delta,y,x}[(J^{(2)}_\varepsilon)^{q_0/2}]
 &\le c\sum_{\substack{\varepsilon\le a\le1\\a\text{ dyadic}}}
 a^{-1+(2-g)q_0/2+gq_0(1-q_0/2)}(\varepsilon/a)^{Aq_0}\\
 &\le c(1+|\log\varepsilon|)\varepsilon^{Aq_0}.
 \end{aligned}
\end{equation}
The sum includes the cutoff core; its exponent satisfies
\[
 -1+(2-g)q_0/2+gq_0(1-q_0/2)=Aq_0.
\]

Put $\Theta_d=\{\theta\in\T:d\le|\theta-\theta_0|_\T<2d\}$ and
$S_l=\{u\in K_1:l\le|u-t_0|<2l\}$. Equations
\eqref{eq:cells-rooted-barrier}--\eqref{eq:cells-rooted-fine-pair} give
\[
 \begin{aligned}
 &\E^W_{\delta,y,x}\!\left[\mathbf1_{\mathcal E_D}
       \left(\int_{\Theta_d}M_{\delta,y}\,d\theta\right)^{q_0}\right]
 \le cD^{q_0}(\delta/d)^{(A-e)q_0},\\
 &\E^W_{\delta,y,x}\!\left[\mathbf1_{\mathcal E_D}
       \left(\int_{\Theta_d}M_{\delta,y}
          H_{\delta,\{|u-t_0|\le4d\}}\,d\theta\right)^{q_0/2}\right]\\
 &\hspace{30mm}\le cD^{q_0}(1+\log(d/\delta))
                      (\delta/d)^{(A-e)q_0}.
 \end{aligned}
\]
For $l\ge4d$, partition $\Theta_d$ into $O(d/\delta)$ intervals of
length $\delta$. The back covariance on each interval dominates
a radial line covariance, so subadditivity gives
\[
 \begin{aligned}
 &\E^W_{\delta,y,x}\!\left[\mathbf1_{\mathcal E_D}
       \left(\int_{\Theta_d}M_{\delta,y}
                                 H_{\delta,S_l}\,d\theta\right)^{q_0}\right]\\
 &\quad\le cD^{2q_0}(d/\delta)^{eq_0}(l/\delta)^{eq_0}
       \frac d\delta(\delta/d)^{q_0+gq_0(1-q_0)/2}
                         (\delta/l)^{Aq_0}\\
 &\quad=cD^{2q_0}(\delta/d)^{(A-e)q_0}
                         (\delta/l)^{(A-e)q_0}.
 \end{aligned}
\]
On the cutoff core take $d\asymp_M\delta$; the fine variances are bounded.
For the radial-jet supremum, the angular fundamental theorem adds
one scaled jet and a reference measure of mass $O_B(1)$.
Choose $0<e<A$ and put $\beta_0=(A-e)q_0>0$. Then
\[
 \begin{aligned}
 &\sum_{d>N\delta}(1+\log(d/\delta))(\delta/d)^{\beta_0}
 +\sum_{\max(d,l)>N\delta}(\delta/d)^{\beta_0}(\delta/l)^{\beta_0}\\
 &\qquad\le c_{\beta_0}(1+\log N)N^{-\beta_0}
                  \xrightarrow[N\to\infty]{}0.
 \end{aligned}
\]
Markov's inequality, followed by $N\to\infty$ and $D\to\infty$,
proves~\eqref{eq:cells-rooted-outer}--\eqref{eq:cells-rooted-back-jets}.

At $\gamma=\sqrt2$, put $t_d=\log(1/d)$ and
$k_d=\log(d/\delta)$. Equation~\eqref{eq:cells-two-scale-coarse} gives
\[
 \E^W_{\delta,y,x}h_d(y)-\sqrt2t_d
 =\begin{cases}
   -(\sqrt2-\alpha_1)t_d+O_C(1),&t_d\le\tau L,\\
   -(\alpha_2-\sqrt2)(L-t_d)+O_C(1),&t_d\ge\tau L.
  \end{cases}
\]
Thus this difference is at most $-c_0\min(t_d,k_d)+O_C(1)$,
where $c_0=\min\{\sqrt2-\alpha_1,\alpha_2-\sqrt2\}>0$.
The variance bound is unchanged. Hence, for some $c>0$, the
events $\mathcal E_D$ may now be chosen so that
\begin{equation}\label{eq:cells-critical-barrier}
 d\,e^{\gamma h_d(y)-gV_d/2}\le D w_d,\qquad
 w_d=e^{-c\min(t_d,k_d)}.
\end{equation}
Choose $1/3<p_1<1/2$. The rescaled estimate
\eqref{eq:turn-pair-shell}, with $\gamma=\sqrt2$, gives
\[
 \E^W_{\delta,y,x}[(J^{(2)}_\varepsilon)^{p_1}]
 \le c\sum_{n\ge0}(1+n)^{-3p_1}\le c_{p_1}.
\]
The fine first moments are bounded. Consequently,
\[
 \begin{aligned}
 &\E^W_{\delta,y,x}\!\left[\mathbf1_{\mathcal E_D}
                      \int_{\Theta_d}M_{\delta,y}\,d\theta\right]
                    \le cD w_d,\\
 &\E^W_{\delta,y,x}\!\left[\mathbf1_{\mathcal E_D}
    \left(\int_{\Theta_d}M_{\delta,y}
           H_{\delta,\{|u-t_0|\le4d\}}\,d\theta\right)^{p_1}\right]
                    \le c_{p_1}D^{2p_1}w_d^{2p_1},\\
 &\E^W_{\delta,y,x}\!\left[\mathbf1_{\mathcal E_D}
          \int_{\Theta_d}M_{\delta,y}H_{\delta,S_l}\,d\theta\right]
                    \le cD^2w_dw_l,\qquad l\ge4d.
 \end{aligned}
\]
The first bound also applies to a radial shell with its angular-jet
supremum. For every $r>0$ and $B_0>0$,
\[
 \sum_d w_d^r\le c_r,\qquad
 \sum_{\min(t_d,k_d)>B_0}w_d^r\le c_re^{-crB_0}.
\]
It remains to treat the two ends. On sets separated from $y$, the
conditional field has the realization
\begin{equation}\label{eq:cells-rooted-coupling}
 h_\delta(p)+\operatorname{Cov}(h_\delta(p),W_\delta(y))
 +\frac{\operatorname{Cov}(h_\delta(p),h_\delta(y))}
             {\Var h_\delta(y)}\bigl(x-h_\delta(y)\bigr),
\end{equation}
where the field on the right has its original law. On $|p-y|\ge e^{-B_0}$,
the added field has $C^j$ norm at most
$c_{B_0,j}(1+|h_\delta(y)|/L)=O_{\Pp}(1)$.
For $t_d\le B_0$, both arguments are separated from $y$, and
\eqref{eq:turn-strip-vanishing} and
\eqref{eq:turn-pair-far}--\eqref{eq:turn-pair-shell} make the contributions
vanish. The zero jet coefficient includes the constant term in
$1+\delta|\partial_\theta h_\delta|$.

For $k_d\le B_0$ and $t_l\le B_0$, the front mass is tight by
compact-window convergence. For an integer $j\ge0$, set
\[
 M_\delta^{\rm back}
 =\sup_{|\theta-\theta_0|_\T\le c_{B_0}\delta}
   \int_{K_1\cap\{|u-t_0|\ge e^{-B_0}\}}
     \sum_{i=0}^j|\delta^i\partial_\theta^iZ_\delta(u,\theta)|\,du.
\]
The angular fundamental theorem adds one scaled jet. The comparison above and
Lemma~\ref{lem:turn-chaos-mass} give
\[
 \E[(M_\delta^{\rm back})^r]\le c_{B_0,j,r}L^{-r/2},
 \qquad 0<r<1.
\]
For $0<p'<r<1$, the coupling~\eqref{eq:cells-rooted-coupling}
and H\"older's inequality give
\begin{align*}
 \E^W_{\delta,y,x}[(M_\delta^{\rm back})^{p'}]
 &\le c\E\left[
   \left(e^{c|h_\delta(y)|/L}M_\delta^{\rm back}\right)^{p'}
        \right]\\
 &\le c
 \left(\E e^{cp'r|h_\delta(y)|/((r-p')L)}\right)^{1-p'/r}
 \left(\E[(M_\delta^{\rm back})^r]\right)^{p'/r}
 \le c_{B_0,j,p',r}L^{-p'/2}.
\end{align*}
Thus the front--back product converges to zero in probability.
If $k_d,k_l\le B_0$, both distances are at most $c_Me^{B_0}\delta$.
For $N>c_Me^{B_0}$, the three tail probabilities have limiting upper bound
\[
 c_{b_0,B,j,D}e^{-c'B_0}
       +\sup_{\delta,y,x}\Pp^W_{\delta,y,x}(\mathcal E_D^c)
 \xrightarrow[B_0\to\infty]{}
       \sup_{\delta,y,x}\Pp^W_{\delta,y,x}(\mathcal E_D^c)
 \xrightarrow[D\to\infty]{}0.
\]

For~\eqref{eq:cells-rooted-baseline}, choose $0<e<\min(A,1)$ when
$\gamma>\sqrt2$. The second branch of~\eqref{eq:cells-rooted-barrier}
and~\eqref{eq:cells-critical-barrier} give
\[
 \begin{aligned}
 &\E^W_{\delta,y,x}\!\left[\mathbf1_{\mathcal E_D}
    \int_{|p-y|\asymp d}
        Z_\delta(p)(1+\delta|\partial_\theta h_\delta(p)|)\,dp\right]\\
 &\qquad\le
 \begin{cases}
  cDd^{1-e},&\gamma>\sqrt2,\\
  cDd\,w_d\le cDd,&\gamma=\sqrt2.
 \end{cases}
 \end{aligned}
\]
Summing the shells and then letting $D\to\infty$ yields
\[
 \lim_{a\downarrow0}\limsup_{\delta\downarrow0}\sup_{y,x}
 \Pp^W_{\delta,y,x}\!\left\{
   \int_{|p-y|\le2a}Z_\delta(p)
           (1+\delta|\partial_\theta h_\delta(p)|)\,dp>b_0\right\}=0.
\]
Take $0\le\chi_a\le1$, equal to one on $|p-y|\le a$, supported in
$|p-y|\le2a$, with $|\nabla\chi_a|\le c/a$. The angular fundamental
theorem gives
\[
 \delta\sup_\theta\int_{K_1}\chi_a(u,\theta)Z_\delta(u,\theta)\,du
 \le c(1+\delta/a)\int_{|p-y|\le2a}Z_\delta(p)
                (1+\delta|\partial_\theta h_\delta(p)|)\,dp.
\]
For fixed $a>0$, the coupling~\eqref{eq:cells-rooted-coupling} and
the proof of~\eqref{eq:turn-height-sup} imply
\[
 \lim_{\delta\downarrow0}\sup_{y,x}\Pp^W_{\delta,y,x}\!\left\{
 \delta\sup_\theta\int_{K_1}(1-\chi_a)Z_\delta(u,\theta)\,du>b_0\right\}=0.
\]
For the sleeve outside $|p-y|\le a$,
\[
 \E\int_{(T_{\delta,y}\times\T)\cap\{|p-y|>a\}}
 Z_\delta(p)(1+\delta|\partial_\theta h_\delta(p)|)\,dp
 \le c_M\delta.
\]
The same coupling, followed by $a\downarrow0$, proves
\eqref{eq:cells-rooted-baseline}.

Finally, compact-window Gaussian convergence makes
$\int_{|\theta-\theta_0|\le N\delta}M_{\delta,y}\,d\theta$
tight for each fixed $N$. Combine this with
\eqref{eq:cells-rooted-outer} to obtain
\eqref{eq:cells-rooted-sleeve}.
\end{proof}

\subsection{Realization of a local pulse}\label{app:cells-pulse}

Let $\sqrt2\le\gamma<2$ and retain $Q$ and $\eta=\kappa\delta$
from Section~\ref{sec:cells-peaks}.
For $y=(t_0,\theta_0)\in Q$, put $r_0=e^{-t_0}$.
With $h_0$ and $\Phi_\eta$ from~\eqref{eq:turn-mobility}, set
\[
 u_0(\theta)=a\kappa\int_0^\theta\sin x\,h_0(x)\,dx.
\]
In particular, $u_0(2\pi)=-\pi a\kappa\lambda$.

Use the local coordinates
\[
 u=\frac{r-r_0}{\delta},\qquad v=\frac{\theta-\theta_0}{\delta},
 \qquad
 p_\delta(u,v)=\frac{\eta}{\gamma}
       Z_\delta(-\log(r_0+\delta u),\theta_0+\delta v),
 \qquad u_{*,\delta}=\frac{r_*-r_0}{\delta}.
\]
The identities
\[
 X_r=p_\delta+\eta h_0(\theta),\qquad
 X_\theta=-a\sin\theta+\eta(r-r_*)h_0'(\theta)
                 +\int_{u_{*,\delta}}^u\partial_vp_\delta(w,v)\,dw
\]
give the exact equation
\begin{equation}\label{eq:cells-exact-local-flow}
 \frac{du}{dv}
  =\Phi_1(p_\delta(u,v)+\eta h_0(\theta))
       \left[a\sin\theta-\eta(r-r_*)h_0'(\theta)
              -\int_{u_{*,\delta}}^u\partial_vp_\delta(w,v)\,dw\right].
\end{equation}

\begin{proof}[Proof of Lemma~\ref{lem:cells-pulse-return}]
On compact microscopic windows,
\[
 \frac{-\log(r_0+\delta u)-t_0}{\delta}
          =-\frac{u}{r_0}+O(\delta)
\]
in every fixed finite smooth norm.
Put $\alpha=\alpha_\gamma$ for $\gamma>\sqrt2$ and
$\alpha=\alpha_2$ for $\gamma=\sqrt2$. For a mark $x\in\mathbb R$, set
\[
 f_y(u,v)=(h^\circ+\alpha b)(-u/r_0,v),\qquad
 p(u,v)=\frac\kappa\gamma e^{c_\gamma^W(y)+\gamma x+\gamma f_y(u,v)}.
\]
Equation~\eqref{eq:cells-balanced-profile} and the marked-window lemmas
give the corresponding finite-window limits.

For $U>0$, put
\[
 A_U(v)=\sup_{|u|\le U}p(u,v),\qquad
 H(v)=\int_{\mathbb R}(p(u,v)+|\partial_vp(u,v)|)\,du.
\]
The rooted-tail estimates give, almost surely under either tangent law,
\begin{equation}\label{eq:cells-tangent-integrability}
 \int_{\mathbb R}A_U(v)(1+H(v))\,dv<\infty,
 \qquad \int_{-N}^N H(v)\,dv<\infty
                       \quad(U,N>0).
\end{equation}
For $n\in\mathbb N$, put
$H_n(v)=\int_{-n}^n(p(u,v)+|\partial_vp(u,v)|)\,du$.
Compact-window convergence and
\eqref{eq:cells-rooted-outer}--\eqref{eq:cells-rooted-back-jets} give
\[
 \lim_{B\to\infty}\sup_{n\ge1}\Pp\!\left\{
  \int_{-n}^n A_U(v)(1+H_n(v))\,dv
       +\int_{-N}^N H_n(v)\,dv>B\right\}=0.
\]
Monotone convergence proves~\eqref{eq:cells-tangent-integrability}.

Let $u_*=-\infty$ when $r_*<r_0$ and $u_*=+\infty$ otherwise,
with oriented integrals. Define
\[
 F_y=a\sin\theta_0,\qquad
 Q_p(u,v)=\int_{u_*}^u\partial_vp(w,v)\,dw,
 \qquad b_{p,y}(u,v)=\Phi_1(p(u,v))[F_y-Q_p(u,v)].
\]
Equation~\eqref{eq:cells-tangent-integrability} defines $Q_p$ for
almost every $v$ and, for every $U,N>0$, gives
\[
 \int_{-N}^N\sup_{|u|\le U}
       (|b_{p,y}(u,v)|+|\partial_u b_{p,y}(u,v)|)\,dv<\infty.
\]
The stopped integral equation therefore has a unique solution on
every bounded $v$ interval.

Choose $0<s<1/4$ and a smooth compactly supported function
$0\le\zeta\le1$ whose plateau is long enough that
\[
 \inf_{y\in Q}|F_y|
 \int_{\mathbb R}\frac{s\zeta(v)}{\sqrt{1+s^2\zeta(v)^2}}\,dv
        >2|u_0(2\pi)|+4.
\]
Next choose $U_0>0$ such that
\[
 \sup_\theta|u_0(\theta)|
 +\sup_{y\in Q}|F_y|
       \int_{\mathbb R}\frac{s\zeta(v)}{\sqrt{1+s^2\zeta(v)^2}}\,dv
 +\frac{U_0+1}{8}<U_0-2,
\]
and a smooth function $0\le\phi\le1$, equal to one on
$[-U_0,U_0]$ and supported in $[-U_0-1,U_0+1]$.
Put $p_0(u,v)=s\phi(u)\zeta(v)$. On $|u|\le U_0$ the oriented
primitive of $\phi$ is $u+C_0$, where $|C_0|\le U_0+1$.
The local equation and its integrating factor are
\begin{equation}\label{eq:cells-pulse-identity}
 \begin{aligned}
 u'&=\Phi_1(s\zeta)[F_y-s\zeta'(u+C_0)],\\
 \frac d{dv}\bigl[(u+C_0)\sqrt{1+s^2\zeta^2}\bigr]
      &=F_y\frac{s\zeta}{\sqrt{1+s^2\zeta^2}}.
 \end{aligned}
\end{equation}
Since $\zeta=0$ at both ends, the pulse displacement is
\begin{equation}\label{eq:cells-pulse-displacement}
 F_y\int_{\mathbb R}\frac{s\zeta(v)}{\sqrt{1+s^2\zeta(v)^2}}\,dv.
\end{equation}
The choice of $U_0$ and~\eqref{eq:cells-pulse-identity} keep the
reference trajectory entering at $u_0(\theta_0)$ in $[-U_0+2,U_0-2]$, since
\[
 1-(1+s^2\zeta^2)^{-1/2}\le1-(1+s^2)^{-1/2}<1/8,
 \qquad |C_0|\le U_0+1.
\]
Choose $V$ with $V+u_0(\theta_0)>U_0+2$ for every $y\in Q$.
Then $b_{p_0,y}(V+u_0(\theta_0),v)=0$, so the second pulse path is
constant. Fix $U>V$ so that both paths, including their background
excursions, stay at distance at least two from $\pm U$.

For two profiles $p_1,p_2$, put
\[
 d_{U,y}(p_1,p_2)=\int_{\mathbb R}
       \sup_{|u|\le U}|b_{p_1,y}(u,v)-b_{p_2,y}(u,v)|\,dv.
\]
For a trajectory $u$ and its reference $u_{\rm ref}$, stopped at
$|u|=U$, write $u_{\rm in},u_{{\rm ref},{\rm in}}$ for their incoming values.
The reference drift and Gronwall's inequality give
\[
 \begin{aligned}
 \sup_{y\in Q}\int_{\mathbb R}\sup_{|u|\le U}
                 |\partial_u b_{p_0,y}(u,v)|\,dv&<\infty,\\
 \sup_v|u(v)-u_{\rm ref}(v)|
 &\le C_Q\bigl(|u_{\rm in}-u_{{\rm ref},{\rm in}}|
                         +d_{U,y}(p,p_0)\bigr).
 \end{aligned}
\]
Choose $e_0>0$ so that
\[
 2C_Qe_0<\min\{1,|u_0(2\pi)|/4\}.
\]
Fix a positive smooth profile $\bar p$ satisfying
\eqref{eq:cells-tangent-integrability}, and use $A_U,H$ for its envelopes.
Let $T_N$ and $S_D$ be smooth
cutoffs equal to one on $[-N,N]$ and $[-D,D]$, supported in the
corresponding intervals enlarged by one, with uniformly bounded derivatives.
Take $N$ beyond the pulse support and $D>U+2$. For $0<\epsilon<1$ set
\[
 \widetilde p=\bar p[1-(1-\epsilon)S_DT_N]+p_0,
 \qquad \ell_0=\gamma^{-1}\log(\widetilde p/\bar p).
\]
Then $\ell_0$ is smooth and compactly supported. On $|v|>N$,
$\widetilde p\le\bar p$ and $\int|\partial_v\widetilde p|\,du\le cH(v)$. On $|v|\le N$,
\[
 \sup_{|u|\le U}|\widetilde p-p_0|\le\epsilon A_U(v),\qquad
 \sup_{|u|\le U}|Q_{\widetilde p}-Q_{p_0}|
      \le\epsilon H(v)+\int_{|u|>D}|\partial_v\bar p(u,v)|\,du.
\]
Since $\Phi_1$ is bounded and $1$-Lipschitz,
\begin{align*}
 d_{U,y}(\widetilde p,p_0)
 &\le c\int_{|v|>N}A_U(1+H)\,dv
       +c\epsilon\int_{-N}^N(A_U+H)\,dv\\
 &\quad+c\int_{-N}^N\int_{|u|>D}|\partial_v\bar p|\,du\,dv.
\end{align*}
Choose $N$, then $D$, then $\epsilon$ to make this less than $e_0/4$.

The physical tangent mollifier and its Fourier multiplier are
\[
 K_y(u,v)=r_0^{-1}\rho(u/r_0)\psi(v),\qquad
 m_y(\xi)=\widehat\rho(r_0\xi_1)\widehat\psi(\xi_2).
\]
The factors are entire and nonzero at zero, so $m_y\ne0$ almost everywhere.
Choose smooth even Fourier cutoffs $0\le\chi_n\le1$, supported away from
$\{m_y=0\}$, with compact support and $\chi_n\to1$ almost everywhere. Set
\[
 \widehat q_n=\frac{\chi_n\widehat\ell_0}{m_y}.
\]
Then $q_n$ is Schwartz and
\[
 \|K_y*q_n-\ell_0\|_{C^1(\mathbb R^2)}
 \le c\int_{\mathbb R^2}(1+|\xi|)
                   |(1-\chi_n(\xi))\widehat\ell_0(\xi)|\,d\xi
 \longrightarrow0.
\]
Spatial truncation of $q_n$ gives compactly supported smooth
Cameron--Martin inputs with the same limit. For
$q,\widetilde q\in C_c^\infty(\mathbb R^2;\mathbb R)$,
\[
 \|K_y*(q-\widetilde q)\|_{C^1(\mathbb R^2)}
 \le \|K_y\|_{C^1(\mathbb R^2)}
                       \|q-\widetilde q\|_{L^1(\mathbb R^2)}.
\]
A fixed countable $L^1(\mathbb R^2)$-dense family of such inputs suffices.

For one such convolution $\ell$ with $\|\ell-\ell_0\|_{C^1}<z<1$, put
$p_\ell=\bar p e^{\gamma\ell}$. Then
\[
 |p_\ell-\widetilde p|\le cz\widetilde p,\qquad
 |\partial_vp_\ell-\partial_v\widetilde p|\le cz(\widetilde p+|\partial_v\widetilde p|),
\]
and consequently
\[
 d_{U,y}(p_\ell,\widetilde p)\le cz\int_{\mathbb R}A_U^{\widetilde p}(v)(1+H^{\widetilde p}(v))\,dv.
\]
The last integral is finite. Let $\ell_j$ be the convolutions of the
countable family and define
\[
 T_\ell(x,f)=(x+\ell(0,0),\,f+\ell-\ell(0,0)).
\]
Cameron--Martin translation and translation of Lebesgue measure give
\[
 \begin{gathered}
 (T_{\ell_j})_*(dx\otimes\mathcal L(f_y))
                    \sim dx\otimes\mathcal L(f_y),\\
 \int_{\mathbb R}\Pp\!\left\{\inf_{j\ge1}
       d_{U,y}(p e^{\gamma\ell_j},p_0)\ge e_0/2\right\}\,dx=0.
 \end{gathered}
\]
Consequently, for some $C<\infty$,
\[
 \int_{-C}^C\Pp\{d_{U,y}(p,p_0)<e_0/2\}\,dx>0.
\]
The same argument applies to every smaller positive tolerance.

Choose
a continuous cutoff $\chi:[0,\infty)\to[0,1]$ equal to one near zero
and supported in $[0,e_0/4)$. For each $y$, the coefficient
\[
 c_\infty(y)=\frac1{\sqrt{2\pi}}\int_{\mathbb R}e^{-x^2/2}
                   \E\chi(d_{U,y}(p,p_0))\,dx
\]
is measurable and strictly positive by the support argument, applied
with the smaller tolerance. Let $\alpha_0=\alpha_\gamma$ in the one-scale
case and $\alpha_0=\alpha_1$ in the two-scale case. Equation~\eqref{eq:weak-planar-positivity} gives
$\mu_{\alpha_0}(Q)>0$ almost surely. Hence
\[
 Z_\infty=\int_Q c_\infty(t,\theta)e^{2t}
                                   \mu_{\alpha_0}(dt\,d\theta)>0
                          \qquad\text{almost surely}.
\]

For trajectories stopped at $|R-r_0|=U\delta$, use
$M_{\delta,y},H_\delta$ from Lemma~\ref{lem:cells-rooted-tails}, enlarging
its sleeve by a fixed factor to contain the physical interval. Put
\begin{align*}
 E_{\delta,N}(y)={}&
  \int_{|\theta-\theta_0|>N\delta}M_{\delta,y}(1+H_\delta)\,d\theta
    +\delta\sup_\theta\int_{K_1}Z_\delta(t,\theta)\,dt\\
 &+\int_{T_{\delta,y}\times\T}Z_\delta(t,\theta)
          (1+\delta|\partial_\theta h_\delta(t,\theta)|)\,dt\,d\theta
    +\delta .
\end{align*}
For either outer angular interval and each of its partial subarcs
$[\theta_1,\theta_2]$, the exact velocity satisfies
\begin{equation}\label{eq:cells-outer-path-comparison}
 \left|\frac{R(\theta_2)-R(\theta_1)}\delta
              -u_0(\theta_2)+u_0(\theta_1)\right|
                  \le cE_{\delta,N}(y).
\end{equation}
Along a stopped path, write $Z_R(\theta)=Z_\delta(-\log R(\theta),\theta)$.
The mobility and height bounds are
\[
 \begin{aligned}
 |\Phi_1(\eta h_0+\eta Z_R/\gamma)-\Phi_1(\eta h_0)|
     &\le\eta Z_R/\gamma,\\
 \delta|\partial_\theta Y_\lambda(R(\theta),\theta)|
     &\le c(\delta+H_\delta(\theta)),\\
 \left\|\delta^{-1}\Phi_1(\eta h_0)-\kappa h_0\right\|_\infty
     &\le c\delta^2,\qquad
 \left\|\frac\eta\delta\Phi_1(\eta h_0)\right\|_{C^1(\T)}
     \le c\delta.
 \end{aligned}
\]
Thus the mobility difference contributes at most
$c\int_{|\theta-\theta_0|>N\delta}M_{\delta,y}(1+H_\delta)\,d\theta$.
Integration by parts with the radial endpoint fixed at $r_0$ gives
\[
 \begin{aligned}
 \left|\int_{\theta_1}^{\theta_2}\frac\eta\delta\Phi_1(\eta h_0)
                    \partial_\theta Y_\lambda(r_0,\theta)\,d\theta\right|
 &\le c\delta\sup_\theta|Y_\lambda(r_0,\theta)|\\
 &\le c\delta\left(1+\sup_\theta\int_{K_1}Z_\delta(t,\theta)\,dt\right).
 \end{aligned}
\]
For the moving endpoint, $\partial_\theta Z_\delta
=\gamma Z_\delta\partial_\theta h_\delta$ yields
\[
 \begin{aligned}
 &\delta\int_{\theta_1}^{\theta_2}
   |\partial_\theta Y_\lambda(R(\theta),\theta)
               -\partial_\theta Y_\lambda(r_0,\theta)|\,d\theta\\
 &\quad\le c\delta^2+c\int_{T_{\delta,y}\times\T}
               Z_\delta(1+\delta|\partial_\theta h_\delta|)\,dt\,d\theta.
 \end{aligned}
\]
These bounds and~\eqref{eq:smooth-velocity} prove
\eqref{eq:cells-outer-path-comparison}. The rooted-tail lemma gives,
for each $C,b_0>0$,
\[
 \lim_{N\to\infty}\limsup_{\delta\downarrow0}
 \sup_{\substack{y\in Q\\|x|\le C}}
 \Pp^W_{\delta,y,x}\{E_{\delta,N}(y)>b_0\}=0.
\]

On $|v|\le N$, truncate the radial primitive in
\eqref{eq:cells-exact-local-flow} at $-D$ or $+D$ according to the
anchor side. The resulting drift is continuous in the local $C^1$
profile, the mark and $y$. Choose a fixed rectangle $B'$ containing
both coordinate images of $[-D,D]\times[-N,N]$, uniformly for $y\in Q$.
The coordinate expansion at the start of the proof gives
\[
 \begin{split}
 &\left\|I_{\delta,y}\!\left(
     \frac{-\log(r_0+\delta u)-t_0}{\delta},v\right)
                 -I_{\delta,y}(-u/r_0,v)\right\|_{C^1([-D,D]\times[-N,N])}\\
 &\qquad\le c_{D,N}\delta\|I_{\delta,y}\|_{C^2(B')}.
 \end{split}
\]
Compact-window Gaussian tightness gives, for each $C,b_0>0$,
\[
 \lim_{\delta\downarrow0}
 \sup_{\substack{y\in Q\\|x|\le C}}
 \Pp^W_{\delta,y,x}\!
   \left\{\delta\|I_{\delta,y}\|_{C^2(B')}>b_0\right\}=0.
\]
Removing the background terms and replacing
$a\sin(\theta_0+\delta v)$ by $F_y$ changes the truncated drift in
$L^1([-N,N];C([-U,U]))$ by at most
\[
 c_{D,N}\delta
 \left(1+\|p_\delta\|_{C^1([-D,D]\times[-N,N])}\right)
 \xrightarrow{\Pp^W_{\delta,y,x}}0,
\]
uniformly for $y\in Q$ and $|x|\le C$. Put $u_*^D=-D$ if
$r_*<r_0$ and $u_*^D=D$ otherwise. For fixed $N,C,b_0>0$,
\eqref{eq:cells-rooted-back-jets} gives
\[
 \lim_{D\to\infty}\limsup_{\delta\downarrow0}
 \sup_{\substack{y\in Q\\|x|\le C}}
 \Pp^W_{\delta,y,x}\!\left\{
  \int_{-N}^N
   \left|\int_{u_{*,\delta}}^{u_*^D}
                   \partial_vp_\delta(w,v)\,dw\right|dv>b_0\right\}=0.
\]
Equation~\eqref{eq:cells-marked-loss} gives the corresponding vanishing
expected marked losses.

For the reference trajectories, use $u_0(\theta)$ and
$V+u_0(\theta)$ before the window, the two pulse solutions within it,
and add the remaining background increment after it. Their endpoint
displacements, in units of $\delta$, are
\[
 u_0(2\pi)+F_y\int_{\mathbb R}
           \frac{s\zeta}{\sqrt{1+s^2\zeta^2}}\,dv+O(N\delta),
 \qquad u_0(2\pi)+O(N\delta).
\]
The two signed limits satisfy
\[
 \begin{aligned}
 \lambda\left(u_0(2\pi)+F_y\int_{\mathbb R}
       \frac{s\zeta}{\sqrt{1+s^2\zeta^2}}\,dv\right)
       &>\pi a\kappa\lambda^2+4|\lambda|,\\
 \lambda u_0(2\pi)&=-\pi a\kappa\lambda^2.
 \end{aligned}
\]
Equation~\eqref{eq:cells-outer-path-comparison} and the Gronwall bound
preserve these signs and the stopping margins when the errors are
small. Thus~\eqref{eq:cells-two-return-signs} holds with
$b_*=\pi a\kappa\lambda^2/4$.

Let $\chi_C\in C_c(\mathbb R)$ increase to one as $C\to\infty$, with
$0\le\chi_C\le1$ and $\operatorname{supp}\chi_C\subset[-C,C]$.
For $D>U+2$, use the preceding endpoint $u_*^D$ and define
\[
 d^{N,D}_{U,y}(p,p_0)=\int_{-N}^N\sup_{|u|\le U}
 \left|\Phi_1(p(u,v))
   \left[F_y-\int_{u_*^D}^u\partial_vp(w,v)\,dw\right]
                 -b_{p_0,y}(u,v)\right|\,dv.
\]
For $f\in C^1(B')$ with $f(0)=0$, put
\[
 \begin{aligned}
 p_{y,x,f}(u,v)
   &=\frac\kappa\gamma
       e^{c_\gamma^W(y)+\gamma x+\gamma f(-u/r_0,v)},\\
 \Phi_{C,N,D}(y,x,f)
   &=e^{-x^2/2}\chi_C(x)
       \chi\bigl(d^{N,D}_{U,y}(p_{y,x,f},p_0)\bigr).
 \end{aligned}
\]
The functions $\Phi_{C,N,D}$ are continuous finite-window tests
with values in $[0,1]$.
Let $Z_{C,N,D}$ be their limiting marked mass in
\eqref{eq:cells-marked-window} for $\gamma>\sqrt2$, and in
\eqref{eq:cells-two-scale-window} for $\gamma=\sqrt2$, with the test
function on $Q$ equal to one. By~\eqref{eq:cells-tangent-integrability},
dominated convergence and
$\E[e^{2t}\mu_{\alpha_0}(dt\,d\theta)]=dt\,d\theta$,
\[
 \lim_{C\to\infty}\lim_{N\to\infty}\lim_{D\to\infty}
          \E|Z_{C,N,D}-Z_\infty|=0.
\]

Write $\Phi_\delta(y)=
\Phi_{C,N,D}(y,\xi_\delta(y),I_{\delta,y})$ and set
\[
 M_\delta^{\rm test}=\sqrt L\int_Q Z_\delta^W\Phi_\delta\,dy,
 \qquad
 M_\delta^{\rm fail}=\sqrt L\int_Q Z_\delta^W\Phi_\delta
                                     \mathbf1_{G_\delta(y)^c}\,dy.
\]
Then
\[
 \Lambda_\delta(\mathcal S_\delta(C))
       \ge M_\delta^{\rm test}-M_\delta^{\rm fail},
 \qquad
 M_\delta^{\rm test}\xrightarrow{L^1(\Pp)}Z_{C,N,D}.
\]
The margin between $e_0/4$ and $e_0$, the trajectory comparisons above
and~\eqref{eq:cells-marked-loss} give, for fixed $C$,
\[
 \lim_{N\to\infty}\lim_{D\to\infty}\limsup_{\delta\downarrow0}
                       \E M_\delta^{\rm fail}=0.
\]
Given $\varepsilon>0$, choose $c>0$ with
$\Pp\{Z_\infty\le4c\}<\varepsilon/4$, and then choose $C$, $N$, $D$,
in that order, so that
\[
 \E|Z_{C,N,D}-Z_\infty|<c\varepsilon/4,\qquad
 \limsup_{\delta\downarrow0}\E M_\delta^{\rm fail}<c\varepsilon/4.
\]
Markov's inequality gives
\begin{align*}
 \limsup_{\delta\downarrow0}
 \Pp\{\Lambda_\delta(\mathcal S_\delta(C))<c\}
 &\le\Pp\{Z_\infty\le4c\}
       +\frac{\E|Z_{C,N,D}-Z_\infty|}{c}\\
 &\quad+\frac{\limsup_{\delta\downarrow0}\E M_\delta^{\rm fail}}{c}
 <\varepsilon.
\end{align*}
\end{proof}

\section*{Acknowledgments}
OpenAI's ChatGPT was used to assist with the development and drafting of
mathematical arguments, proof checking, checking references, and preparing
and revising the manuscript. Google's Gemini was used for an additional
review of the proofs and exposition. The author is responsible for the
entire manuscript.

\section*{Statements and Declarations}
\noindent\textbf{Data availability.} The results are theoretical and do not
rely on research datasets.


\medskip
\noindent{\small\textit{Institutional postal address:} School of Mathematics (Zhuhai),
Sun Yat-Sen University, Zhuhai Campus, Tangjiawan, Zhuhai, Guangdong 519082, China.\par}
\end{document}